\documentclass[11pt,reqno]{amsart}

\usepackage[a4paper,margin=1.02in]{geometry}
\usepackage[T1]{fontenc}
\usepackage[utf8]{inputenc}
\IfFileExists{newtxtext.sty}{%
  \usepackage{newtxtext,newtxmath}%
}{%
  \usepackage{lmodern}%
}
\usepackage[expansion=false]{microtype}
\usepackage{mathtools}
\usepackage{enumitem}
\usepackage{booktabs}
\usepackage{aliascnt}
\usepackage{xcolor}
\usepackage{hyperref}
\usepackage[nameinlink,capitalise,noabbrev]{cleveref}
\usepackage{bm}

\providecommand{\Subset}{\mathrel{\subset\!\subset}}

\hypersetup{
 colorlinks=true,
 linkcolor=blue!42!black,
 citecolor=blue!42!black,
 urlcolor=blue!42!black,
 pdftitle={Finite-dimensional localized boundary feedback stabilization of linear parabolic equations with dynamic boundary conditions},
 pdfauthor={Buddhika Priyasad}
}

\setlist[itemize]{leftmargin=2em,itemsep=0.18em,topsep=0.3em}
\setlist[enumerate]{leftmargin=2.25em,itemsep=0.18em,topsep=0.3em}
\numberwithin{equation}{section}

\newtheorem{theorem}{Theorem}[section]
\newaliascnt{proposition}{theorem}
\newtheorem{proposition}[proposition]{Proposition}
\aliascntresetthe{proposition}
\newaliascnt{lemma}{theorem}
\newtheorem{lemma}[lemma]{Lemma}
\aliascntresetthe{lemma}
\newaliascnt{corollary}{theorem}
\newtheorem{corollary}[corollary]{Corollary}
\aliascntresetthe{corollary}
\theoremstyle{definition}
\newaliascnt{definition}{theorem}

\aliascntresetthe{definition}
\newaliascnt{assumption}{theorem}
\newtheorem{assumption}[assumption]{Assumption}
\aliascntresetthe{assumption}
\newaliascnt{problem}{theorem}

\aliascntresetthe{problem}
\theoremstyle{remark}
\newaliascnt{remark}{theorem}
\newtheorem{remark}[remark]{Remark}
\aliascntresetthe{remark}

\newcommand{\Om}{\Omega}
\newcommand{\Ga}{\Gamma}
\newcommand{\Gc}{\widetilde\Gamma}
\newcommand{\Gz}{\Gamma_0}

\newcommand{\cX}{\mathcal X}

\newcommand{\cA}{\mathcal A}

\newcommand{\cD}{\mathcal D}

\newcommand{\cL}{\mathcal L}
\newcommand{\cR}{\mathcal R}
\newcommand{\cT}{\mathcal T}
\newcommand{\R}{\mathbb R}
\newcommand{\C}{\mathbb C}
\newcommand{\N}{\mathbb N}
\newcommand{\tr}{\gamma}
\newcommand{\dnu}{\partial_{\nu}}
\newcommand{\Dl}{\Delta_{\Ga}}
\newcommand{\spec}{\sigma}

\newcommand{\bbA}{\mathbb A}
\newcommand{\dualp}[2]{\langle #1,#2\rangle}
\DeclareMathOperator{\Ran}{Ran}
\DeclareMathOperator{\Ker}{Ker}
\DeclareMathOperator{\rank}{rank}
\DeclareMathOperator{\Ree}{Re}
\DeclareMathOperator{\MRp}{MR}

\title[Boundary feedback for dynamic boundary problems]
{Finite-Dimensional Localized Boundary Feedback Stabilization of
Linear Parabolic Equations with Dynamic Boundary Conditions}

\author{Buddhika Priyasad}
\address{Department of Mathematics and Statistics, University of Konstanz, 78457 Konstanz, Germany}
\email{priyasad@uni-konstanz.de}


\begin{document}
\raggedbottom

\begin{abstract}
We construct finite-dimensional boundary feedbacks that stabilize linear parabolic
systems with dynamic boundary conditions at a prescribed exponential rate. The controls
act on a given boundary patch. Joint injectivity of the localized observations on each
critical adjoint eigenspace allows us to select the profiles from the adjoint boundary
observations and assign the critical poles. An estimate on the stable complement gives
the prescribed decay for the full state. Feedback in the surface equation preserves
the generator domain. For feedback in a static boundary condition, we use a stationary
lifting to identify the new domain and prove maximal $L^p$--$L^q$ regularity on it.

For scalar diffusion with surface diffusion, one family of surface controls suffices.
For the Cahn--Hilliard equation linearized at a constant equilibrium, we also prescribe
the chemical-potential flux. The two families stabilize the bulk--surface state for
$2\le q<5$, with maximal regularity for every $1<p<\infty$. A variational criterion
identifies parameters for which the uncontrolled generator has a positive eigenvalue.
Surface control alone preserves bulk mass. On a disk we construct an adjoint eigenfunction
invisible to flux control alone and obtain an upper bound on the attainable decay rate.
\end{abstract}

\maketitle
\enlargethispage{2pt}

\section{Introduction}\label{sec:introduction}

\subsection{Dynamic boundary conditions as part of the state}

Let $\Om\subset\R^d$ be a bounded connected domain with boundary
$\Ga=\partial\Om$. We consider linear parabolic systems in which
the bulk and boundary variables satisfy coupled evolution equations:
\begin{subequations}\label{eq:intro-general}
\begin{align}
 \partial_t y+A(x,D)y&=f &&\text{in }(0,\infty)\times\Om,\label{eq:intro-general-bulk}\\
 \partial_t y_{\Ga}+B_0(x,D)y+C_0(x,D_\Ga)y_{\Ga}&=g_0
 &&\text{on }(0,\infty)\times\Ga,\label{eq:intro-general-dyn}\\
 B_j(x,D)y+C_j(x,D_\Ga)y_{\Ga}&=g_j
 &&\text{on }(0,\infty)\times\Ga,\quad j=1,\ldots,m.\label{eq:intro-general-stat}\\
  y(0,\cdot)&=y_0 &&\text{in }\Om,\\
 y_\Ga(0,\cdot)&=y_{0,\Ga} &&\text{on }\Ga.
\end{align}
\end{subequations}
One of the static relations may identify $y_\Ga$ with the trace of
$y$. The evolution acts on the pair
\[
 Y=(y,y_\Ga).
\]
Denk, Pr\"uss and Zacher \cite{DenkPrussZacher2008} identify the state
space and the domain of the corresponding operator under the normal
ellipticity and boundary-symbol conditions stated in Section~2. Their
theorem gives the open-loop well-posedness and maximal regularity used here.

Fix a nonempty relatively open patch $\Gc\subset\Ga$ and a decay rate
$\beta>0$. We seek a feedback for which the closed-loop semigroup decays
at least as $e^{-\beta t}$ and retains maximal $L^p$--$L^q$ regularity.
The feedback coefficients depend on the projection of the full state onto its critical
spectral subspace. We choose the \emph{design profiles} from the spans of the adjoint
boundary observations. Their products with fixed smooth cutoffs supported in $\Gc$ are
the \emph{actuator profiles} in the boundary equations. In the applications, regularity
of the adjoint eigenfunctions places these profiles in the boundary data spaces.

The temporal exponent $p$ is free once an admissible $q$ is fixed. If $q=2$ is admissible and $E,F$ are Hilbert spaces, $p=q=2$ gives Hilbert-space maximal regularity. For fixed $q$, the open-loop initial space is
\[
 (\cX_q,D(\cA_q))_{1-1/p,p}.
\]
In both PDE examples the initial bulk and surface data have Besov regularity. Whether a
static feedback condition must hold at $t=0$ depends on $p$. A related trace restriction
enters the three-dimensional Navier--Stokes problem in
\cite{LasieckaPriyasadTriggianiARMA2021}, where the Besov regularity must also suffice
for the nonlinear term. Here the estimates are for the linear problem.

\subsection{The direct dynamic-boundary mechanism}\label{subsec:intro-dynamic-versus-static}

A control $h$ in the dynamic boundary equation acts on the bulk--surface
state as
\begin{equation}\label{eq:intro-direct-channel}
 B_h h=\binom{0}{h}.
\end{equation}
If $h$ belongs to the surface component of the state space, the map in
\eqref{eq:intro-direct-channel} is bounded. Consequently, any
finite-dimensional feedback built from admissible surface profiles is a
bounded perturbation and does not alter the strong operator domain. Its
transpose observation is the surface component of the adjoint state. 

The construction follows the spectral method developed in
\cite{Triggiani1975Observability,Triggiani1975,Triggiani1976Rank,Triggiani1979Nambu,Triggiani1980WellPosed,Triggiani1980Boundary,LasieckaTriggiani1983Dirichlet,LasieckaTriggiani1983Feedback,LasieckaTriggiani1983Neumann}.
For a given decay rate, only the eigenvalues in a critical half-plane need to be moved.
The choice of profiles depends on the following unique continuation property (UCP). If
all the active observations of an adjoint eigenfunction vanish on the control patch,
then the eigenfunction vanishes. On each critical eigenspace this is
Assumption~\ref{ass:UCP-Hautus}, from which we derive the finite-dimensional Hautus rank
condition. We follow the profile selection in \cite{LasieckaPriyasadTriggianiARMA2021}. There the boundary profiles are selected from normal traces of adjoint Oseen eigenfunctions, and the tangential boundary control acts together with a tangential-like interior control in a collar.

In the scalar problem of \cref{thm:main-C-intro,sec:scalar}, the bulk equation is of
second order and the trace satisfies a surface diffusion equation of the form
\[
 \partial_t y_\Ga+\partial_\nu y-\Delta_\Ga y_\Ga
 +\text{lower-order terms}=\chi v,
 \qquad y_\Ga=\tr y.
\]
Here the control acts by \eqref{eq:intro-direct-channel} and observes the adjoint
surface component $\eta=\tr\varphi$. Where $\eta$ vanishes on an open patch, its
tangential derivatives also vanish. The adjoint surface equation then gives
$\partial_\nu\varphi=0$ on that patch. We thus have both Cauchy data for the scalar bulk
equation.

For the scalar equation the argument reads
\[
\begin{aligned}
 \text{dynamic-boundary UCP}
 &\Longrightarrow \text{finite-dimensional rank condition}\\
 &\Longrightarrow \text{pole assignment}
 \Longrightarrow \text{full exponential stabilization}.
\end{aligned}
\]
Bounded perturbation preserves maximal regularity for this feedback. In the Cahn--Hilliard problem the direct observation vanishes on the mass mode.

\subsection{Static boundary controls and why Cahn--Hilliard is different}\label{subsec:intro-why-CH-lifting}

A control in a static relation changes a boundary constraint in the domain. For example,
the $r$th relation in \eqref{eq:intro-general-stat} becomes
\[
 B_r(x,D)y+C_r(x,D_\Ga)y_\Ga=v
\]
for a prescribed datum $v$.
To represent this input, we solve a stationary problem with the specified
boundary value at a large real resolvent parameter $\kappa$. The bulk
and evolving-boundary right-hand sides and all other static data are
zero; see \eqref{eq:stationary-lifting-general}. The resulting
bulk--surface pair is the lifting of $v$. It gives the input operator in
an extrapolation space, where duality defines its transpose. The Green
formula in each application identifies the boundary quantity that this
transpose observes. For the closed loop, the lifting gives the factorization
\begin{equation}\label{eq:intro-boundary-factor}
 \bbA_F=\bbA(I-D(\kappa)F_{\rm st})+G,
\end{equation}
where $G$ is bounded and finite rank. This is the boundary-feedback factorization used in the classical
parabolic theory and, in a low-regularity setting, in
\cite{LasieckaPriyasadTriggianiARMA2021}. It separates the changed domain
from the bounded remainder.

For Cahn--Hilliard the static datum is the flux of the chemical potential. In the bulk
the nonlinear equations read
\begin{equation}\label{eq:intro-CH-nonlinear}
 \partial_t\psi=\Delta\mu,
 \qquad
 \mu=-\Delta\psi+F'(\psi).
\end{equation}
The impermeable-wall condition is $\partial_\nu\mu=0$.  A standard
Allen--Cahn-type dynamic boundary law is
\[
 \partial_t\psi_\Ga+\partial_\nu\psi-\Delta_\Ga\psi_\Ga
 +G'(\psi_\Ga)=0,
 \qquad \psi_\Ga=\tr\psi.
\]
This is the class analyzed by Racke--Zheng \cite{RackeZheng2003} and
Pr\"uss--Racke--Zheng \cite{PrussRackeZheng2006}. We linearize about a constant
equilibrium $\bar\psi$ for which
\[
 F''(\bar\psi)=-\alpha\le0,
 \qquad
 G''(\bar\psi)=b_\Ga\ge0.
\]
A constant $\bar\psi$ has constant bulk chemical potential and is an equilibrium when
$G'(\bar\psi)=0$. The two curvatures then give the constant coefficients used in
Section~\ref{sec:CH}. The case $\alpha>0$, in which the bulk curvature is negative, is
the \emph{spinodal regime}. Proposition~\ref{prop:CH-open-loop-instability} gives a
sufficient condition for instability on the bounded domain. Set $u=\psi-\bar\psi$ and
prescribe the flux with the sign $v_1:=\partial_\nu(\Delta u+\alpha
u)=-\partial_\nu\mu_{\rm lin}$. The linearized equations are
\begin{subequations}\label{eq:intro-CH}
\begin{align}
 \partial_tu+\Delta^2u+\alpha\Delta u&=0
 &&\text{in }\Om,\label{eq:intro-CH-bulk}\\
 \dnu(\Delta u+\alpha u)&=v_1
 &&\text{on }\Ga,\label{eq:intro-CH-flux}\\
 \partial_tu_\Ga+\dnu u-\Dl u_\Ga+b_\Ga u_\Ga&=v_2
 &&\text{on }\Ga,\label{eq:intro-CH-dyn}\\
 u_\Ga&=\tr u && \text{on }\Ga,\label{eq:intro-CH-trace}\\
  u(0,\cdot)&=u_0 &&\text{in }\Om,\\
 u_\Ga(0,\cdot)&=u_{0,\Ga} &&\text{on }\Ga.
\end{align}
\end{subequations}
In \eqref{eq:intro-CH}, $v_1,v_2$ denote the physical boundary data. In \cref{sec:CH} we write these data as $\chi_1v_1,\chi_2v_2$, with $v_1,v_2$ denoting the inputs before multiplication by the cutoffs.

The principal problem is Example~3.3 of \cite{DenkPrussZacher2008}.
The term $\alpha\partial_\nu u$ is part of the static flux condition
and must be included when defining the domain.

If $v_1=0$, the bulk mass is conserved:
\[
 \frac{d}{dt}\int_\Om u(t,x)\,dx
 =-\int_\Ga\dnu(\Delta u+\alpha u)\,dS=0.
\]
Consequently, a dynamic boundary input cannot drive every state to
zero. The corresponding adjoint mode is $(\varphi,\eta)=(1,0)$.
The flux input changes the bulk mass and observes $-\tr\varphi$; the
dynamic input acts in the surface evolution and observes
$\eta=-\tr\Delta\varphi$. When both observations vanish on the same
patch, the adjoint boundary equations give
\[
 \varphi=\dnu\varphi=\Delta\varphi=\dnu\Delta\varphi=0
\]
there. Section~7 uses these Cauchy data to prove the UCP. It also gives
a disk example in which the flux input misses a mode with zero bulk
trace and a nonzero adjoint surface component.

\subsection{Relation with classical and recent stabilization results}

The finite-dimensional boundary-stabilization strategy goes back to Triggiani \cite{Triggiani1975,Triggiani1980WellPosed,Triggiani1980Boundary} and to the Dirichlet and Neumann feedback theories of Lasiecka and Triggiani \cite{LasieckaTriggiani1983Dirichlet,LasieckaTriggiani1983Feedback,LasieckaTriggiani1983Neumann}; see also \cite{LasieckaTriggiani2000,Barbu2018}. The Fattorini--Hautus formulation originates in \cite{Fattorini1966} and has been developed for parabolic equations, among others, in \cite{BadraTakahashi2011,BadraTakahashi2014}. Barbu and Triggiani \cite{BarbuTriggiani2004} treat interior Navier--Stokes control. For tangential boundary feedback and the associated overdetermined Oseen problems see \cite{BarbuLasieckaTriggianiMemoir2006,BarbuLasieckaTriggianiAbstract2006,BarbuLasieckaTriggiani2007,LasieckaTriggianiOseen2015,LasieckaTriggianiNS2015,LasieckaPriyasadTriggianiARMA2021}. Here the extra observation comes from the surface component of the adjoint state.

For the Boussinesq system, Lasiecka, Priyasad and Triggiani \cite{LPTBoussJIIP} pair a thermal Dirichlet boundary control with a localized interior fluid control. The corresponding overdetermined adjoint problem determines which observations enter the rank test.

In the Boussinesq problem of \cite{LPTBoussEECT}, a tangential boundary fluid control is
supplemented by tangential-like fluid control and thermal control in the interior
collar. In our Cahn--Hilliard problem both controls act on the boundary.

Boulouz, Bounit and Hadd \cite{BoulouzBounitHadd2021} study well-posedness and
exponential stability of abstract boundary control systems with dynamic
boundary conditions by infinite-dimensional feedback-system and positivity
methods. Here the actuators are chosen on a prescribed patch and the
feedback is obtained by finite-dimensional pole assignment.

For Cahn--Hilliard equations with dynamic boundary conditions,
\cite{ColliGilardiSprekels2016,ColliSignori2021} study existence of optimal controls,
differentiability and first-order optimality conditions. Barbu, Colli, Gilardi
and Marinoschi \cite{BarbuEtAl2017} construct a finite-dimensional
\emph{internal} feedback for a Cahn--Hilliard-type phase-field system.
Colli, Gilardi and Munteanu \cite{ColliGilardiMunteanu2021} derive an explicit
proportional \emph{boundary} feedback for the temperature flow in a related
phase-field system. Egger, Fritz, Kunisch and Rodrigues
\cite{EggerFritzKunischRodrigues2025} stabilize the classical Cahn--Hilliard
equation toward a trajectory by finite-dimensional static output feedback and
also analyze numerical approximation. Guzm\'an, Labra and Parada
\cite{GuzmanLabraParada2025} study one-dimensional Cahn--Hilliard and
Kuramoto--Sivashinsky equations with saturated internal and boundary
feedbacks, using spectral reduction and finite-dimensional matrix
inequalities. Their boundary design includes an integrator for the
scalar endpoint input. In our setting the surface state evolves by its
own diffusion equation and is coupled to the bulk through the boundary
relations.

Both inputs in our Cahn--Hilliard problem act on the boundary. One forces the surface
equation directly. The other prescribes a third-order trace and requires a lifting in
the homogeneous-domain realization. The first input alone preserves bulk mass. On the
disk of \cref{thm:CH-flux-only-obstruction}, the second alone leaves a closed-loop
spectral value fixed.

The bulk--surface realization and its Newton-polygon trace indices come from Denk, Pr\"uss and Zacher (DPZ) \cite{DenkPrussZacher2008}. For Cahn--Hilliard the initial trace orders agree with those in \cite{PrussRackeZheng2006}. We use the multiplier and boundary trace estimates of \cite{DenkHieberPruss2003,DenkHieberPruss2007}.

\subsection{Contributions}\label{subsec:intro-contributions}

The difficulty with a static input is to prove maximal regularity on the feedback
domain. We pass to the transpose. Its domain is the open-loop transpose domain, and the
stationary lifting makes the additional term a perturbation of order strictly less than
one. For an input in the surface evolution, the feedback is already bounded and its
transpose observes the surface component.

In the scalar problem the observed surface component supplies both Cauchy traces of the
adjoint bulk eigenfunction. For the fourth-order Cahn--Hilliard equation, the surface
and flux observations together supply four traces. We prove unique continuation from
these data, estimate the flux lifting and give a variational criterion for an unstable
mode. The mass identity and the disk eigenfunction test what happens if either input is
removed.

\subsection{Main results}

For these statements, $\mathbb B$ denotes the combined finite-dimensional
physical input operator after the selected profiles have been localized, and
$\mathbb F$ denotes the corresponding full-state feedback. We write
\[
 \bbA_{F,q}:=(\bbA_{q,-1}+\mathbb B\mathbb F)|_{\cX_q}
\]
for the closed-loop realization. In the purely direct case
$\mathbb B\mathbb F$ is bounded on $\cX_q$, so this is simply
$\bbA_q+\mathbb B\mathbb F$ on $D(\bbA_q)$. The bound $M_\beta\ge1$ may depend on $q$, the spectral margin and the feedback and
profiles chosen for $\beta$. It is uniform in time and in the initial state.

For Theorems~\ref{thm:main-A-intro} and~\ref{thm:main-B-intro}, assume the observation representation \eqref{eq:abstract-prelocalization-observation} and the multiplier hypotheses \eqref{eq:abstract-localization-multiplier}. In particular, each cutoff is self-adjoint and nonnegative on its observation Hilbert space.

\begin{theorem}[Main Theorem A: direct dynamic-boundary stabilization]\label{thm:main-A-intro}
Fix an admissible spatial exponent $q$ and let $\bbA_q$ be the analytic
generator associated with the bulk--surface realization of a parabolic
problem on its natural UMD state space $\cX_q$. Assume compact resolvent and
open-loop maximal regularity. Let $\beta>0$ be prescribed and choose
$\omega>\beta$. Suppose that all controls act in dynamic boundary equations.
Assume that the physical localized adjoint observations are injective on each
adjoint eigenspace associated with $\Lambda_\omega(\bbA_q)$ and that the
spans of the observations before applying the cutoffs belong to the
corresponding surface input spaces. Then one can select finitely many design
profiles from those spans, apply the fixed cutoffs, and construct a
finite-dimensional physical input operator $\mathbb B_{\rm dyn}$ and a
finite-rank feedback $\mathbb F_{\rm dyn}$. With
$\bbA_{F,q}=\bbA_q+\mathbb B_{\rm dyn}\mathbb F_{\rm dyn}$, one has
\begin{enumerate}
 \item $\bbA_{F,q}$ generates an analytic semigroup with $\|e^{t\bbA_{F,q}}\|\le M_\beta e^{-\beta t}$;
 \item the number of profiles in each control family can be chosen no larger than the largest geometric multiplicity of the critical eigenvalues;
 \item $D(\bbA_{F,q})=D(\bbA_q)$;
 \item $-\bbA_{F,q}$ has maximal $L^p$-regularity for every $1<p<\infty$ on finite intervals and, by exponential stability, on $(0,\infty)$.
\end{enumerate}
\end{theorem}

A nonzero critical adjoint eigenfunction may have zero dynamic observation. To detect it
one can introduce a static boundary input. Prescribing its value by feedback changes the
domain that appears in Theorem~\ref{thm:main-A-intro}.

\begin{theorem}[Main Theorem B: combined direct and lifted boundary stabilization]
\label{thm:main-B-intro}
Fix an admissible spatial exponent $q$ and let $\bbA_q$ be the analytic
generator associated with a bulk--surface parabolic realization on its
natural reflexive UMD state space $\cX_q$. Assume compact resolvent and
open-loop maximal regularity. Let $\beta>0$ be prescribed and choose
$\omega>\beta$. In addition to finitely many direct dynamic-boundary
channels, which are bounded on $\cX_q$, allow a finite set $J_{\rm st}$ of
controlled static boundary relations. For every $r\in J_{\rm st}$ let $E_r$
be a finite-dimensional physical actuator subspace of the natural
boundary-data space for that relation that contains the localized
observation-generated profiles from which the actuators will be selected
(as specified in \cref{thm:abstract-closed-loop}), and set
\[
 E_{\rm st}:=\bigoplus_{r\in J_{\rm st}}E_r.
\]
Let $D_{\rm st}(\kappa):E_{\rm st}\to\cX_q$ be the block stationary lifting
obtained by summing the stationary solutions of \eqref{eq:stationary-lifting-general}. Assume the solvability and ambient Sobolev regularity specified in \cref{subsec:stationary-lifting} at every sufficiently large real shift. Assume that the combined physical localized
adjoint observations are injective on every critical adjoint eigenspace, that
the observation-generated profiles belong to the natural input spaces of
their channels, that the localization multipliers are bounded on those spaces,
and that, for some $\theta\in(0,1)$,
\[
 (\kappa-\bbA_q)^\theta D_{\rm st}(\kappa)
 \in\cL(E_{\rm st},\cX_q).
\]
Then one can select finitely many profiles and construct a finite-rank mixed
boundary feedback. Writing
$F_{\rm st}\in\cL(\cX_q,E_{\rm st})$ for its static block, one has
\begin{enumerate}
 \item the closed-loop operator generates an analytic semigroup satisfying
 $\|e^{t\bbA_{F,q}}\|\le M_\beta e^{-\beta t}$ for $t\ge0$;
 \item its strong domain is
 \[
 D(\bbA_{F,q})
  =\{Y\in\cX_q:
  (I-D_{\rm st}(\kappa)F_{\rm st})Y\in D(\bbA_q)\}.
 \]
 Equivalently, writing $Y=(y,y_\Ga)$, every controlled relation
 \[
  B_r(x,D)y+C_r(x,D_\Ga)y_\Ga=0,
  \qquad r\in J_{\rm st},
 \]
 is replaced by
 \[
  B_r(x,D)y+C_r(x,D_\Ga)y_\Ga=(F_{\rm st}Y)_r,
  \qquad r\in J_{\rm st}.
 \]
 The uncontrolled static relations and the other Sobolev-domain requirements
 remain unchanged. The direct dynamic-boundary feedbacks modify only the
 evolving boundary equations and impose no additional domain condition;
 \item $-\bbA_{F,q}$ has maximal $L^p$-regularity for every
 $1<p<\infty$ on finite intervals and on $(0,\infty)$.
\end{enumerate}
The detailed result is \cref{thm:abstract-closed-loop}; its Cahn--Hilliard
realization is \cref{thm:CH-final-new}.
\end{theorem}

\begin{theorem}[Main Theorem C: scalar diffusion with surface diffusion]\label{thm:main-C-intro}
For the scalar problem
\begin{subequations}\label{eq:intro-scalar}
\begin{align}
\partial_tu-\Delta u+b\cdot\nabla u+cu &=0 &&\text{in }\Om, \\
 \partial_tu_\Ga+\dnu u-\Dl u_\Ga+c_\Ga u_\Ga &=\chi v && \text{on }\Ga,\\
 u_\Ga &= \tr u &&\text{on }\Ga,\\
 u(0,\cdot) &=u_0 &&\text{in }\Om,\\
 u_\Ga(0,\cdot)&=u_{0,\Ga} &&\text{on }\Ga.
\end{align}
\end{subequations}

on a smooth bounded connected domain $\Om$, with smooth real-valued coefficients $b,c,c_\Ga$ and a nonzero, nonnegative cutoff $\chi\in C_c^\infty(\Gc)$, fix $q\in(1,\infty)\setminus\{3/2,3\}$ and $\beta>0$. One finite-dimensional family in the dynamic boundary equation gives decay at rate $\beta$ on this realization. The same feedback preserves the strong domain and gives closed-loop maximal $L^p$--$L^q$ regularity for every $1<p<\infty$.
\end{theorem}

\begin{theorem}[Main Theorem D: linear Cahn--Hilliard equation with dynamic boundary conditions]\label{thm:main-D-intro}
For the Cahn--Hilliard family \eqref{eq:intro-CH} obtained by linearization at
a constant equilibrium, assume that $\Om$ is bounded and connected
with $C^\infty$ boundary. Let
$\alpha\ge0$, $b_\Ga\ge0$, $2\le q<5$, and $1<p<\infty$. Fix nonnegative smooth cutoffs supported in the prescribed boundary patch and positive on a common open subpatch. For every $\beta>0$ there are finitely many flux design profiles in $W_q^{1-1/q}(\Ga)$ and dynamic-boundary design profiles in $W_q^{3-1/q}(\Ga)$. After applying the cutoffs, the resulting
finite-rank feedback exponentially stabilizes the full bulk--surface
state with rate $\beta$. The design profiles are generated by
adjoint eigenfunction observations and are therefore smooth under the
hypotheses of the application. The strong closed-loop domain contains the
feedback chemical-potential flux condition, and the parabolic operator $-\bbA_{F,q}^{\rm ch}$ has
maximal $L^p$-regularity on finite intervals and on $(0,\infty)$. The
associated two-channel adjoint unique-continuation property holds on every
nonempty open boundary patch. Moreover, there is a variationally defined
$\alpha_c(\Omega,b_\Ga)>0$ such that, whenever
$\alpha>\alpha_c(\Omega,b_\Ga)$, the uncontrolled generator has a positive
real eigenvalue. Thus the theorem includes linearizations with a positive open-loop
eigenvalue.
\end{theorem}

\begin{theorem}[Main Theorem E: necessity of the two boundary channels]
\label{thm:main-E-intro}
The dynamic boundary channel alone cannot exponentially stabilize the full
Cahn--Hilliard state on any smooth bounded connected domain, for any
$\alpha\ge0$ and $b_\Ga\ge0$. Moreover, for the principal member
$\alpha=b_\Ga=0$, there is an explicitly scaled disk
$\Omega_*=B_{R_*}(0)\subset\R^2$ and a number $\lambda_*>0$ such that, for every $2\le q<5$, each well-defined finite-rank flux-only feedback realization of the class in \cref{thm:CH-flux-only-obstruction} leaves $-\lambda_*$ in the spectrum of the
closed-loop generator. Consequently, on that disk flux-only feedback cannot
achieve a decay rate $\beta>\lambda_*$. In particular, neither channel can be
removed from a domain-independent arbitrary-rate theorem for the whole
coefficient class.
\end{theorem}

The rate restriction is specific to the disk and to flux-only feedback. See
\cref{rem:CH-sharpness-scope}.

\subsection{Organization}

The proofs of \cref{thm:main-A-intro,thm:main-B-intro} share a finite-dimensional
argument. Lemma~\ref{lem:observation-selection} selects a single set of profiles for
all critical eigenspaces. Theorem~\ref{thm:critical-stabilization} assigns the poles
on the critical spectral subspace, and \cref{thm:full-abstract-stabilization} estimates the
response on the stable complement. For a static input the fractional lifting estimate
of Section~\ref{sec:dynamic-realizations} enters twice. It makes the convolution on
the stable complement integrable at zero and controls the perturbation of the transpose
in \cref{thm:adjoint-MR-general}. These arguments give the direct and mixed feedback
theorems in Section~\ref{sec:full-stability}.

For scalar diffusion, vanishing of the surface observation forces both bulk Cauchy
traces to vanish. For Cahn--Hilliard, the two observations and the adjoint boundary
equations determine four traces. These continuation arguments enter
\cref{thm:scalar-final-new,thm:CH-final-new}, which prove
\cref{thm:main-C-intro,thm:main-D-intro}, respectively.
Corollary~\ref{cor:CH-two-channel-sharpness} gives the separate necessity assertion
in \cref{thm:main-E-intro}. Appendix~\ref{app:UCP} gives the boundary continuation
argument for the fourth-order problem. Appendix~\ref{app:UCP-problems} records the
overdetermined equations for each choice of controls.
\section{Dynamic-boundary realizations and mixed maximal regularity}\label{sec:dynamic-realizations}

At fixed spatial exponent $q$, \cref{thm:open-loop-realization,thm:mixed-exponents}
give maximal regularity for the uncontrolled evolution. To impose a static boundary
value by feedback, we need two facts about its stationary lift.
Proposition~\ref{prop:lifting-duality-general} identifies the observation paired with
that input, and \cref{prop:strong-domain-general} identifies the domain on which the
controlled boundary relation holds.

\subsection{Natural bulk--surface realizations}

Let the bulk operator in \eqref{eq:intro-general} have order $2m$. Denote by $m_j$ the order of $B_j$ and by $k_j$ the order of $C_j$, with the convention $k_j=-\infty$ when $C_j=0$. For a fixed spatial exponent $q\in(1,\infty)$, put
\begin{equation}\label{eq:kappa-j}
 \kappa_j(q)=1-\frac{m_j}{2m}-\frac{1}{2mq},
 \qquad j=0,\ldots,m.
\end{equation}
Let $\delta_j=k_j-m_j+m_0$ and $\delta=\max_j\delta_j$.
We use Cases~1 and 2 of \cite{DenkPrussZacher2008}, which include both
applications. In these cases the surface exponent is
\begin{equation}\label{eq:sq-bulk-surface}
 s_q=2m\kappa_0(q).
\end{equation}
The natural base space is
\begin{equation}\label{eq:Xq-bulk-surface}
 \cX_q=L^q(\Om;E)\times W_q^{s_q}(\Ga;F),
\end{equation}
where $E$ and $F$ are UMD spaces. The parabolic realization is
\begin{equation}\label{eq:Aq-bulk-surface}
 \cA_q
 \binom{y}{y_\Ga}
 =
 \binom{A(x,D)y}{B_0(x,D)y+C_0(x,D_\Ga)y_\Ga}
\end{equation}
with domain
\begin{equation}\label{eq:DAq-bulk-surface}
 \begin{aligned}
 D(\cA_q)=\bigl\{(y,y_\Ga)\in&\ W_q^{2m}(\Om;E)
 \times W_q^{2m\kappa_0(q)+\delta}(\Ga;F):\\
 &B_j(x,D)y+C_j(x,D_\Ga)y_\Ga=0,
 \quad j=1,\ldots,m,\\
 &B_0(x,D)y+C_0(x,D_\Ga)y_\Ga
 \in W_q^{s_q}(\Ga;F)\bigr\}.
 \end{aligned}
\end{equation}
The last line is part of the domain description because the second component of \eqref{eq:Aq-bulk-surface} must belong to the surface base space.

Allowing nonhomogeneous static data $g_j$, we write the stationary problem for the
complex parameter $\lambda$ as
\[
\begin{aligned}
 (\lambda+A(x,D))y&=f &&\text{in }\Om,\\
 \lambda y_\Ga+B_0(x,D)y+C_0(x,D_\Ga)y_\Ga&=g_0
 &&\text{on }\Ga,\\
 B_j(x,D)y+C_j(x,D_\Ga)y_\Ga&=g_j
 &&\text{on }\Ga,\qquad j=1,\ldots,m.
\end{aligned}
\]
The resolvent problem has $g_j=0$ for $j\ge1$. Prescribing a nonzero $g_r$ gives the stationary lifting of the $r$th boundary input. The same parameter $\lambda$ occurs in the bulk and surface equations.

Normal ellipticity concerns the principal bulk symbol. At the boundary,
the Lopatinskii--Shapiro conditions require unique decaying solutions of
the half-line symbol problem obtained by freezing the coefficients and
Fourier transforming in the tangential variables. The asymptotic
conditions in the DPZ theorem also test the limiting parameter and
frequency regimes. Together with the coefficient hypotheses below,
these are the parameter-elliptic conditions used for the open-loop
realization.

\begin{assumption}[Parameter-elliptic hypotheses]\label{ass:parameter-elliptic}
The coefficients are time independent and satisfy the normal ellipticity,
regularity, and Lopatinskii--Shapiro assumptions of the DPZ theorem
\cite[Theorem~2.2]{DenkPrussZacher2008}, including the appropriate asymptotic
Lopatinskii--Shapiro condition. The critical equalities
$\kappa_j(q)=1/q$ are excluded. The boundary is of the regularity required in
that theorem.
\end{assumption}

The equality $\kappa_j(q)=1/q$ is the endpoint for the time-zero trace of the
corresponding boundary datum.

\begin{theorem}[Open-loop maximal-regularity realization]\label{thm:open-loop-realization}
Under \cref{ass:parameter-elliptic}, the DPZ theorem
\cite[Theorem~2.2]{DenkPrussZacher2008} implies that $-\cA_q$ generates an
analytic $C_0$-semigroup on $\cX_q$, and $\cA_q$ has maximal
$L^q$-regularity on every finite interval. After a sufficiently large
positive shift, maximal regularity holds on $(0,\infty)$.
\end{theorem}

\begin{proof}
Apply the autonomous semigroup formulation in
\cite[Theorem~2.2 and equations (2.7)--(2.8)]{DenkPrussZacher2008}
with its exponent equal to $q$. In Cases~1 and~2 its surface base
space is $W_q^{2m\kappa_0(q)}(\Ga;F)$, and its operator and domain
are \eqref{eq:Aq-bulk-surface} and \eqref{eq:DAq-bulk-surface}.
In the evolution problem the forcing is $(f,g_0)$, with
$f\in L^q(0,T;L^q(\Om;E))$ and
$g_0\in L^q(0,T;W_q^{s_q}(\Ga;F))$; all static data $g_j$,
$j\ge1$, are zero. This is the choice of data in the semigroup
formulation (see also \cite[Corollary~2.3]{DenkPrussZacher2008}).
The theorem gives generation and maximal regularity on this
space and the shifted result on the half-line.
\end{proof}

\subsection{From diagonal to mixed \texorpdfstring{$L^p$--$L^q$}{Lp-Lq} regularity}

For a closed operator $A$ on a Banach space $X$, write
\[
 \MRp_p(0,T;A)
 :=W^{1,p}(0,T;X)\cap L^p(0,T;D(A)).
\]
Here $D(A)$ is equipped with its graph norm and
$(X,D(A))_{\theta,p}$ denotes the real interpolation space obtained by
the $K$-method. The temporal trace theorem
\cite{Amann1995,PrussSimonett2016} gives a continuous surjection
\[
 \operatorname{tr}_{t=0}:
 \operatorname{MR}_p(0,T;A)
 \longrightarrow (X,D(A))_{1-1/p,p}.
\]
We equip the maximal-regularity space with the norm
\[
 \|u\|_{\operatorname{MR}_p(0,T;A)}
 :=
 \|u\|_{W^{1,p}(0,T;X)}
 +\|u\|_{L^p(0,T;D(A))}.
\]
\begin{theorem}[Mixed temporal and spatial exponents]\label{thm:mixed-exponents}
Let $q$ satisfy \cref{ass:parameter-elliptic}. Then $\cA_q$ has maximal $L^p$-regularity on $\cX_q$ for every $p\in(1,\infty)$. Thus, for
\[
 F\in L^p(0,T;\cX_q),
 \qquad
 Y_0\in(\cX_q,D(\cA_q))_{1-1/p,p},
\]
the problem
\begin{equation}\label{eq:abstract-bulk-surface-Cauchy}
 Y'(t)+\cA_qY(t)=F(t),
 \qquad
 Y(0)=Y_0,
\end{equation}
has a unique solution in $\MRp_p(0,T;\cA_q)$ and
\begin{equation}\label{eq:mixed-MR-estimate}
 \|Y\|_{W^{1,p}(0,T;\cX_q)}
 +\|Y\|_{L^p(0,T;D(\cA_q))}
 \le C_{p,q,T}
 \left(
   \|F\|_{L^p(0,T;\cX_q)}
   +\|Y_0\|_{(\cX_q,D(\cA_q))_{1-1/p,p}}
 \right).
\end{equation}
Here $C_{p,q,T}$ may also depend on the fixed spatial realization.

\end{theorem}

\begin{proof}
Fix $q$. By \cref{thm:open-loop-realization}, $\cA_q$ has maximal $L^q$-regularity on
$\cX_q$. To pass from $q$ to an arbitrary time exponent $p$, we use the resolvent of
this same operator.

Since $E$ is UMD, the Bochner space $L^q(\Om;E)$ is UMD. Likewise,
$W_q^{s_q}(\Ga;F)$ is UMD when $F$ is UMD. This follows by localization on
the compact boundary manifold and the standard retraction of the Sobolev or
Sobolev--Slobodeckij space to finite products of vector-valued $L^q$ and
sequence spaces. Finite products of UMD spaces are UMD, and therefore
\[
 \cX_q=L^q(\Om;E)\times W_q^{s_q}(\Ga;F)
\]
is a UMD space.

Weis' characterization of maximal regularity on UMD spaces
\cite{Weis2001} implies that there exists a real shift
$\omega_0$ such that $\omega_0+\cA_q$ is $\cR$-sectorial of angle strictly
smaller than $\pi/2$. Equivalently, the appropriate sectorial resolvent
family of $\omega_0+\cA_q$ is $\cR$-bounded. This resolvent property is independent of the temporal exponent.
Applying the same characterization with an arbitrary
$p\in(1,\infty)$ shows that $\omega_0+\cA_q$ has maximal
$L^p$-regularity. Since the scalar shift $\omega_0 I$ is bounded, maximal
regularity on a finite interval is invariant under adding or removing it;
see, for example, \cite{KunstmannWeis2001,KunstmannWeis2004}. Hence
$\cA_q$ itself has maximal $L^p$-regularity for every
$p\in(1,\infty)$.

By the zero-initial-trace isomorphism and the temporal trace theorem, the map
\[
 \bigl(\partial_t+\cA_q,\operatorname{tr}_{t=0}\bigr):
 \operatorname{MR}_p(0,T;\cA_q)
 \longrightarrow
 L^p(0,T;\cX_q)
 \times(\cX_q,D(\cA_q))_{1-1/p,p}
\]
is an isomorphism. Its bounded inverse gives \eqref{eq:mixed-MR-estimate}.
\end{proof}

\begin{remark}\label{rem:diagonal-transfer}
The change of time exponent leaves the spatial realization fixed. Thus the boundary symbols need to be checked only at the chosen $q$.
\end{remark}

\subsection{The generator convention and two control mechanisms}\label{subsec:generator-convention}

The bulk--surface operator $\cA_q$ is written with the parabolic sign used in
\eqref{eq:abstract-bulk-surface-Cauchy}. For stabilization it is convenient to
use the semigroup sign convention
\begin{equation}\label{eq:generator-convention}
 \bbA_q:=-\cA_q,
 \qquad D(\bbA_q)=D(\cA_q).
\end{equation}
Thus the uncontrolled equation is $Y'=\bbA_qY$.
The resolvent parameter $\lambda$ in $\lambda+\cA_q$ is also
the parameter in $\lambda-\bbA_q$. We use real lifting shifts
$\kappa$ sufficiently far to the right of the generator spectrum.

\medskip
\noindent\emph{Extrapolation convention.}
Set $X=\cX_q$ and $A=\bbA_q$, and fix a real number
$\kappa_0\in\rho(A)$ sufficiently far to the right of $\spec(A)$. Put
$J_q=\kappa_0-\bbA_q$. The extrapolation space $(\cX_q)_{-1}$ is the
completion of $\cX_q$ with respect to
\[
 \|x\|_{(\cX_q)_{-1}}
 :=\|J_q^{-1}x\|_{\cX_q}.
\]
Thus
\[
 D(\bbA_q)\hookrightarrow\cX_q\hookrightarrow(\cX_q)_{-1}
\]
continuously and densely. The operator $\bbA_q$ has a unique continuous
extension
\[
 \bbA_{q,-1}\in
 \cL\bigl(\cX_q,(\cX_q)_{-1}\bigr),
 \qquad
 D(\bbA_{q,-1})=\cX_q,
\]
whose restriction to $D(\bbA_q)$ equals $\bbA_q$.

More generally, for $0\le\gamma\le1$, let
\[
 (\cX_q)_{-\gamma}
 :=\overline{\cX_q}^{\,\|\cdot\|_{-\gamma}},
 \qquad
 \|x\|_{-\gamma}
 :=\|J_q^{-\gamma}x\|_{\cX_q}.
\]
Different admissible choices of $\kappa_0$ produce the same spaces with
equivalent norms; see \cite[Section~II.5]{EngelNagel2000}.

A prime denotes the Banach-space adjoint on the anti-dual. With the
usual complex anti-duality convention, an eigenvalue $\lambda$ is paired
with $\overline\lambda$ for the adjoint operator. Moreover,
\[
 ((\cX_q)_{-1})'
 \simeq D(\bbA_q')
\]
with the graph norm, and the corresponding duality is
\[
 \dualp{\xi}{\Phi}_{(\cX_q)_{-1},D(\bbA_q')}
 :=
 \dualp{
   (\kappa_0-\bbA_{q,-1})^{-1}\xi
 }{
   (\kappa_0-\bbA_q')\Phi
 }_{\cX_q,\cX_q'}.
\]
Consequently, for $x\in\cX_q$ and $\Phi\in D(\bbA_q')$,
\[
 \dualp{(\kappa-\bbA_{q,-1})x}{\Phi}
 =
 \dualp{x}{(\kappa-\bbA_q')\Phi}.
\]

There are two distinct boundary-control mechanisms.

\smallskip
\noindent\emph{Direct dynamic channel.}
If $h$ enters the right-hand side of the dynamic boundary equation, then on the bulk--surface state space
\begin{equation}\label{eq:direct-dynamic-general}
 B_{0,q}h=\binom{0}{h}.
\end{equation}
Thus
\[
 B_{0,q}\in
 \cL\bigl(W_q^{s_q}(\Ga;F),\cX_q\bigr).
\]
Only a finite-dimensional subspace of this natural surface input space will be
implemented. The transpose observation is the surface component of the
transpose state, and this channel does not change $D(\bbA_q)$.

\smallskip
\noindent\emph{Controlled static boundary relation.}
Fix one static relation, say the $r$th one, and replace it by
\begin{equation}\label{eq:controlled-static-general}
 B_r(x,D)y+C_r(x,D_\Ga)y_\Ga=v.
\end{equation}
This input changes the operator domain and must be lifted.

\subsection{Stationary lifting of a static boundary input}\label{subsec:stationary-lifting}

Let $U_r$ be the Banach trace space of admissible data for the $r$th static
boundary relation. Thus, in
\[
 B_r(x,D)y+C_r(x,D_\Ga)y_\Ga=v,
\]
the datum $v$ belongs to $U_r$. The nonhomogeneous boundary theory determines this space. For the feedback construction we choose
a finite-dimensional subspace
\[
 E_r\subset U_r,
\]
which contains the localized boundary data for the $r$th static channel. Before selection, $E_r$ may contain all localized candidate profiles. After selection as in \cref{sec:spectral-decomp}, the feedback takes values in the span of the chosen profiles. The lifting may be
defined on all of $U_r$, as it is for Cahn--Hilliard, but the stabilization
argument uses its restriction to $E_r$.

Let $\kappa>0$ be sufficiently large and let $v\in E_r$. Define
$D_{r,q}(\kappa)v=(z,z_\Ga)$ as the solution of
\begin{subequations}\label{eq:stationary-lifting-general}
\begin{align}
 (\kappa+A(x,D))z&=0 &&\text{in }\Om,\label{eq:lift-bulk-general}\\
 \kappa z_\Ga+B_0(x,D)z+C_0(x,D_\Ga)z_\Ga&=0
 &&\text{on }\Ga,\label{eq:lift-dyn-general}\\
 B_j(x,D)z+C_j(x,D_\Ga)z_\Ga&=0
 &&\text{on }\Ga,\quad j\ne r,\label{eq:lift-other-general}\\
 B_r(x,D)z+C_r(x,D_\Ga)z_\Ga&=v
 &&\text{on }\Ga.\label{eq:lift-input-general}
\end{align}
\end{subequations}
The abstract lifting argument assumes that this stationary
problem has a unique solution with the stated ambient Sobolev
regularity and a bounded solution map for each sufficiently
large real $\kappa$. This is a boundary-value solvability
hypothesis, in addition to the homogeneous-domain
realization. We construct the flux lifting directly in
Section~\ref{sec:CH} using a trace extension and the
homogeneous resolvent.

Let $(\cX_q)_{-1}$ be the extrapolation space of $\bbA_q$. The static boundary control operator is
\begin{equation}\label{eq:boundary-control-lifting-generator}
  B_{r,q}^{(\kappa)}:=(\kappa-\bbA_{q,-1})D_{r,q}(\kappa),
\end{equation}
and the controlled equation is therefore
\begin{equation}\label{eq:additive-lifting-model-generator}
  Y'(t)=\bbA_{q,-1}Y(t)+B_{r,q}^{(\kappa)}v(t)+F(t)
 \quad\text{in }(\cX_q)_{-1}.
\end{equation}
Expanding \eqref{eq:boundary-control-lifting-generator} gives
\[
 B_{r,q}^{(\kappa)}v
 =\kappa D_{r,q}(\kappa)v-\bbA_{q,-1}D_{r,q}(\kappa)v.
\]
The first term is bounded on every fixed finite-dimensional actuator space on
which the lifting is defined. The second term carries the unbounded boundary action.

We shall prove that the control operator is independent of $\kappa$, although
the lifting tends to zero as $\kappa\to\infty$ on each selected actuator
space. This permits us to enlarge the shift after choosing the feedback.

\subsection{The transpose of a lifted static control}\label{subsec:transpose-lifting}

The extrapolation pairing gives the transpose before any integration by parts. Recall that
\[
 D_{r,q}(\kappa)\in\cL(E_r,\cX_q),
 \qquad
 B_{r,q}^{(\kappa)}
   =(\kappa-\bbA_{q,-1})D_{r,q}(\kappa)
   \in\cL(E_r,(\cX_q)_{-1}).
\]
The extrapolation space is paired with $D(\bbA_q')$, while $\cX_q$ is
paired with $\cX_q'$. Since $1<q<\infty$, the bulk--surface state space is
reflexive, and these are the usual extrapolation dualities associated with
$\bbA_q$.

\begin{proposition}[Transpose of a lifted static control]\label{prop:lifting-duality-general}
Let $E_r\subset U_r$ be the finite-dimensional physical actuator space fixed
in \cref{subsec:stationary-lifting}. For every $v\in E_r$ and every
$\Phi\in D(\bbA_q')$,
\begin{equation}\label{eq:transpose-lifting-pairing}
\begin{aligned}
 \dualp{B_{r,q}^{(\kappa)}v}{\Phi}_{(\cX_q)_{-1},D(\bbA_q')}
 &=\dualp{(\kappa-\bbA_{q,-1})D_{r,q}(\kappa)v}{\Phi}
 \\
 &=\dualp{D_{r,q}(\kappa)v}
          {(\kappa-\bbA_q')\Phi}_{\cX_q,\cX_q'}
 \\
 &=\dualp{v}
          {D_{r,q}(\kappa)'(\kappa-\bbA_q')\Phi}_{E_r,E_r'}.
\end{aligned}
\end{equation}
Consequently,
\begin{equation}\label{eq:Br-prime-generator}
 \bigl(B_{r,q}^{(\kappa)}\bigr)'\Phi
 =D_{r,q}(\kappa)'(\kappa-\bbA_q')\Phi
 \quad\text{in }E_r'.
\end{equation}
\end{proposition}

\begin{proof}
Put $Z=D_{r,q}(\kappa)v\in\cX_q$. By definition of the extrapolated
operator, the transpose of
\[
 \kappa-\bbA_{q,-1}:\cX_q\longrightarrow(\cX_q)_{-1}
\]
is the restriction
\[
 \kappa-\bbA_q':D(\bbA_q')\longrightarrow\cX_q'.
\]
Therefore the first equality in \eqref{eq:transpose-lifting-pairing} is the
definition of $B_{r,q}^{(\kappa)}$, and the second is the defining
extrapolation duality. Finally,
$D_{r,q}(\kappa):E_r\to\cX_q$ is bounded, so its Banach transpose maps
$\cX_q'$ into $E_r'$ and gives the third equality. Since the resulting
identity holds for every $v\in E_r$, it gives
\eqref{eq:Br-prime-generator}.
\end{proof}

\medskip
\noindent\textbf{PDE-specific identification of the observation.}
To use \eqref{eq:Br-prime-generator} in the rank test, we identify its boundary trace by
Green's formula. Suppose a transpose eigenfunction $\Phi$ gives a functional
$\cT_r\Phi\in U_r'$ such that
\begin{equation}\label{eq:application-observation-identification}
 \left[
 \dualp{D_{r,q}(\kappa)v}{(\kappa-\bbA_q')\Phi}_{\cX_q,\cX_q'}
 =\dualp{v}{\cT_r\Phi}_{U_r,U_r'}
 \quad\text{for every }v\in E_r
 \right]
 \quad\Longrightarrow\quad
 \bigl(B_{r,q}^{(\kappa)}\bigr)'\Phi
 =\left.\cT_r\Phi\right|_{E_r}.
\end{equation}
In each application we perform this calculation on smooth Hilbert-space adjoint
eigenfunctions. Comparison of eigenspaces then shows that their integral pairings give
every eigenfunctional of the fixed Banach realization. We can therefore use these
boundary traces in both the UCP and the Hautus matrices.

Only the transpose observation on the relevant eigenspaces is needed;
the full Banach transpose domain need not be computed. For a
direct dynamic-boundary channel, if
$B_{0,q}h=(0,h)$, then $B_{0,q}'(\phi,\phi_\Ga)$ is the restriction of
$\phi_\Ga$ to its actuator space, without any lifting or Green formula. In
the Cahn--Hilliard application, the PDE calculation in
\cref{prop:CH-transpose-new} identifies the lifted total-flux observation as
$-\tr\varphi$.

\subsection{Fractional lifting on the selected actuator spaces}\label{subsec:fractional-lifting}

We estimate the stationary lift in a fractional domain of the generator. The admissible
order depends on the initial compatibility threshold for the controlled boundary
relation.

\begin{assumption}[Fractional lifting on the selected actuator space]\label{ass:fractional-lifting-general}
Let $E_r\subset U_r$ be the finite-dimensional physical actuator space of the
$r$th static channel introduced in \cref{subsec:stationary-lifting}. For some
$\theta_r\in(0,1)$,
\begin{equation}\label{eq:fractional-lifting-hypothesis}
 (\kappa-\bbA_q)^{\theta_r}D_{r,q}(\kappa)
 \in\cL(E_r,\cX_q).
\end{equation}
\end{assumption}

Boundedness of $D_{r,q}(\kappa):E_r\to\cX_q$ alone gives
only the extrapolation estimate
\[
 B_{r,q}^{(\kappa)}=(\kappa-\bbA_{q,-1})D_{r,q}(\kappa)
 \in\cL(E_r,(\cX_q)_{-1}),
\]
The corresponding analytic smoothing estimate has a $t^{-1}$
bound near zero, which cannot be integrated in the stable-part
convolution. It also gives no bound of order less than one for
$D_{r,q}(\kappa)'\bbA_q'$ on the transpose side.

Assumption~\ref{ass:fractional-lifting-general} supplies a positive
fractional-domain gain. It reduces the extrapolation loss to
$1-\theta_r<1$, makes the corresponding smoothing kernel integrable, and
allows $D_{r,q}(\kappa)'\bbA_q'$ to be factored through the strict fractional
power $(\kappa-\bbA_q')^{1-\theta_r}$. The hypothesis is used below in
\cref{cor:shift-independence-smallness} for large-parameter smallness, in
\cref{thm:full-abstract-stabilization} for the stable-part convolution, and in
\cref{thm:adjoint-MR-general} for the transpose maximal-regularity
perturbation. It is verified for the Cahn--Hilliard total-flux channel in
\cref{prop:CH-lifting-fractional-new}.

The following interpolation criterion gives a sufficient fractional estimate.

\begin{lemma}[Trace-space criterion for a fractional lifting]
\label{lem:trace-space-fractional-lifting}
Let $X_1=D(\bbA_q)$ with its graph norm, let $U$ be a Banach input space,
and suppose that for some $\sigma\in(0,1)$ and $s\in[1,\infty]$,
\begin{equation}\label{eq:trace-space-lifting-criterion}
 D_{r,q}(\kappa)\in
 \cL\bigl(U,(\cX_q,X_1)_{\sigma,s}\bigr).
\end{equation}
Then, for every $0<\theta<\sigma$,
\begin{equation}\label{eq:trace-space-implies-fractional}
 (\kappa-\bbA_q)^\theta D_{r,q}(\kappa)
 \in\cL(U,\cX_q).
\end{equation}
In particular, \cref{ass:fractional-lifting-general} holds with any such
$\theta$.
\end{lemma}

\begin{proof}
Since $\theta<\sigma$, monotonicity and reiteration for the real interpolation
scale give
\[
 (\cX_q,X_1)_{\sigma,s}
 \hookrightarrow
 (\cX_q,X_1)_{\theta,1}.
\]
For every sectorial realization and every admissible reference shift,
\[
 (\cX_q,X_1)_{\theta,1}
 \hookrightarrow D((\kappa-\bbA_q)^\theta);
\]
see \cite{Haase2006,Lunardi2009}.  Composing these embeddings with
\eqref{eq:trace-space-lifting-criterion} proves
\eqref{eq:trace-space-implies-fractional}.
\end{proof}

\begin{remark}[A parameter-elliptic sufficient condition]
\label{rem:parameter-elliptic-fractional-criterion}
For a DPZ realization, the diagonal maximal-regularity initial space is
$(\cX_q,D(\bbA_q))_{1-1/q,q}$.  Suppose that the stationary lifting has the
Sobolev regularity of that initial space, satisfies all uncontrolled static
compatibilities and the initial regularity of $B_0y_0+C_0y_{0,\Ga}$ required by \cite[Corollary~2.3]{DenkPrussZacher2008} when $\kappa_0(q)>1/q$, and that the controlled $r$th boundary datum lies below its
time-zero compatibility threshold,
\begin{equation}\label{eq:controlled-channel-below-compatibility}
 \kappa_r(q)<\frac1q.
\end{equation}
Then the nonhomogeneous datum in the controlled boundary relation is not
encoded at $t=0$.  The parameter-dependent resolvent and trace estimates furnished by
parameter ellipticity for the stationary problem then give
\[
 D_{r,q}(\kappa):E_r
 \longrightarrow
 (\cX_q,D(\bbA_q))_{1-1/q,q}.
\]
By \cref{lem:trace-space-fractional-lifting}, every $0<\theta<1-1/q$ is admissible.
Above the displayed compatibility threshold a smaller $\theta$ can still be used if one
proves the corresponding fractional-domain embedding. For the Cahn--Hilliard flux the
diagonal initial trace space suffices.
\end{remark}

This immediately yields
\begin{equation}\label{eq:control-extrapolation-order}
 B_{r,q}^{(\kappa)}\in\cL(E_r,(\cX_q)_{-(1-\theta_r)}),
 \qquad 1-\theta_r<1.
\end{equation}
For Cahn--Hilliard the lifting estimate is proved in
\cref{prop:CH-lifting-fractional-new}. The direct dynamic input
acts in the state space.

Fix the large reference shift $\kappa_0\in\rho(\bbA_q)$ in the fractional and extrapolation norms. These norms are equivalent for different fixed admissible shifts. In the following estimate $\kappa$ varies and the norm on $(\cX_q)_{-\gamma}$ is kept fixed.

\begin{corollary}[Shift independence and large-parameter smallness]\label{cor:shift-independence-smallness}
For real $\kappa$ sufficiently large in the resolvent sector, set
\[
 B_{r,q}^{(\kappa)}=(\kappa-\bbA_{q,-1})D_{r,q}(\kappa).
\]
Assume \cref{ass:fractional-lifting-general} with exponent $\theta_r$ and put
$\gamma_r=1-\theta_r<1$. Then:
\begin{enumerate}
 \item \emph{Shift independence.} The operator $B_{r,q}^{(\kappa)}$ is
 independent of $\kappa$ on $E_r$. Its common value is denoted by $B_{r,q}$.
 \item \emph{Resolvent representation.} The lifting itself is recovered from
 the shift-independent control operator by
 \begin{equation}\label{eq:lifting-resolvent-representation}
  D_{r,q}(\kappa)=(\kappa-\bbA_{q,-1})^{-1}B_{r,q}
  \quad\text{in }\cL(E_r,\cX_q).
 \end{equation}
 \item \emph{Large-parameter decay.} With the extrapolation norm based on the
 fixed reference shift $\kappa_0$ specified above,
 \begin{equation}\label{eq:large-kappa-smallness-rigorous}
  \|D_{r,q}(\kappa)\|_{\cL(E_r,\cX_q)}
  \le C\kappa^{-\theta_r}
  \|B_{r,q}\|_{\cL(E_r,(\cX_q)_{-\gamma_r})}
  \longrightarrow0.
 \end{equation}
 \item \emph{Feedback invertibility.} For every fixed static-boundary
 feedback map $F\in\cL(\cX_q,E_r)$, $\kappa$ can be chosen so large that
 $I-D_{r,q}(\kappa)F$ is boundedly invertible on $\cX_q$.
\end{enumerate}
\end{corollary}

\begin{proof}
\emph{Step 1: shift independence.}
Fix $v\in E_r$, take two admissible shifts $\kappa_1$ and $\kappa_2$, and set
$Z_j=D_{r,q}(\kappa_j)v=(z_j,z_{\Ga,j})$ and
$W=Z_1-Z_2=(w,w_\Ga)$. 

For every uncontrolled static relation, the two liftings have zero boundary
datum, whereas in the controlled relation they have the same datum $v$.
Consequently,
\[
 B_\ell(x,D)w+C_\ell(x,D_\Ga)w_\Ga=0,
 \qquad \ell=1,\ldots,m,
\]
since the two prescribed values agree also for $\ell=r$.
The ambient bulk and surface Sobolev regularity is inherited from $Z_1$ and
$Z_2$. Moreover, subtracting their evolving-boundary equations shows that
\[
 B_0(x,D)w+C_0(x,D_\Ga)w_\Ga
 =-\kappa_1z_{\Ga,1}+\kappa_2z_{\Ga,2}
 \in W_q^{s_q}(\Ga;F).
\]
Thus every condition in \eqref{eq:DAq-bulk-surface} is satisfied and
$W\in D(\cA_q)=D(\bbA_q)$.

Recall that $\bbA_q=-\cA_q$. Hence the two components of
$(\kappa_1-\bbA_q)W=(\kappa_1+\cA_q)W$ are
\[
 (\kappa_1+A(x,D))w
 \quad\text{and}\quad
 \kappa_1w_\Ga+B_0(x,D)w+C_0(x,D_\Ga)w_\Ga.
\]
The bulk lifting equations give
\begin{align*}
 (\kappa_1+A)w
 &=(\kappa_1+A)z_1-(\kappa_1+A)z_2\\
 &=0-\bigl[(\kappa_2+A)z_2
             +(\kappa_1-\kappa_2)z_2\bigr]\\
 &=(\kappa_2-\kappa_1)z_2.
\end{align*}
Likewise, using both evolving-boundary lifting equations,
\begin{align*}
 &\kappa_1w_\Ga+B_0w+C_0w_\Ga\\
 &\quad=
 \bigl(\kappa_1z_{\Ga,1}+B_0z_1+C_0z_{\Ga,1}\bigr)
 -\bigl(\kappa_1z_{\Ga,2}+B_0z_2+C_0z_{\Ga,2}\bigr)\\
 &\quad=0-
 \bigl[\kappa_2z_{\Ga,2}+B_0z_2+C_0z_{\Ga,2}
       +(\kappa_1-\kappa_2)z_{\Ga,2}\bigr]\\
 &\quad=(\kappa_2-\kappa_1)z_{\Ga,2}.
\end{align*}
Combining these two componentwise calculations gives
\begin{equation}\label{eq:lifting-two-shift-identity}
 (\kappa_1-\bbA_q)W=(\kappa_2-\kappa_1)Z_2.
\end{equation}
Consequently, in $(\cX_q)_{-1}$,
\begin{align*}
 B_{r,q}^{(\kappa_1)}v-B_{r,q}^{(\kappa_2)}v
 &=(\kappa_1-\bbA_{q,-1})(Z_1-Z_2)
   +(\kappa_1-\kappa_2)Z_2\\
 &=(\kappa_2-\kappa_1)Z_2+(\kappa_1-\kappa_2)Z_2=0.
\end{align*}
Thus both the control and its transpose observation are
independent of the lifting shift.

\smallskip
\noindent\emph{Step 2: resolvent representation.}
The equality
$B_{r,q}=(\kappa-\bbA_{q,-1})D_{r,q}(\kappa)$ may now be solved for the
lifting, which gives \eqref{eq:lifting-resolvent-representation}.

\smallskip
\noindent\emph{Step 3: decay as $\kappa\to\infty$.}
Assumption~\ref{ass:fractional-lifting-general} gives
$B_{r,q}\in\cL(E_r,(\cX_q)_{-\gamma_r})$. On the extrapolation scale built
from the fixed reference shift $\kappa_0$, the sectorial resolvent estimate is
\[
 \|(\kappa-\bbA_{q,-1})^{-1}\|_{\cL((\cX_q)_{-\gamma_r},\cX_q)}
 \le C\kappa^{\gamma_r-1}=C\kappa^{-\theta_r},
\]
which, together with the resolvent representation, proves
\eqref{eq:large-kappa-smallness-rigorous}.

\smallskip
\noindent\emph{Step 4: invertibility.}
For fixed $F$, the preceding decay gives
$\|D_{r,q}(\kappa)F\|<1$ for all sufficiently large $\kappa$.
The Neumann series then gives the bounded inverse of
$I-D_{r,q}(\kappa)F$.
\end{proof}

The physical control is independent of $\kappa$. We may therefore assign the poles first and choose $\kappa$ afterwards to make the boundary factor invertible.

\begin{remark}[Several controlled static boundary relations]\label{rem:block-static-channels}
Several static inputs can be handled by the same lifting argument. Suppose that a finite set $J_{\rm st}$ of static boundary relations is controlled. For each $r\in J_{\rm st}$ let $E_r$ be a finite-dimensional space of physical boundary data for that relation and let $D_{r,q}(\kappa):E_r\to\cX_q$ be the corresponding lifting. Set
\[
 E_{\rm st}:=\bigoplus_{r\in J_{\rm st}}E_r,
 \qquad
 D_{\rm st}(\kappa)(e_r)_{r\in J_{\rm st}}
 :=\sum_{r\in J_{\rm st}}D_{r,q}(\kappa)e_r.
\]
If the individual liftings satisfy \eqref{eq:fractional-lifting-hypothesis} with exponents $\theta_r\in(0,1)$, then the block lifting satisfies the same estimate with any
\[
 0<\theta\le \min_{r\in J_{\rm st}}\theta_r.
\]
Writing $F_{\rm st}:\cX_q\to E_{\rm st}$ for the vector of feedback maps, all subsequent single-channel formulas apply to the block product $D_{\rm st}(\kappa)F_{\rm st}$. For sufficiently large $\kappa$, this product has norm smaller than one, so $I-D_{\rm st}(\kappa)F_{\rm st}$ is invertible. The strong closed-loop domain then contains, simultaneously, each controlled static relation with its corresponding feedback value. 
\end{remark}

\begin{remark}[Design space versus admissible input space]\label{rem:rough-versus-smooth}
The Hilbert boundary space, typically $L^2(\Ga)$, provides the
inner products for the rank calculation. Admissibility for the
evolution is a separate question. The profiles are chosen from
finite-dimensional spans of adjoint observations, and elliptic
regularity puts these spans in the required Sobolev input spaces.
Section~\ref{sec:spectral-decomp} makes this distinction explicit.
\end{remark}

\begin{remark}[Why the localization multiplier is smooth]
\label{rem:smooth-localization}
The cutoff does not improve the regularity of an eigenfunction-generated
profile; its purpose is to localize the profile without creating a jump at the
edge of the control patch. If $D\subset\Ga$ is a proper relatively open set with sufficiently regular
relative boundary, multiplication by $\mathbf 1_D$ on a fractional Sobolev
space has the local jump threshold $s<1/q$; see
\cite{MeyriesVeraar2015}. In particular, for the Cahn--Hilliard flux space,
\[
 s=1-\frac1q\ge\frac1q,
 \qquad 2\le q<5,
\]
with the critical $H^{1/2}$ endpoint at $q=2$, while the dynamic input space
has $s=3-1/q>1$. Unless a profile has additional vanishing at
$\partial_\Ga D$, a characteristic cutoff therefore destroys the required
input regularity. Choosing $\chi_s\in C_c^\infty(\Gc)$ guarantees bounded multiplication
on every Sobolev space used below.
\end{remark}

\subsection{Boundary-lifting factorization and the strong feedback domain}\label{subsec:boundary-factorization}

Let $J_{\rm st}$ index the controlled static relations. Their finite-dimensional space
of boundary data is
\[
 E_{\rm st}=\bigoplus_{r\in J_{\rm st}}E_r.
\]
For $e=(e_r)_{r\in J_{\rm st}}$, the component $e_r$ is prescribed in the $r$th
relation. For the full space $E_{\rm st}$, let
\[
 D_q(\kappa):E_{\rm st}\longrightarrow\cX_q
\]
be its stationary lifting, and put
\[
 B_{1,q}:=(\kappa-\bbA_{q,-1})D_q(\kappa)
 \in\cL(E_{\rm st},(\cX_q)_{-1}).
\]
The map $F_1\in\cL(\cX_q,E_{\rm st})$ is the static-boundary feedback: for a state
$Y$, the vector $F_1Y$ is the physical datum prescribed in the controlled
static relation or relations.

Let $E_{\rm dyn}$ be the finite-dimensional physical actuator space for
the direct dynamic-boundary channel. Its input operator
\[
 B_{2,q}\in\cL(E_{\rm dyn},\cX_q)
\]
is bounded on the bulk--surface state space, and
$F_2\in\cL(\cX_q,E_{\rm dyn})$ is the associated dynamic-boundary feedback.
The values $F_1Y$ and $F_2Y$ are already physical boundary profiles; when
the feedback is first constructed in coordinates, the corresponding
finite-dimensional profile-synthesis maps are included in $F_1$ and $F_2$.
Thus
$B_{1,q}$ is the extrapolation-space control operator associated with a
domain-changing static relation, whereas $B_{2,q}$ is a direct
dynamic-boundary control operator. The closed-loop generator is
\begin{equation}\label{eq:closed-loop-generator-extrap}
 \bbA_{F,q}
 :=\left(\bbA_{q,-1}+B_{1,q}F_1+B_{2,q}F_2\right)\big|_{\cX_q}.
\end{equation}
Since $B_{1,q}=(\kappa-\bbA_{q,-1})D_q(\kappa)$,
\begin{equation}\label{eq:boundary-factor-general}
\bbA_{F,q}
 =\bbA_{q,-1}(I-D_q(\kappa)F_1)+G_q,
 \qquad
 G_q=\kappa D_q(\kappa)F_1+B_{2,q}F_2.
\end{equation}
Both terms in $G_q$ are bounded and finite rank. The term that
requires the extrapolation space is $-\bbA_{q,-1}D_q(\kappa)F_1$.

If several static relations are controlled, write
$e=(e_r)_{r\in J_{\rm st}}\in E_{\rm st}$. By definition, the lifted pair
$D_q(\kappa)e=(z,z_\Ga)$ has boundary value $e_r$ in the $r$th controlled
relation,
\[
 B_r(x,D)z+C_r(x,D_\Ga)z_\Ga=e_r,
 \qquad r\in J_{\rm st},
\]
and has zero data in every uncontrolled static relation. Subtracting the lift therefore
restores the homogeneous boundary conditions.

\begin{proposition}[Strong feedback realization]\label{prop:strong-domain-general}
Assume $D_q(\kappa)F_1\in\cL(\cX_q)$, $B_{2,q}F_2\in\cL(\cX_q)$, and choose $\kappa$ so large that $I-D_q(\kappa)F_1$ is boundedly invertible. Then
\begin{equation}\label{eq:domain-factor-general}
 D(\bbA_{F,q})
 =\{Y\in\cX_q:(I-D_q(\kappa)F_1)Y\in D(\bbA_q)\}.
\end{equation}
Equivalently, among bulk--surface pairs with the ambient Sobolev regularity
and the evolving-boundary regularity required in
\eqref{eq:DAq-bulk-surface}, the controlled relations are
\[
 B_r(x,D)y+C_r(x,D_\Ga)y_\Ga=(F_1Y)_r,
 \qquad r\in J_{\rm st},
\]
and every uncontrolled static relation remains homogeneous. Here the formula
for a single controlled relation is read without the index $r$. The direct feedback changes only the evolving boundary equation. Moreover,
\begin{equation}\label{eq:transpose-domain-general}
 D(\bbA_{F,q}')=D(\bbA_q'),
 \qquad
 \bbA_{F,q}'=(I-D_q(\kappa)F_1)'\bbA_q'+G_q'.
\end{equation}
\end{proposition}

\begin{proof}

\smallskip
\noindent\emph{Step 1: membership of the action in the base space.}
From \eqref{eq:boundary-factor-general},
\[
 \bbA_{F,q}Y
 =\bbA_{q,-1}(I-D_q(\kappa)F_1)Y+G_qY.
\]
Because $G_qY\in\cX_q$, the closed-loop action belongs to $\cX_q$ if and
only if
$\bbA_{q,-1}(I-D_q(\kappa)F_1)Y\in\cX_q$. By definition of the
extrapolated operator,
\[
 \bbA_{q,-1}x\in\cX_q
 \quad\Longleftrightarrow\quad
 x\in D(\bbA_q),
 \qquad x\in\cX_q.
\]
Taking $x=(I-D_q(\kappa)F_1)Y$ proves
\[
 \bbA_{F,q}Y\in\cX_q
 \quad\Longleftrightarrow\quad
 (I-D_q(\kappa)F_1)Y\in D(\bbA_q),
\]
which is \eqref{eq:domain-factor-general}.

\smallskip
\noindent\emph{Step 2: the static boundary conditions of the feedback domain.}
We compute the boundary conditions in \eqref{eq:domain-factor-general}
by subtracting the lifted feedback datum.
Write $Y=(y,y_\Ga)$ and set
\[
 D_q(\kappa)F_1Y=(z,z_\Ga).
\]
For every $r\in J_{\rm st}$, the defining boundary property of the lifting
gives
\begin{align*}
 &B_r(x,D)(y-z)+C_r(x,D_\Ga)(y_\Ga-z_\Ga)\\
 &\qquad
 =B_r(x,D)y+C_r(x,D_\Ga)y_\Ga-(F_1Y)_r.
\end{align*}
For an uncontrolled static relation, the corresponding boundary expression
of $(z,z_\Ga)$ is zero. Hence the corrected pair
\[
 (I-D_q(\kappa)F_1)Y=(y-z,y_\Ga-z_\Ga)
\]
satisfies all homogeneous static relations in $D(\bbA_q)$ if and only if
$Y$ satisfies the displayed feedback relations for $r\in J_{\rm st}$ and
the original homogeneous conditions for every uncontrolled relation.
The stationary regularity of the lifting ensures that adding or
subtracting $(z,z_\Ga)$ preserves the ambient Sobolev class. Its evolving
boundary expression is $-\kappa z_\Ga$, which belongs to the surface
base space, so that regularity requirement is preserved as well. Thus the static relations, ambient Sobolev regularity, and evolving-boundary
regularity together are equivalent to the lifting domain in
\eqref{eq:domain-factor-general}.

\smallskip
\noindent\emph{Step 3: why the direct channel does not alter the domain.}
The term $B_{2,q}F_2$ belongs to $\cL(\cX_q)$ and is contained entirely in
$G_q$. It therefore affects the closed-loop differential expression, namely
the right-hand side of the evolving boundary equation, but it does not enter
the condition
$(I-D_q(\kappa)F_1)Y\in D(\bbA_q)$ that defines the domain.

\smallskip
\noindent\emph{Step 4: transpose domain and action.}
Since $I-D_q(\kappa)F_1$ is boundedly invertible, the inverse image of
the dense domain $D(\bbA_q)$ is dense. The composition below is closed:
convergence of $x_n$ and of its action implies convergence of
$(I-D_q(\kappa)F_1)x_n$, and closedness of $\bbA_q$ then applies.
Thus adding $G_q$ gives a closed densely defined operator. Moreover,
\[
 D(\bbA_{F,q}-G_q)
 =(I-D_q(\kappa)F_1)^{-1}D(\bbA_q),
 \qquad
 \bbA_{F,q}-G_q=\bbA_q(I-D_q(\kappa)F_1).
\]
If $\Phi\in D(\bbA_q')$, then for
$x\in (I-D_q(\kappa)F_1)^{-1}D(\bbA_q)$,
\[
 \dualp{\bbA_q(I-D_q(\kappa)F_1)x}{\Phi}
 =\dualp{x}{(I-D_q(\kappa)F_1)'\bbA_q'\Phi},
\]
so $\Phi$ belongs to the transpose domain and the asserted transpose formula
holds. Conversely, if $\Phi$ belongs to the transpose domain of
$\bbA_q(I-D_q(\kappa)F_1)$, then
\[
 |\dualp{\bbA_q(I-D_q(\kappa)F_1)x}{\Phi}|
 \le C\|x\|_{\cX_q},
 \qquad
 x\in(I-D_q(\kappa)F_1)^{-1}D(\bbA_q).
\]
Taking $x=(I-D_q(\kappa)F_1)^{-1}y$ with $y\in D(\bbA_q)$ and using the
boundedness of this inverse gives
$|\dualp{\bbA_qy}{\Phi}|\le C'\|y\|_{\cX_q}$; hence
$\Phi\in D(\bbA_q')$. Thus the transpose domain is
$D(\bbA_q')$, and the transpose action is
$(I-D_q(\kappa)F_1)'\bbA_q'$. Finally, adding the bounded operator $G_q$
changes neither the transpose domain nor the preceding argument and yields
\eqref{eq:transpose-domain-general}.
\end{proof}
\subsection{Time regularity of finite-dimensional boundary signals}

Write $F_{p,\varrho}^{\theta}(0,T;X)$ for the restriction of
$F_{p,\varrho}^{\theta}(\mathbb R;X)$ to $(0,T)$, where $X$ is a Banach space. Here $p$
is the time integrability exponent, $\theta$ the time smoothness and $\varrho$ the
dyadic summability index. The boundary data spaces in \cite{DenkHieberPruss2007}
prescribe fractional regularity in time as well as Sobolev regularity in space. Our
boundary signals are sums of fixed profiles with scalar coefficients in $W^{1,p}(0,T)$.
It suffices to estimate one such product.

\begin{lemma}[Separated boundary signals]\label{lem:separated-signal}
Let $1<p,q<\infty$, let $a\in W^{1,p}(0,T)$, and let
$g\in L^q(\Ga)\cap Z(\Ga)$, where $Z(\Ga)$ is a fixed Sobolev or Besov
space. Then, for every $0<\theta<1$ and every temporal microscopic index
$\varrho\in(1,\infty)$,
\[
 t\mapsto a(t)g
 \in F_{p,\varrho}^{\theta}(0,T;L^q(\Ga))
 \cap L^p(0,T;Z(\Ga)),
\]
with norm bounded by
$C\|a\|_{W^{1,p}(0,T)}
(\|g\|_{L^q}+\|g\|_{Z})$.
\end{lemma}

\begin{proof}
A bounded extension operator sends $W^{1,p}(0,T)$ into
$W^{1,p}(\mathbb R)$. For scalar functions and $1<p<\infty$,
\[
 W^{1,p}(\mathbb R)=F_{p,2}^{1}(\mathbb R)
\]
with equivalent norms. The strict loss of smoothness gives the
Triebel--Lizorkin embedding
\[
 F_{p,2}^{1}(\mathbb R)
 \hookrightarrow F_{p,\varrho}^{\theta}(\mathbb R),
 \qquad 0<\theta<1,
 \quad 1<\varrho<\infty.
\]
Restriction to $(0,T)$ therefore yields
\[
 \|a\|_{F_{p,\varrho}^{\theta}(0,T)}
 \le C\|a\|_{W^{1,p}(0,T)}.
\]
For an extension of $a$ to the real line and every temporal dyadic block,
\[
 \Delta_j(a(\cdot)g)=(\Delta_j a)(\cdot)g,
 \qquad
 \|\Delta_j(a(\cdot)g)(t)\|_{L^q(\Ga)}
 =|\Delta_j a(t)|\,\|g\|_{L^q(\Ga)}.
\]
The spatial norm therefore contributes only the factor
$\|g\|_{L^q(\Ga)}$ in the time norm. For the scalar embedding,
the pointwise $\ell^{\varrho}$ norm of
$(2^{j\theta}|\Delta_j a|)_{j\ge0}$ is bounded by the product of
the $\ell^{\varrho}$ norm of $(2^{-j(1-\theta)})_{j\ge0}$ and the
$\ell^2$ norm of $(2^j|\Delta_j a|)_{j\ge0}$. The first factor
is finite because $\theta<1$. Taking restriction norms gives
\[
 \|a(\cdot)g\|_{F_{p,\varrho}^{\theta}(0,T;L^q(\Ga))}
 \le C\|a\|_{W^{1,p}(0,T)}\|g\|_{L^q(\Ga)}.
\]
Finally,
\[
 \|a(\cdot)g\|_{L^p(0,T;Z(\Ga))}
 =\|a\|_{L^p(0,T)}\|g\|_{Z(\Ga)}
 \le C\|a\|_{W^{1,p}(0,T)}\|g\|_{Z(\Ga)}.
\]
Combining the two estimates proves the assertion.
\end{proof}

For a maximal-regularity solution, each feedback coefficient is in $W^{1,p}(0,T)$. Lemma~\ref{lem:separated-signal} gives the boundary-data regularity after multiplication by a fixed profile.

\subsection{Compactness and spectral structure}

Compact resolvent and sectoriality make the spectral subspace to the right of a prescribed vertical line finite dimensional.

\begin{proposition}[Compact resolvent]\label{prop:compact-realization}
Assume that $\Om$ is bounded. For the scalar and Cahn--Hilliard realizations below, the domain embedding
\[
 D(\cA_q)\hookrightarrow\cX_q
\]
is compact. Hence $\cA_q$ has compact resolvent, and $\bbA_q=-\cA_q$ has a discrete spectrum consisting of isolated eigenvalues of finite algebraic multiplicity. Only finitely many eigenvalues lie in any half-plane $\{\Ree z\ge-\omega\}$.
\end{proposition}

\begin{proof}
The resolvent maps $\cX_q$ continuously into $D(\cA_q)$. Rellich compactness in the bulk and on the compact boundary manifold gives compactness of the domain embedding and hence of the resolvent. The spectral conclusion is standard for compact-resolvent sectorial operators; see, e.g., \cite{EngelNagel2000}.
\end{proof}
\section{Critical spectral subspaces and projected boundary control systems}\label{sec:spectral-decomp}

Throughout this section, $X$ is a complex Banach space, $G:D(G)\subset X\to X$ generates an analytic semigroup, and $G$ has compact resolvent. The application is $G=\bbA_q=-\cA_q$ on a fixed bulk--surface state space.
The profiles must be chosen once for all eigenvalues in the critical half-plane. We
shall obtain them from the boundary observations of the corresponding adjoint
eigenvectors.

We use the extrapolation convention of Section~2.3 with $G$ in place of
$\bbA_q$. For a fixed real $\kappa_0$ to the right of the spectrum,
$X_{-\gamma}$ is the completion of $X$ in the norm
$\|x\|_{-\gamma}=\|(\kappa_0-G)^{-\gamma}x\|_X$, for
$0\le\gamma\le1$, with $X_0=X$. In particular,
$G_{-1}:X\to X_{-1}$ is the continuous extension of $G$; on $D(G)$ it
agrees with $G$. The extension lets us add a static boundary input to the evolution
equation in $X_{-1}$.

\subsection{The unstable/critical spectral decomposition}

Fix a desired spectral margin $\omega>0$ and define
\begin{equation}\label{eq:critical-set}
 \Lambda_\omega(G)
 :=\{\lambda\in\spec(G):\Ree\lambda\ge-\omega\}.
\end{equation}
This is a finite set. If it is empty, put $P_\omega=0$; otherwise let $\Gamma_\omega$ be a positively oriented contour surrounding exactly $\Lambda_\omega(G)$ and put
\begin{equation}\label{eq:Riesz-projection}
 P_\omega
 =\frac{1}{2\pi i}\int_{\Gamma_\omega}(z-G)^{-1}\,dz.
\end{equation}
Then
\begin{equation}\label{eq:spectral-splitting}
 X=X_\omega\oplus X_\omega^{\rm s},
 \qquad
 X_\omega=P_\omega X,
 \qquad
 X_\omega^{\rm s}=(I-P_\omega)X,
\end{equation}
and both subspaces are invariant under $G$. The first is finite dimensional and consists of the generalized eigenvectors associated with $\Lambda_\omega(G)$. We write
\[
 G_\omega=G|_{X_\omega},
 \qquad
 G_{\rm s}=G|_{X_\omega^{\rm s}}.
\]
By construction, the spectral bound of $G_{\rm s}$ is strictly smaller than $-\omega$.

Let $\lambda_1,\ldots,\lambda_M$ be the distinct eigenvalues in $\Lambda_\omega(G)$ and let
\begin{equation}\label{eq:geom-mults}
 \ell_i=\dim\Ker(\overline{\lambda_i}-G'),
 \qquad
 K=\begin{cases}\max_{1\le i\le M}\ell_i,&M\ge1,\\0,&M=0.\end{cases}
\end{equation}
When $M=0$, the critical space and all actuator families are zero, the
feedback is zero, and the full system already has the required spectral
margin. All subsequent critical-eigenspace conditions are then vacuous.
Choose bases
\begin{equation}\label{eq:adjoint-bases}
 \varepsilon^*_{i1},\ldots,\varepsilon^*_{i\ell_i}
 \quad\text{of}\quad
 \Ker(\overline{\lambda_i}-G').
\end{equation}
The critical space contains generalized eigenvectors, but the Hautus
test requires only the transpose eigenvectors in
\eqref{eq:adjoint-bases}.

\subsection{Boundary observations and control matrices}

Suppose the system has $r$ control families. For the $s$th family, let $U_s$
be its natural spatial input space and let $H_s$ be the Hilbert space used for
the finite-dimensional rank calculation. In the applications below,
$H_s=L^2(\Ga)$ with its usual inner product, taken linear in the first
argument.
We use only observations that belong to $H_s\cap U_s$. The choice of profiles uses the
inner product of $H_s$, and their admissibility is tested in $U_s$. No inclusion of the
full input space in $H_s$ is needed.

The interior Boussinesq design in \cite{LPTBoussDCDSB} uses $d-1$ fluid components and one thermal component. Here the columns likewise belong to distinct input families and are tested against the same adjoint eigenspace.

Let $B_s:U_s\to X_{-1}$ denote the boundary input before localization whenever it is defined on the full data space. The selection below uses only its pairing with critical eigenvectors on the test inputs in \eqref{eq:abstract-prelocalization-observation}. A static channel may instead be given by this pairing on test inputs and by its lifting on the candidate physical span. The two pairings must agree on that span. The evolution estimate $B_s:E_s\to X_{-\gamma_s}$ with $\gamma_s<1$ is required on the selected profiles. Let
$M_s$ be a fixed
localization operator satisfying
\begin{equation}\label{eq:abstract-localization-multiplier}
 M_s\in\cL(H_s),
 \qquad M_s=M_s^*\ge0,
 \qquad M_s\in\cL(U_s).
\end{equation}
The two realizations of $M_s$ are understood to agree on $H_s\cap U_s$.
When localization is not needed, $M_s=I$. The physical channel is
\begin{equation}\label{eq:abstract-physical-channel}
 \mathcal B_s:=B_sM_s.
\end{equation}

On each critical adjoint eigenspace assume that the transpose
observation of $B_s$ has a Hilbert representative
\[
 o_s(\varepsilon)\in H_s
\]
such that
\begin{equation}\label{eq:abstract-prelocalization-observation}
 \dualp{B_sf}{\varepsilon}
 =(f,o_s(\varepsilon))_{H_s}
\end{equation}
for $f$ in a test space $T_s\subset U_s\cap H_s$, with $o_s$ linear on the eigenspace. Assume that $T_s$ contains the observation-generated profiles and their localized images. If the input is defined throughout $U_s$, take $T_s=U_s\cap H_s$.
Here $\varepsilon$ is an arbitrary adjoint eigenvector in that
space, and $\varepsilon^*_{ij}$ denotes a chosen basis vector. For a lifted static channel, \eqref{eq:Br-prime-generator} determines the restriction of the observation to the lifting space. A Green identity can identify its representative on the larger test space before selection, as in \eqref{eq:application-observation-identification}. Since
$M_s$ is self-adjoint on $H_s$, the corresponding
physical observation is
\begin{equation}\label{eq:abstract-localized-observation}
 \dualp{\mathcal B_sf}{\varepsilon}
 =(M_sf,o_s(\varepsilon))_{H_s}
 =(f,M_so_s(\varepsilon))_{H_s}.
\end{equation}
Thus we select profiles from the observations $o_s(\varepsilon)$
and use $M_so_s(\varepsilon)$ to test the localized input.

For the bases in \eqref{eq:adjoint-bases}, write
\begin{equation}\label{eq:critical-observation-representatives}
 o_{s,ij}:=o_s(\varepsilon^*_{ij}),
 \qquad
 1\le i\le M,
 \quad 1\le j\le\ell_i.
\end{equation}

For profiles $f_{s1},\ldots,f_{sK}\in H_s$, define the
$\ell_i\times K$ matrices
\begin{equation}\label{eq:channel-matrices}
 W_i^{(s)}
 =\left[
 (f_{sk},M_so_{s,ij})_{H_s}
 \right]_{\substack{1\le j\le\ell_i\\1\le k\le K}},
 \qquad s=1,\ldots,r,
\end{equation}
and the combined matrix
\begin{equation}\label{eq:combined-matrix}
 \mathbb W_i
 =\left[W_i^{(1)}\mid W_i^{(2)}\mid\cdots\mid W_i^{(r)}\right]
 \in\C^{\ell_i\times rK}.
\end{equation}

\begin{assumption}[Boundary unique continuation/Hautus condition]\label{ass:UCP-Hautus}
For each $i=1,\ldots,M$,
\begin{equation}\label{eq:abstract-UCP-injective}
 \varepsilon\in\Ker(\overline{\lambda_i}-G'),
 \qquad
 M_so_s(\varepsilon)=0\ \text{in }H_s\ \text{for all }s,
 \quad\Longrightarrow\quad
 \varepsilon=0.
\end{equation}
\end{assumption}

On each critical adjoint eigenspace the joint observation is injective. Its matrix therefore has full row rank for a suitable choice of profiles.

\begin{lemma}[Rank consequence of the UCP]\label{lem:UCP-rank}
Under \cref{ass:UCP-Hautus}, the vectors
\[
 (M_1o_1(\varepsilon^*_{i1}),\ldots,
  M_ro_r(\varepsilon^*_{i1})),
 \ldots,
 (M_1o_1(\varepsilon^*_{i\ell_i}),\ldots,
  M_ro_r(\varepsilon^*_{i\ell_i}))
\]
are linearly independent in $H_1\oplus\cdots\oplus H_r$. Consequently,
for each fixed $i$, profiles (which may depend on $i$) can be chosen so that
\begin{equation}\label{eq:rank-combined}
 \rank\mathbb W_i=\ell_i.
\end{equation}
\end{lemma}

\begin{proof}
If a linear combination of the displayed observation vectors
with coefficients $c_j$ vanishes, set
$\varepsilon=\sum_jc_j\varepsilon^*_{ij}$. The linearity of $o_s$
gives $M_so_s(\varepsilon)=0$ for every $s$.
Assumption~\ref{ass:UCP-Hautus} gives $\varepsilon=0$, and the basis property
then gives $c_j=0$. The existence of profiles realizing full rank follows by
finite-dimensional dual separation.
\end{proof}

\subsection{Simultaneous selection from adjoint observations}

The profiles in \cref{lem:UCP-rank} may depend on the eigenvalue. To construct the
feedback in \cref{thm:critical-stabilization}, we must choose one tuple for all
critical eigenvalues. For channel $s$ we make the choice in the space
\begin{equation}\label{eq:observation-generated-spaces}
 \mathcal V_s
 :=\operatorname{span}
 \left\{
  o_{s,ij}:
  1\le i\le M,\ 1\le j\le\ell_i
 \right\}
 \subset H_s.
\end{equation}
We require the design space to consist of admissible profiles:
\begin{equation}\label{eq:abstract-design-admissibility}
 \mathcal V_s\subset U_s.
\end{equation}
In the applications, elliptic regularity of the adjoint eigenfunctions
gives this inclusion. If $f\in\mathcal V_s$, then $M_sf$ is the
corresponding physical localized boundary profile. Boundedness of $M_s$ on
$U_s$ ensures that $M_sf\in U_s$.

\begin{lemma}[Simultaneous selection of actuator profiles]\label{lem:observation-selection}
Assume \cref{ass:UCP-Hautus}. There are profiles
\begin{equation}\label{eq:observation-profiles-abstract}
 f_{sk}\in\mathcal V_s,
 \qquad
 s=1,\ldots,r,
 \quad k=1,\ldots,K,
\end{equation}
such that \eqref{eq:rank-combined} holds for all $i=1,\ldots,M$ simultaneously.
\end{lemma}

\begin{proof}
First restrict the rank test to the observation spans. Positivity of $M_s$ allows the choice $f=o_s(\varepsilon)$.
Fix $i$ and let
$\varepsilon=\sum_{j=1}^{\ell_i}c_j\varepsilon^*_{ij}$. Suppose that
\[
 (f,M_so_s(\varepsilon))_{H_s}=0
 \quad\text{for every }f\in\mathcal V_s
 \quad\text{and every }s.
\]
Because $o_s(\varepsilon)$ is a linear combination of the generators in
\eqref{eq:observation-generated-spaces}, it belongs to $\mathcal V_s$.
Choosing $f=o_s(\varepsilon)$ gives
\[
 0=(o_s(\varepsilon),M_so_s(\varepsilon))_{H_s}
 =\|M_s^{1/2}o_s(\varepsilon)\|_{H_s}^2,
 \qquad s=1,\ldots,r.
\]
Consequently $M_so_s(\varepsilon)=0$ for every $s$, and the UCP yields
$\varepsilon=0$. Hence the physical localized observation functionals remain
linearly independent after restriction to
$\mathcal V_1\oplus\cdots\oplus\mathcal V_r$, and profiles from these
spaces can be chosen so that $\rank\mathbb W_i=\ell_i$.

For a fixed $i$ we have found a tuple of full rank. To choose a single tuple for all
$i$, work in the product
\[
 \prod_{s=1}^r\mathcal V_s^K,
\]
where, for each $i$, some $\ell_i\times\ell_i$ minor of $\mathbb W_i$ is a nonzero
polynomial. Indeed, the minor is nonzero at the tuple found for this $i$. The full-rank
set for $\mathbb W_i$ is therefore open and dense. Intersecting these sets over the
finitely many $i$ gives a tuple of full rank at every critical eigenvalue.
\end{proof}

\begin{remark}[Number of controls]\label{rem:number-controls}
We have used $K=\max_i\ell_i$ profiles per family, hence at most $rK$
scalar coefficients. As for the localized interior Oseen controls in \cite{LPTNSAMO} and the boundary-based controls in \cite{LasieckaPriyasadTriggianiARMA2021}, this sufficient count depends on geometric multiplicity. Compact
resolvent makes $K=K(\omega)<\infty$ for each chosen margin $\omega>\beta$; it need not remain bounded as $\beta\to\infty$. The total
$rK$ need not be minimal. Whenever the combined matrices
\eqref{eq:combined-matrix} have full rank with fewer columns, the
corresponding actuator families can be reduced.
\end{remark}

\subsection{Projected dynamics}

The selected profiles in $\mathcal V_s$ must now be inserted in the
evolution equation. Their localized images span the physical actuator
space
\begin{equation}\label{eq:physical-actuator-space}
 E_s:=\operatorname{span}\{M_sf_{s1},\ldots,M_sf_{sK}\}\subset U_s.
\end{equation}
Let $B_s:E_s\to X_{-\gamma_s}$ be the boundary input on this selected span. The candidate span $M_s\mathcal V_s$ contains $E_s$. Define the pre-localization synthesis map
\begin{equation}\label{eq:finite-control-expansion}
 \mathcal G_s\alpha_s=\sum_{k=1}^K\alpha_{sk}f_{sk},
 \qquad \alpha_s=(\alpha_{s1},\ldots,\alpha_{sK})\in\C^K,
\end{equation}
and put
\begin{equation}\label{eq:physical-synthesis-map}
 \widehat{\mathcal G}_s:=M_s\mathcal G_s:\C^K\longrightarrow E_s.
\end{equation}
The finite-dimensional physical input operator is
\begin{equation}\label{eq:finite-physical-input}
 \widehat B_s
 :=B_s\widehat{\mathcal G}_s
 =B_sM_s\mathcal G_s
 =\mathcal B_s\mathcal G_s:
 \C^K\longrightarrow X_{-\gamma_s}.
\end{equation}
The equation is written in $X_{-1}$ so that the static inputs
and the extended generator $G_{-1}$ act in the same space:
\begin{equation}\label{eq:abstract-control-system}
 Y'(t)=G_{-1}Y(t)+\sum_{s=1}^r\widehat B_s\alpha_s(t).
\end{equation}
In the stable differential equation below and in \eqref{eq:triangular-closed-loop}, $G_{\rm s}$ acting on a base-space state denotes its extrapolation $(G_{\rm s})_{-1}$. In the mild formula its semigroup acts on the projected input by extrapolation.

Applying $P_\omega$ and $I-P_\omega$ gives
\begin{subequations}\label{eq:projected-systems}
\begin{align}
 Y_\omega'(t)&=G_\omega Y_\omega(t)
 +\sum_{s=1}^rP_\omega\widehat B_s\alpha_s(t),\label{eq:critical-projected}\\
 Y_{\rm s}'(t)&=G_{\rm s}Y_{\rm s}(t)
 +\sum_{s=1}^r(I-P_\omega)\widehat B_s\alpha_s(t).\label{eq:stable-projected}
\end{align}
\end{subequations}
The Riesz projection commutes with the fractional powers of
$\kappa_0-G$, so it extends to $X_{-\gamma}$ with the same
finite-dimensional range. Each critical adjoint eigenvector
is fixed by $P_\omega'$. Pairing a projected input with such
a vector therefore gives the entries in \eqref{eq:channel-matrices}.
This proves that \eqref{eq:rank-combined} is the Hautus test
for the critical system.
\section{Finite-dimensional rapid stabilization}\label{sec:finite-dim}

The feedback depends only on the critical projection. Once its poles are assigned, the
stable equation has this decaying finite-dimensional component as its forcing. For a
lifted input we need the order of the convolution kernel near zero.

\subsection{Controllability of the critical subsystem}

Let the profiles be chosen as in \cref{lem:observation-selection}. Denote by
\[
 \mathbb B_\omega
 :=P_\omega(\widehat B_1,\ldots,\widehat B_r):
 \C^{rK}\longrightarrow X_\omega
\]
the finite-dimensional input operator obtained by projecting all selected channels onto $X_\omega$. The rank conditions \eqref{eq:rank-combined} are equivalent to the finite-dimensional Hautus test
\begin{equation}\label{eq:Hautus-critical}
 \Ker(\overline\lambda-G_\omega')\cap\Ker\mathbb B_\omega'=\{0\},
 \qquad \lambda\in\spec(G_\omega).
\end{equation}
Hence $(G_\omega,\mathbb B_\omega)$ is controllable.

\begin{theorem}[Rapid stabilization of the critical dynamics]\label{thm:critical-stabilization}
Let $\gamma_1>0$ be arbitrary. There exists a feedback
\begin{equation}\label{eq:finite-feedback-critical}
 \mathbb F_\omega^0\in\cL(X_\omega,\C^{rK})
\end{equation}
such that
\begin{equation}\label{eq:critical-decay}
 \|e^{t(G_\omega+\mathbb B_\omega\mathbb F_\omega^0)}\|_{\cL(X_\omega)}
 \le C_{\gamma_1}e^{-\gamma_1t},
 \qquad t\ge0.
\end{equation}
The feedback may be written componentwise as
\begin{equation}\label{eq:feedback-components}
 \alpha_{sk}(t)
 =\dualp{Y_\omega(t)}{p_{sk}}_{X_\omega,X_\omega'},
 \qquad p_{sk}\in X_\omega',
\end{equation}
for $s=1,\ldots,r$ and $k=1,\ldots,K$.
\end{theorem}

\begin{proof}
The finite-dimensional pair is controllable by \eqref{eq:Hautus-critical}. Classical pole assignment places the spectrum of $G_\omega+\mathbb B_\omega\mathbb F_\omega^0$ in $\{\Re z<-\gamma_1\}$. Since the space is finite dimensional, the semigroup estimate follows. Choosing coordinates in the control space yields \eqref{eq:feedback-components}.
\end{proof}

Define the full-state feedback
\begin{equation}\label{eq:full-feedback-projection}
 \mathbb F_\omega=\mathbb F_\omega^0P_\omega.
\end{equation}
Thus the boundary controls depend only on the critical spectral projection.

\subsection{Stabilization of the full analytic system}

Put
\[
 \mathbb B=(\widehat B_1,\ldots,\widehat B_r):\C^{rK}\to X_{-\gamma},
 \qquad
 \gamma=\max_s\gamma_s<1.
\]
With this choice of $\mathbb B$, the full closed-loop generator is
\begin{equation}\label{eq:G-F-full}
 G_F=(G_{-1}+\mathbb B\mathbb F_\omega)|_X.
\end{equation}

Lasiecka, Priyasad and Triggiani \cite[Sections~5--6]{LPTMHDRMS} estimate the stable
velocity--magnetic component after pole assignment for the linearized MHD system with
interior controls. Here a lifted boundary input introduces the additional factor
$t^{-\gamma}$ near zero.

\begin{theorem}[Full stabilization with direct and lifted boundary inputs]\label{thm:full-abstract-stabilization}
Assume that $X$ is reflexive and UMD, that $G$ is analytic with compact resolvent, and that $-G$ has maximal $L^p$-regularity for some $p\in(1,\infty)$. Assume also that the combined UCP \eqref{eq:abstract-UCP-injective} holds on $\Lambda_\omega(G)$. Suppose that the selected controls consist of finitely many lifted static boundary channels, bundled as the block operator
\[
 B_1=(\kappa-G_{-1})D(\kappa)
\]
as in \cref{rem:block-static-channels}, together with any finite number of
direct dynamic-boundary channels, each bounded on the bulk--surface state
space. When the static block is present, assume
\[
 (\kappa-G)^\theta D(\kappa)\in\cL(E_{\rm st},X)
 \quad\text{for some }\theta\in(0,1),
\]
and choose $\kappa$ so that $I-D(\kappa)F_1$ is boundedly invertible. Let $G_F$ be the closed-loop realization associated with the finite-dimensional pole-assignment feedback and choose $\gamma_1>\omega$. Then $G_F$ generates an analytic semigroup. For every $0<\omega_0<\omega$,
\begin{equation}\label{eq:full-decay-abstract}
 \|e^{tG_F}\|_{\cL(X)}
 \le M_{\omega_0}e^{-\omega_0t},
 \qquad t\ge0.
\end{equation}
\end{theorem}

\begin{proof}
The finite-interval part of \cref{thm:adjoint-MR-general} gives analytic generation and maximal regularity before the decay estimate is used. In the purely direct case we take $D=F_1=0$.
The projected closed-loop equations then have the triangular form
\begin{equation}\label{eq:triangular-closed-loop}
 \begin{cases}
 Y_\omega'=(G_\omega+\mathbb B_\omega\mathbb F_\omega^0)Y_\omega,\\
 Y_{\rm s}'=G_{\rm s}Y_{\rm s}
 +(I-P_\omega)\mathbb B\mathbb F_\omega^0Y_\omega.
 \end{cases}
\end{equation}
The first component satisfies \eqref{eq:critical-decay}. If a lifted static
block is present, take $\gamma=1-\theta<1$; the direct dynamic-boundary
channels have extrapolation order $0$, so the combined input still acts into
$X_{-\gamma}$. If no lifted static block is present, take $\gamma=0$. The analytic smoothing estimate controls small times on the
stable space. For large times its exponential decay at a rate
strictly greater than $\omega_0$ absorbs the factor $t^{-\gamma}$.
Thus for $0<\omega_0<\omega$,
\begin{equation}\label{eq:stable-smoothing}
 \|e^{tG_{\rm s}}(I-P_\omega)\|_{\cL(X_{-\gamma},X)}
 \le Ct^{-\gamma}e^{-\omega_0t},
 \qquad t>0.
\end{equation}
Variation of constants gives
\begin{align*}
 Y_{\rm s}(t)
 ={}&e^{tG_{\rm s}}Y_{\rm s}(0)\\
 &+\int_0^te^{(t-s)G_{\rm s}}
 (I-P_\omega)\mathbb B\mathbb F_\omega^0Y_\omega(s)\,ds.
\end{align*}
Using \eqref{eq:critical-decay} and \eqref{eq:stable-smoothing}, the integral is bounded by
\[
 C e^{-\omega_0t}\|Y_\omega(0)\|
 \int_0^t(t-s)^{-\gamma}e^{-(\gamma_1-\omega_0)s}\,ds
 \le C'e^{-\omega_0t}\|Y_\omega(0)\|.
\]
For $t-s<1$ the integral is bounded by
$\int_0^1 r^{-\gamma}\,dr$; for $t-s\ge1$ it is bounded by
$(\gamma_1-\omega_0)^{-1}$. The homogeneous term on the stable
space has the same decay. These estimates on the dense generator
domain extend to $X$ and prove \eqref{eq:full-decay-abstract}.
\end{proof}

\begin{remark}[Arbitrary decay rate]\label{rem:arbitrary-rate}
Given a desired rate $\beta>0$, take $\omega>\beta$, include all eigenvalues in $\{\Re z\ge-\omega\}$ in the critical subspace, and place the finite-dimensional poles to the left of $-\gamma_1$ with $\gamma_1>\omega$. Then \eqref{eq:full-decay-abstract} holds with $\omega_0=\beta$.
This requires the UCP and profile-selection hypotheses on the enlarged
set $\Lambda_\omega(G)$. In both PDE
applications below the UCP is proved for every eigenvalue, so the construction
is available for every prescribed $\beta$.
\end{remark}

\subsection{Real feedback}

For a real system with real input operators and cutoffs, conjugation exchanges the root spaces at $\lambda$ and $\overline\lambda$. Their sum over the critical spectrum is invariant. In the applications the Hilbert representatives also commute
with conjugation, so the design spaces have real forms. Choose a real basis for the real form of
each design space. In these coordinates a nonzero minor from
\cref{lem:observation-selection} cannot vanish identically on the
real tuples: a polynomial in complex coordinates that vanishes
on all real tuples is identically zero. The same finite
intersection argument therefore selects real profiles. Since
$P_\omega$ commutes with conjugation, the critical realization
has real matrices in a real basis. Assigning poles in a
conjugation-invariant set gives a real feedback.
\section{The full closed-loop generator and maximal regularity}\label{sec:full-stability}

The decay estimate in \cref{thm:full-abstract-stabilization} requires a semigroup on
the feedback domain. For a static input, \cref{prop:strong-domain-general} identifies
that domain. We obtain generation and finite-interval maximal regularity from the
resolvent estimate for the transpose in \cref{thm:adjoint-MR-general}. Once the decay
estimate is available, it gives maximal regularity on the half-line.

\subsection{Boundary-lifting representation of the closed-loop generator}

We insert the selected feedback in the lifting representation of Section~2. Let $X$ be a reflexive UMD space, let $\bbA:D(\bbA)\subset X\to X$ generate an analytic semigroup, and assume that $-\bbA$ has maximal $L^p$-regularity. Retain the finite-dimensional physical input spaces $E_{\rm st}$ and $E_{\rm dyn}$ from Section~2.7. The former collects all controlled static relations, as in \cref{rem:block-static-channels}. The static block is represented by a lifting $D(\kappa):E_{\rm st}\to X$ and
\[
 B_1=(\kappa-\bbA_{-1})D(\kappa),
\]
whereas $B_2\in\cL(E_{\rm dyn},X)$ is a direct dynamic-boundary channel, bounded on
the bulk--surface state space. For bounded feedbacks
$F_1\in\cL(X,E_{\rm st})$ and $F_2\in\cL(X,E_{\rm dyn})$ define
\begin{equation}\label{eq:abstract-closed-loop}
 \bbA_F
 =\left(\bbA_{-1}+B_1F_1+B_2F_2\right)|_X.
\end{equation}
By \cref{prop:strong-domain-general}, after increasing $\kappa$ if necessary,
\begin{equation}\label{eq:abstract-boundary-factor-full}
 \bbA_F=\bbA(I-D(\kappa)F_1)+G,
 \qquad
 G=\kappa D(\kappa)F_1+B_2F_2,
\end{equation}
with
\begin{equation}\label{eq:abstract-feedback-domain-full}
 D(\bbA_F)=\{x\in X:x-D(\kappa)F_1x\in D(\bbA)\}.
\end{equation}
For the Oseen operator this factorization is used in
\cite[Sections~5--6]{LasieckaPriyasadTriggianiARMA2021}. Here $D(\kappa)F_1$ lifts the
static feedback data into the bulk--surface space.

\subsection{Maximal regularity after taking the transpose}\label{subsec:MR-adjoint}

By \cref{prop:strong-domain-general}, the transpose has domain $D(\bbA')$. On that
domain we need a fractional estimate only for $D(\kappa)'\bbA'$.

\begin{theorem}[Adjoint fractional-perturbation theorem]\label{thm:adjoint-MR-general}
Assume:
\begin{enumerate}
 \item $X$ is reflexive and UMD, and $-\bbA$ has maximal $L^p$-regularity on $X$;
 \item $I-D(\kappa)F_1$ is boundedly invertible;
 \item for some $\theta\in(0,1)$,
 \begin{equation}\label{eq:abstract-D-fractional-full}
  (\kappa-\bbA)^\theta D(\kappa)\in\cL(E_{\rm st},X);
 \end{equation}
 \item $G\in\cL(X)$.
\end{enumerate}
Then $-\bbA_F$ has maximal $L^p$-regularity on every finite interval. If $e^{t\bbA_F}$ is exponentially stable, maximal regularity holds on $(0,\infty)$ and
\begin{equation}\label{eq:MR-halfline}
 \|Y'\|_{L^p(0,\infty;X)}
 +\|\bbA_FY\|_{L^p(0,\infty;X)}
 \le C\|f\|_{L^p(0,\infty;X)}
\end{equation}
for $Y'-\bbA_FY=f$, $Y(0)=0$.
\end{theorem}

\begin{proof}
The argument follows the transpose method for boundary feedback in \cite{LasieckaPriyasadTriggianiJDE2021} and its Oseen realization in \cite[Section~6, Theorem~6.1]{LasieckaPriyasadTriggianiARMA2021}. Here the required fractional estimate concerns the lifting of the controlled static relation.

\smallskip
\noindent\emph{Step 1: transpose domain and algebraic form.}
By \cref{prop:strong-domain-general},
\begin{equation}\label{eq:AF-transpose-form}
 D(\bbA_F')=D(\bbA'),
 \qquad
 \bbA_F'=(I-D(\kappa)F_1)'\bbA'+G'.
\end{equation}
Hence
\begin{equation}\label{eq:AF-transpose-perturb}
 \bbA_F'=\bbA'+\Pi,
 \qquad
 \Pi=-F_1'D(\kappa)'\bbA'+G'.
\end{equation}

\smallskip
\noindent\emph{Step 2: factor the unbounded transpose term.}
The fractional lifting estimate \eqref{eq:abstract-D-fractional-full} and sectorial duality give
\begin{equation}\label{eq:Dprime-fractional-full}
 D(\kappa)'(\kappa-\bbA')^\theta
 \in\cL(X',E_{\rm st}').
\end{equation}
Here the composition is initially defined on
$D((\kappa-\bbA')^\theta)$ and is extended boundedly to $X'$;
its extension is
$[(\kappa-\bbA)^\theta D(\kappa)]'$.
Using $\bbA'=\kappa-(\kappa-\bbA')$,
\begin{align}
 D(\kappa)'\bbA'
 ={}&\kappa D(\kappa)'
 -D(\kappa)'(\kappa-\bbA')\nonumber\\
 ={}&\kappa D(\kappa)'
 -\bigl[D(\kappa)'(\kappa-\bbA')^\theta\bigr]
 (\kappa-\bbA')^{1-\theta}.
 \label{eq:Dprime-factor-full}
\end{align}
Thus $\Pi$ extends from $D(\bbA')$ to the fractional domain and
satisfies
\begin{equation}\label{eq:Pi-fractional-bound}
 \|\Pi\Phi\|_{X'}
 \le C\|(\kappa-\bbA')^{1-\theta}\Phi\|_{X'}+C\|\Phi\|_{X'},
 \qquad \Phi\in D((\kappa-\bbA')^{1-\theta}).
\end{equation}

\smallskip
\noindent\emph{Step 3: the perturbation on the transpose space.}
Choose a real shift $a$ so that $a-\bbA$ is invertible and
$\cR$-sectorial with angle less than $\pi/2$. This follows from
finite-interval maximal regularity on the UMD space. Adjoints of
$\cR$-bounded families remain $\cR$-bounded on the dual of a UMD
space, so $a-\bbA'$ has the same property; see
\cite{KunstmannWeis2004}. The fractional domains for
$a-\bbA'$ and $\kappa-\bbA'$ agree with equivalent norms, for
these fixed admissible shifts. By the sectorial moment inequality,
\[
 \|(a-\bbA')^{1-\theta}\Phi\|_{X'}
 \le C\|(a-\bbA')\Phi\|_{X'}^{1-\theta}
       \|\Phi\|_{X'}^\theta,\qquad \Phi\in D(\bbA').
\]
Consequently \eqref{eq:Pi-fractional-bound} and Young's inequality
give, for every $\epsilon>0$,
\[
 \|\Pi\Phi\|_{X'}
 \le \epsilon\|(a-\bbA')\Phi\|_{X'}+C_\epsilon\|\Phi\|_{X'}.
\]
The $\cR$-sectorial perturbation theorem
\cite[Theorem~1 and Corollary~2]{KunstmannWeis2001} applies to
$a-\bbA'$ with the perturbation $-\Pi$ of relative bound zero:
a sufficiently large further positive shift gives an
$\cR$-sectorial operator of angle less than $\pi/2$ on $D(\bbA')$.
This operator is $b-\bbA_F'$ for some $b\ge a$. The shifts $a$
and $b$ are used in the resolvent proof and do not change the
lifting parameter $\kappa$ or the feedback.

\smallskip
\noindent\emph{Step 4: return to the original operator.}
By \cref{prop:strong-domain-general}, $\bbA_F$ is closed and densely defined.
Reflexivity identifies it with its double transpose. Duality of the resolvent families
gives $\cR$-sectoriality of $b-\bbA_F$ and hence maximal $L^p$-regularity by Weis'
characterization. Removing the scalar shift gives analytic generation by $\bbA_F$ and
maximal regularity of $-\bbA_F$ on finite intervals, as in
\cite[Theorem~6.1]{LasieckaPriyasadTriggianiARMA2021}.

For the half-line, let $f\in L^p(0,\infty;X)$ and let $Y$ be
the zero-initial-value mild solution. Exponential stability and
Young's convolution inequality give
$\|Y\|_{L^p(0,\infty;X)}\le C\|f\|_{L^p(0,\infty;X)}$.
On $(0,1)$ use finite-interval maximal regularity. For an integer
$j\ge1$, multiply $Y$ on $(j-1,j+1)$ by a translate of a fixed
smooth cutoff that vanishes near the left endpoint and equals one
on $[j,j+1]$. The product has zero initial value and forcing
equal to the cutoff times $f$ plus its derivative times $Y$.
The estimate on an interval of length two, translated in time,
therefore bounds the $L^p(j,j+1;X)$ norms of $Y'$ and $\bbA_FY$
by a constant times the norms of $f$ and $Y$ on $(j-1,j+1)$.
Summing the $p$th powers uses only the bounded overlap of these
intervals and gives \eqref{eq:MR-halfline}. In particular the
zero-initial-trace space is
\[
 {}_0W^{1,p}(\R_+;X)\cap L^p(\R_+;D(\bbA_F)),\qquad
 {}_0W^{1,p}(\R_+;X)=\{Y\in W^{1,p}(\R_+;X):Y(0)=0\}.
\]
For an admissible nonzero initial state one first subtracts a
maximal-regularity trace extension supported near $t=0$.
\end{proof}

\begin{remark}[Regularity of the direct dynamic feedback]\label{rem:direct-channel-MR}
The direct term $B_2F_2$ is bounded on $X$, so its transpose is bounded on $X'$. Only $D(\kappa)'\bbA'$ requires a fractional estimate.
\end{remark}

\subsection{Abstract stabilization theorems}

In both theorems below the channels satisfy \eqref{eq:abstract-localization-multiplier} and \eqref{eq:abstract-prelocalization-observation}.

\begin{theorem}[Direct dynamic-boundary feedback]\label{thm:abstract-direct-closed-loop}
Fix $q\in(1,\infty)$ and let $\bbA_q=-\cA_q$ be an analytic
bulk--surface generator with compact resolvent on the UMD space $\cX_q$.
Assume that $-\bbA_q$ has maximal $L^{p_0}$-regularity for some
$p_0\in(1,\infty)$; equivalently on a UMD space, it has maximal
$L^p$-regularity for every $p\in(1,\infty)$. Let $\beta>0$ be prescribed,
choose $\omega>\beta$, and suppose that all control channels act in dynamic
boundary equations. Assume:
\begin{enumerate}
 \item the combined physical transpose observations satisfy the UCP
 \eqref{eq:abstract-UCP-injective} on every adjoint eigenspace associated
 with $\Lambda_\omega(\bbA_q)$;
 \item for each channel, $\mathcal V_s\subset U_s$, the localization
 operator $M_s$ is bounded on $U_s$, and the physical control map
 \[
  B_sM_s:\mathcal V_s\longrightarrow\cX_q
 \]
 is bounded.
\end{enumerate}
Then there exist design profiles $f_{sk}\in\mathcal V_s$, physical profiles
$M_sf_{sk}$, and a finite-rank feedback such that
\begin{enumerate}
 \item the closed-loop generator $\bbA_{F,q}=\bbA_q+BF$ has domain $D(\bbA_{F,q})=D(\bbA_q)$ and generates an analytic semigroup satisfying
 \[
  \|e^{t\bbA_{F,q}}\|_{\cL(\cX_q)}\le M_\beta e^{-\beta t},\qquad t\ge0;
 \]
 \item the number of profiles in each control family can be chosen no larger than the largest geometric multiplicity of the critical eigenvalues;
 \item $-\bbA_{F,q}$ has maximal $L^p$-regularity for every $p\in(1,\infty)$ on finite intervals and on $(0,\infty)$;
 \item for $Y_0\in(\cX_q,D(\bbA_q))_{1-1/p,p}$ and $f\in L^p(0,T;\cX_q)$, the closed-loop equation has a unique solution in
 \[
  W^{1,p}(0,T;\cX_q)\cap L^p(0,T;D(\bbA_q)).
 \]
\end{enumerate}
\end{theorem}

\begin{proof}
The UCP implies the finite-dimensional Hautus condition on every critical
eigenspace. By \cref{lem:observation-selection}, one tuple of profiles from
the spaces $\mathcal V_s$ realizes all rank conditions simultaneously.
Classical pole assignment moves the critical eigenvalues to the left of an
arbitrarily prescribed line. Since every channel is bounded, the closed-loop
operator is the bounded finite-rank perturbation $\bbA_q+BF$ on the unchanged
domain $D(\bbA_q)$. Bounded perturbation preserves analytic generation and
finite-interval maximal regularity. The triangular critical/stable
decomposition in \cref{thm:full-abstract-stabilization} gives the prescribed
decay, and exponential stability then extends maximal regularity to
$(0,\infty)$ by the half-line result used in
\cref{thm:adjoint-MR-general}.
\end{proof}

We now allow a control in a static boundary relation. Its observation can detect an
eigenfunction missed by the dynamic input, and the feedback value enters the strong
domain.

\begin{theorem}[Augmentation by lifted static boundary controls]\label{thm:abstract-closed-loop}
Fix $q\in(1,\infty)$ and let $\bbA_q=-\cA_q$ be an analytic bulk--surface
generator with compact resolvent on the reflexive UMD space $\cX_q$. Assume
that $-\bbA_q$ has maximal $L^{p_0}$-regularity for some $p_0\in(1,\infty)$,
equivalently maximal $L^p$-regularity for every $p\in(1,\infty)$. Let
$\beta>0$ be prescribed and choose $\omega>\beta$. In addition to finitely
many direct dynamic-boundary channels, bounded on $\cX_q$, allow finitely many controlled
static boundary relations. Bundle the latter into the block lifting
$D(\kappa):E_{\rm st}\to\cX_q$ described in \cref{rem:block-static-channels}, with the stationary solvability and ambient Sobolev regularity of \cref{subsec:stationary-lifting} at every sufficiently large real shift, where $E_{\rm st}$ is the direct sum of the localized candidate spaces $M_s\mathcal V_s$ over the static channels. Assume:
\begin{enumerate}
 \item the combined physical transpose observations satisfy the UCP
 \eqref{eq:abstract-UCP-injective} on every adjoint eigenspace associated
 with $\Lambda_\omega(\bbA_q)$;
 \item for each channel, $\mathcal V_s\subset U_s$ and $M_s$ is bounded on $U_s$;
 \item for some $\theta\in(0,1)$ the block lifting satisfies
 \[
  (\kappa-\bbA_q)^\theta D(\kappa)\in\cL(E_{\rm st},\cX_q);
 \]
 \item every direct dynamic channel acts boundedly in $\cX_q$;
\end{enumerate}
Then there exist finitely many design profiles selected from the spaces
$\mathcal V_s$, the corresponding actuator profiles, and a finite-rank
feedback such that
\begin{enumerate}
 \item $\bbA_{F,q}$ generates an analytic semigroup and
 \[
  \|e^{t\bbA_{F,q}}\|_{\cL(\cX_q)}\le M_\beta e^{-\beta t};
 \]
 \item $D(\bbA_{F,q})$ is the strong Sobolev domain in which each controlled static boundary relation is replaced by its feedback value;
 \item $-\bbA_{F,q}$ has maximal $L^p$-regularity for every $p\in(1,\infty)$ on finite intervals and on $(0,\infty)$;
 \item for $Y_0\in(\cX_q,D(\bbA_{F,q}))_{1-1/p,p}$ and $f\in L^p(0,T;\cX_q)$, the closed-loop equation has a unique solution in
 \[
  W^{1,p}(0,T;\cX_q)\cap L^p(0,T;D(\bbA_{F,q})).
 \]
\end{enumerate}
\end{theorem}

\begin{proof}
The UCP and \cref{lem:observation-selection} give one family of profiles
satisfying all critical rank conditions. We choose the pole-assignment
feedback with these profiles before fixing the lifting shift.

By assumption~(2), each selected actuator profile $M_sf_{sk}$ belongs to $U_s$. Their span $E_s$ in \eqref{eq:physical-actuator-space} is contained in $M_s\mathcal V_s$. For each static channel, restricting the lifting to $E_s$ preserves its fractional estimate.
The pole-assignment theorem \cref{thm:critical-stabilization} gives
coordinate feedbacks depending only on $P_\omega Y$. Composing them with
the physical profile-synthesis maps gives bounded, finite-rank static and
dynamic feedback maps on $\cX_q$. Choose the critical decay margin
$\gamma_1>\omega$.

With the feedback fixed, use
\cref{cor:shift-independence-smallness,rem:block-static-channels} to choose $\kappa$ so
that $\|D(\kappa)F_{\rm st}\|<1$. The physical static control is independent of this
choice. Thus $I-D(\kappa)F_{\rm st}$ is invertible. By
\cref{prop:strong-domain-general}, subtracting the lift of the feedback datum restores
the homogeneous static relations. The direct input enters only the evolving boundary
equation.

By (3) the static perturbation on the transpose space has order $1-\theta<1$. The
dynamic perturbation is bounded. The finite-interval assertion of
\cref{thm:adjoint-MR-general} gives generation and maximal regularity. Taking
$\omega_0=\beta<\omega$ in \cref{thm:full-abstract-stabilization} now gives the full
semigroup estimate. With this decay, \cref{thm:adjoint-MR-general} applies on the
half-line.

Finally, the maximal-regularity trace theorem gives the initial space
$(\cX_q,D(\bbA_{F,q}))_{1-1/p,p}$ and the unique solution in assertion~(4).
All these arguments concern the same fixed spatial realization. Since its
state space is UMD, maximal regularity transfers to every temporal
exponent $p\in(1,\infty)$ as in \cref{thm:mixed-exponents}.
\end{proof}

\subsection{Fixed spatial exponent}

All stabilization statements below concern a fixed admissible spatial
exponent $q$. To justify the classical adjoint calculations, the applications
first construct smooth adjoint eigenfunctions in a Hilbert setting. They
then identify the primal eigenspaces across the admissible realizations and
use the Fredholm index-zero identity
\[
 \dim\Ker(\zeta-\cA_q')
 =\dim\Ker(\overline\zeta-\cA_q)
\]
to show that the smooth functionals exhaust the transpose eigenspace. Compact resolvent
gives this index-zero identity also at nonsemisimple eigenvalues. Only geometric
multiplicities enter. We represent the surface functional by integration against its
smooth density. Its Riesz vector depends on the Sobolev inner product.
Propositions~\ref{prop:scalar-transpose-new} and \ref{prop:CH-transpose-new} carry out
this construction. This comparison supplies all eigenvectors needed for the Hautus test
at the chosen $q$. The feedback is constructed for that realization;
a common feedback for different $q$ would require a further argument.
\section{A scalar diffusion equation with dynamic boundary condition and surface diffusion}\label{sec:scalar}

Proposition~\ref{prop:scalar-open-MR-new} gives the open-loop realization to which
we apply \cref{thm:abstract-direct-closed-loop}. The remaining issue is whether the
surface input detects every critical mode. In \cref{prop:scalar-transpose-new} its
observation is the trace of the adjoint bulk variable. If that trace vanishes on the
control patch, the surface equation gives the normal derivative there as well.
Lemma~\ref{lem:scalar-UCP-new} uses these two data to prove the injectivity needed
for \cref{thm:scalar-final-new}.

\subsection{The controlled model and its bulk--surface realization}

Let $\Om\subset\R^d$ be a bounded connected domain of class $C^\infty$. Assume that the
coefficients
\[
 b\in C^\infty(\overline\Om;\R^d),
 \qquad c\in C^\infty(\overline\Om),
 \qquad c_\Ga\in C^\infty(\Ga)
\]
are real valued. This regularity lets us take classical boundary traces of the adjoint
eigenfunctions. The controlled equations are
\begin{subequations}\label{eq:scalar-model-new}
\begin{align}
 \partial_t y-\Delta y+b(x)\cdot\nabla y+c(x)y&=0
 &&\text{in }(0,\infty)\times\Om,\label{eq:scalar-bulk-new}\\
 \partial_t y_\Ga+\dnu y-\Dl y_\Ga+c_\Ga(x)y_\Ga&=\chi(x)v
 &&\text{on }(0,\infty)\times\Ga,\label{eq:scalar-dyn-new}\\
 y|_\Ga&=y_\Ga  &&\text{on }\Ga, \label{eq:scalar-trace-new}\\
  y(0,\cdot)&=y_0 &&\text{in }\Om,\\
 y_\Ga(0,\cdot)&=y_{0,\Ga} &&\text{on }\Ga.
\end{align}
\end{subequations}
Here
\begin{equation}\label{eq:scalar-cutoff}
 \chi\in C_c^\infty(\Gc),
 \qquad \chi\ge0,
 \qquad \chi\ge c_0>0
 \quad\text{on a nonempty relatively open patch }\Gz\Subset\Gc.
\end{equation}
We keep this cutoff fixed while selecting the actuator profiles. It
localizes the profiles and preserves their Sobolev regularity.

For $1<q<\infty$, define
\begin{equation}\label{eq:Xq-scalar-new}
 \cX_q^{\rm s}=L^q(\Om)\times W_q^{1-1/q}(\Ga)
\end{equation}
and
\begin{equation}\label{eq:Aq-scalar-new}
 \cA_q^{\rm s}
 \binom{y}{y_\Ga}
 =
 \binom{-\Delta y+b\cdot\nabla y+cy}
 {\dnu y-\Dl y_\Ga+c_\Ga y_\Ga},
\end{equation}
with
\begin{equation}\label{eq:DAq-scalar-new}
 D(\cA_q^{\rm s})
 =\left\{(y,y_\Ga)\in W_q^2(\Om)\times W_q^{3-1/q}(\Ga):
 \tr y=y_\Ga\right\}.
\end{equation}
Set
\begin{equation}\label{eq:bbA-scalar-new}
 \bbA_q^{\rm s}:=-\cA_q^{\rm s},
 \qquad D(\bbA_q^{\rm s})=D(\cA_q^{\rm s}).
\end{equation}
The principal part is Example~3.2 of \cite{DenkPrussZacher2008}. Here $2m=2$, $m_0=1$, $k_0=\delta=2$, and $s_q=1-1/q$. The critical values of the boundary trace indices are $q=3/2$ and $q=3$.

\begin{proposition}[Open-loop scalar regularity]\label{prop:scalar-open-MR-new}
Let
\[
 \mathcal Q_{\rm s}=(1,\infty)\setminus\{3/2,3\}.
\]
For $q\in\mathcal Q_{\rm s}$, $-\cA_q^{\rm s}$ generates an analytic semigroup with compact resolvent on $\cX_q^{\rm s}$. For every $p\in(1,\infty)$, $\cA_q^{\rm s}$ has maximal $L^p$-regularity. For forcing in $L^p(0,T;\cX_q^{\rm s})$ and initial data in $(\cX_q^{\rm s},D(\cA_q^{\rm s}))_{1-1/p,p}$, the solution satisfies
\begin{equation}\label{eq:scalar-state-regularity-new}
 \begin{aligned}
 y&\in W^{1,p}(0,T;L^q(\Om))\cap L^p(0,T;W_q^2(\Om)),\\
 y_\Ga&\in W^{1,p}(0,T;W_q^{1-1/q}(\Ga))
 \cap L^p(0,T;W_q^{3-1/q}(\Ga)).
 \end{aligned}
\end{equation}
\end{proposition}

\begin{proof}
The normal ellipticity and Lopatinskii--Shapiro conditions are verified for the principal part in \cite[Example~3.2]{DenkPrussZacher2008}. The lower-order bulk and surface coefficients are relatively bounded with relative bound zero. The result follows from \cref{thm:mixed-exponents,prop:compact-realization}.
\end{proof}

The natural spatial input space for the direct surface channel is
\[
 U_{h,q}^{\rm s}:=W_q^{1-1/q}(\Ga).
\]
Multiplication by $\chi$ is bounded on this space, and
\begin{equation}\label{eq:scalar-localized-control-map}
 B_{\chi,q}^{\rm s}h:=\binom{0}{\chi h}
 \in\cX_q^{\rm s},
 \qquad h\in U_{h,q}^{\rm s}.
\end{equation}

\subsection{The transpose eigenproblem and its observation}

For smooth $y$ and $\varphi$, integration by parts in the bulk gives
\begin{align}
 &\int_{\Om}(-\Delta y+b\cdot\nabla y+cy)\overline\varphi\,dx\nonumber\\
 &\quad=\int_{\Om} y\bigl[-\Delta\overline\varphi
 -\operatorname{div}(b\overline\varphi)+c\overline\varphi\bigr]dx\nonumber\\
 &\qquad+\int_{\Ga}\left[-\dnu y\,\overline\varphi
 +y\bigl(\dnu\overline\varphi+(b\cdot\nu)\overline\varphi\bigr)\right]dS.
 \label{eq:scalar-Green-new}
\end{align}
Pairing the surface component with $\eta$ and integrating $-\Dl y_\Ga$ by parts on the closed manifold $\Ga$ gives the next proposition.

\begin{proposition}[Scalar adjoint eigenproblem]\label{prop:scalar-transpose-new}
Let $q\in\mathcal Q_{\rm s}$, $\lambda\in\C$, and let
\[
 \Phi^*=\binom{\varphi}{\eta}
 \in\Ker(\overline\lambda-(\bbA_q^{\rm s})')
\]
be a transpose eigenfunction. It has smooth representatives, as proved
below by a Hilbert construction and comparison of eigenspaces, and satisfies
\begin{subequations}\label{eq:scalar-adjoint-new}
\begin{align}
 -\Delta\varphi-\operatorname{div}(b\varphi)+c\varphi
 &=-\overline\lambda\varphi &&\text{in }\Om,\label{eq:scalar-adj-bulk-new}\\
 \eta&=\tr\varphi &&\text{on }\Ga,\label{eq:scalar-adj-link-new}\\
 \dnu\varphi+(b\cdot\nu)\varphi-\Dl\eta+c_\Ga\eta
 &=-\overline\lambda\eta &&\text{on }\Ga.\label{eq:scalar-adj-surface-new}
\end{align}
\end{subequations}
The direct input observes $\eta$. With the cutoff in
\eqref{eq:scalar-dyn-new} the observation is
\begin{equation}\label{eq:scalar-observation-new}
 \mathcal O^{\rm s}\Phi^*=\chi\eta\in L^2(\Ga),
\end{equation}
and it is supported in $\Gc$.
\end{proposition}

\begin{proof}
We construct the adjoint eigenfunctions first in
$L^2(\Om)\times L^2(\Ga)$, where the form and its adjoint are available.
The form domain is
$\{(y,\tr y):y\in H^1(\Om),\ \tr y\in H^1(\Ga)\}$.
The form
\[
 (\nabla y,\nabla v)_\Om+(b\cdot\nabla y+cy,v)_\Om
 +(\nabla_\Ga y_\Ga,\nabla_\Ga v_\Ga)_\Ga
 +(c_\Ga y_\Ga,v_\Ga)_\Ga
\]
is closed and sectorial after a scalar shift, and its form-domain embedding
is compact. Let $A_H$ be its associated operator. Its Hilbert adjoint has
the adjoint form on the same domain. At eigenvalue $-\overline\lambda$,
compactly supported tests give the
weak bulk equation in \eqref{eq:scalar-adjoint-new}; integration by parts
gives $\eta=\tr\varphi$ and the weak surface equation there.

To pass from the weak equations to boundary traces, we bootstrap the
bulk and surface regularity together. Initially $\varphi\in H^1(\Om)$ and $\eta\in H^1(\Ga)$, and the bulk
equation has an $L^2$ right-hand side after its first-order terms are moved
to the right. Decompose $\varphi$ into the zero-Dirichlet solution for
$-\Delta+1$ and the Poisson extension of $\eta$. The former is $H^2$;
the Dirichlet-to-Neumann map of the latter sends $H^1(\Ga)$ into
$L^2(\Ga)$. Thus $\partial_\nu\varphi\in L^2(\Ga)$, and the surface
equation gives $\eta\in H^2(\Ga)$. Dirichlet regularity then gives
$\varphi\in H^2(\Om)$. This is the Wentzell regularity mechanism in
\cite[Theorem~3.2 and its proof]{GalGoldsteinRomanelliWarma2013}.
The convection and potential terms used here have lower order and have
already been included in the right-hand sides. More generally, starting
with $\varphi,\eta$ of order $H^m$, the same decomposition gives
$\partial_\nu\varphi\in H^{m-1}(\Ga)$, the surface equation gives
$\eta\in H^{m+1}(\Ga)$, and the bulk equation gives
$\varphi\in H^{m+1}(\Om)$. Smooth boundary and coefficients permit
iteration. Every Hilbert adjoint eigenfunction is therefore smooth.

We next compare these Hilbert eigenfunctions with those of the fixed
DPZ realization. A primal eigenfunction in
\eqref{eq:DAq-scalar-new} satisfies an elliptic bulk equation and a surface
elliptic equation. Dirichlet regularity first improves the bulk order from
$W_q^2$ to $W_q^3$, using the boundary value in $W_q^{3-1/q}$; the surface
equation then improves that value to $W_q^{4-1/q}$. Iteration gives
smoothness. The same Wentzell bootstrap applies to $A_H$. Hence the primal
eigenspaces of $A_H$ and $\cA_q^{\rm s}$ are the same classical
spaces, including their geometric multiplicities.

A smooth Hilbert adjoint pair defines on $\cX_q^{\rm s}$ the functional
\[
 Y\longmapsto (y,\varphi)_\Om+(y_\Ga,\eta)_\Ga.
\]
Formula \eqref{eq:scalar-Green-new} puts it in the relevant Banach
transpose eigenspace: the independent coefficient of $\partial_\nu y$
is $-\tr\varphi+\eta$, and the remaining boundary coefficient is the
surface equation. Compact resolvent gives Fredholm index zero, so
\[
 \dim\Ker(-\overline\lambda-(\cA_q^{\rm s})')
 =\dim\Ker(-\lambda-\cA_q^{\rm s})
 =\dim\Ker(-\lambda-A_H)
 =\dim\Ker(-\overline\lambda-A_H').
\]
The dimension identity proves surjectivity. Thus every transpose eigenfunctional on the
fixed $q$-space is represented by a smooth pair. At $q=2$, the surface functional
belongs to $H^{-1/2}(\Ga)$. In the integral pairing we denote its smooth density by
$\eta$ and reserve the Sobolev Riesz representation for the Hilbert inner product.
Pairing with the localized surface input gives $\chi\eta$.
\end{proof}

\subsection{The scalar unique continuation property}

On the control patch, $\eta=0$ forces both $\gamma\varphi=0$ and $\partial_\nu\varphi=0$.

\begin{lemma}[UCP for the scalar adjoint eigenproblem]\label{lem:scalar-UCP-new}
Let $\lambda\in\C$ and let $(\varphi,\eta)$ be a smooth adjoint eigenfunction satisfying \eqref{eq:scalar-adjoint-new}. Assume, in addition,
\begin{equation}\label{eq:scalar-overdetermination-new}
 \eta=0\qquad\text{on }\Gz.
\end{equation}
Then
\begin{equation}\label{eq:scalar-UCP-conclusion-new}
 \varphi\equiv0\quad\text{in }\Om,
 \qquad
 \eta\equiv0\quad\text{on }\Ga.
\end{equation}
\end{lemma}

\begin{proof}
The trace relation gives $\tr\varphi=0$ on $\Gz$. Since $\eta$ vanishes on an open surface patch, $\Dl\eta=0$ there in the distributional sense. The surface eigenvalue equation then gives $\dnu\varphi=0$ on $\Gz$, because every other term contains either $\tr\varphi$ or $\eta$.

Extend $\varphi$ by zero across $\Gz$ in a boundary chart, and extend the smooth coefficients across the boundary. By the vanishing of both Dirichlet and Neumann traces, the zero extension belongs locally to $H^2$ and satisfies the extended elliptic equation distributionally; no boundary delta terms are produced. The principal part is $-\Delta$, the first-order coefficients are Lipschitz, and the zeroth-order coefficients are bounded. Boundary-to-interior weak unique continuation therefore follows from the classical Carleman estimate \cite{Aronszajn1957,Tataru1998}. Thus $\varphi$ vanishes in a nonempty interior set; interior UCP and connectedness yield $\varphi=0$ in $\Om$. Finally $\eta=\tr\varphi=0$ on $\Ga$.
\end{proof}

Consequently, for every eigenvalue,
\begin{equation}\label{eq:scalar-Hautus-new}
 \Ker(\overline\lambda-(\bbA_q^{\rm s})')
 \cap\Ker\mathcal O^{\rm s}=\{0\}.
\end{equation}

\subsection{Control matrices and stabilization}

Fix a critical spectral margin $\omega$. Lemma~\ref{lem:scalar-UCP-new} applies at every eigenvalue in $\Lambda_\omega(\bbA_q^{\rm s})$.

Let $\lambda_i$ be a distinct critical eigenvalue with geometric multiplicity $\ell_i$, and choose a basis
\[
 \Phi^*_{ij}=(\varphi^*_{ij},\eta^*_{ij}),
 \qquad j=1,\ldots,\ell_i.
\]
Define the design space
\begin{equation}\label{eq:scalar-observation-generated-space}
\mathcal V_h^{\rm s}
 :=\operatorname{span}
 \left\{
  \eta^*_{ij}:
  1\le i\le M,\ 1\le j\le\ell_i
 \right\}
 \subset W_q^{1-1/q}(\Ga).
\end{equation}
The smooth adjoint representatives established above give this
inclusion. Let $K$ be as in \eqref{eq:geom-mults} and choose
$h_1,\ldots,h_K\in\mathcal V_h^{\rm s}$. The corresponding matrices are
\begin{equation}\label{eq:scalar-rank-matrix-new}
 S_i=
 \left[
 \int_{\Ga} \chi h_k\,\overline{\eta^*_{ij}}\,dS
 \right]_{\substack{1\le j\le\ell_i\\1\le k\le K}}.
\end{equation}
Equivalently, the entries are the $L^2(\Ga)$ pairings of the
design profile $h_k$ with the localized observation
$\chi\eta^*_{ij}$. By
\cref{lem:scalar-UCP-new,lem:observation-selection}, the profiles can be
chosen so that
\begin{equation}\label{eq:scalar-rank-new}
 \rank S_i=\ell_i,
 \qquad i=1,\ldots,M.
\end{equation}
Finite-dimensional pole assignment gives vectors $p_k$ in the dual critical
space. The feedback is
\begin{equation}\label{eq:scalar-feedback-new}
 v(t,x)=\sum_{k=1}^K
 \dualp{P_\omega Y(t)}{p_k}h_k(x),
\end{equation}
and the surface forcing is
\[
 \chi v=\widehat F Y,
 \qquad
 \widehat F Y
 :=\sum_{k=1}^K\dualp{P_\omega Y}{p_k}\chi h_k.
\]

\begin{theorem}[Scalar finite-dimensional stabilization and maximal regularity]\label{thm:scalar-final-new}
Fix $q\in\mathcal Q_{\rm s}$ and $p\in(1,\infty)$. For every prescribed
$\beta>0$, one can choose design profiles
$h_k\in\mathcal V_h^{\rm s}\subset W_q^{1-1/q}(\Ga)$ and a feedback of the
form \eqref{eq:scalar-feedback-new} so that the closed-loop system
\eqref{eq:scalar-model-new}, with physical profiles $\chi h_k$, is
exponentially stable with rate $\beta$. The
closed-loop generator
\begin{equation}\label{eq:scalar-bbAF-new}
 \bbA_{q,F}^{\rm s}\binom{y}{y_\Ga}
 =\binom{\Delta y-b\cdot\nabla y-cy}
 {-\dnu y+\Dl y_\Ga-c_\Ga y_\Ga+\widehat F Y}
\end{equation}
with domain $D(\bbA_q^{\rm s})$ generates an analytic semigroup satisfying
\[
 \|e^{t\bbA_{q,F}^{\rm s}}\|\le M_\beta e^{-\beta t}.
\]
Moreover, $-\bbA_{q,F}^{\rm s}$ has maximal $L^p$-regularity on finite intervals and on $(0,\infty)$. For initial data in $(\cX_q^{\rm s},D(\bbA_q^{\rm s}))_{1-1/p,p}$ the solution has the regularity \eqref{eq:scalar-state-regularity-new}.
\end{theorem}

\begin{proof}
Choose $\omega>\beta$. By \eqref{eq:scalar-Hautus-new}, the profiles in
\eqref{eq:scalar-rank-new} give full rank at every eigenvalue in
$\Lambda_\omega(\bbA_q^{\rm s})$. Pole assignment stabilizes the critical system. The
surface input is bounded on $\cX_q^{\rm s}$, so \cref{thm:abstract-direct-closed-loop}
gives decay and maximal regularity on $\cX_q^{\rm s}$, with strong domain $D(\bbA_q^{\rm
s})$. For a solution in $W^{1,p}(0,T;\cX_q^{\rm s})$ we also have
\[
 t\mapsto\dualp{P_\omega Y(t)}{p_k}\in W^{1,p}(0,T),
\]
so \cref{lem:separated-signal} places every finite-dimensional boundary signal in the required boundary-data trace spaces.
\end{proof}
\section{Linearized Cahn--Hilliard equations with dynamic boundary conditions}\label{sec:CH}

For the Cahn--Hilliard equation we must also prescribe a flux. To apply
\cref{thm:abstract-closed-loop}, we need an estimate for this input and a choice
of profiles for the two controls. Proposition~\ref{prop:CH-lifting-fractional-new}
gives the estimate for the stationary flux lift. To choose the profiles we identify
the adjoint boundary traces in \cref{prop:CH-transpose-new} and prove their joint
injectivity in \cref{lem:CH-UCP-new}. The instability criterion of
\cref{prop:CH-open-loop-instability} singles out parameters for which the feedback
of \cref{thm:CH-final-new} stabilizes an equilibrium with a growing mode.

\subsection{Nonlinear origin and the controlled linearization}

Throughout this section, let $\Om$ be a bounded, connected domain
with $C^\infty$ boundary $\Ga$. This assumption lets us iterate the
elliptic estimates for the eigenfunctions in
\cref{prop:CH-open-loop-instability,prop:CH-transpose-new}.
For the open-loop realization the boundary regularity required in
\cite[Theorem~2.2 and Example~3.3]{DenkPrussZacher2008} is $C^5$.

With homogeneous flux the bulk mass is conserved for every surface input. Stabilizing the full state therefore requires an input in the flux condition.

We begin with the nonlinear chemical-potential system
\begin{equation}\label{eq:CH-nonlinear-origin}
 \partial_t\psi=\Delta\mu,
 \qquad
 \mu=-\Delta\psi+F'(\psi)
 \quad\text{in }\Om,
\end{equation}
subject to $\partial_\nu\mu=0$ and the Allen--Cahn-type dynamic boundary law
\begin{equation}\label{eq:CH-nonlinear-dynamic-origin}
 \partial_t\psi_\Ga+\partial_\nu\psi-\Delta_\Ga\psi_\Ga
 +G'(\psi_\Ga)=0,
 \qquad \psi_\Ga=\tr\psi.
\end{equation}
This is the dynamic-boundary model studied by Racke--Zheng
\cite{RackeZheng2003} and, in a maximal-regularity framework, by
Pr\"uss--Racke--Zheng \cite{PrussRackeZheng2006}.

Let $\bar\psi$ be a constant equilibrium and assume
\begin{equation}\label{eq:CH-spinodal-curvatures}
 F''(\bar\psi)=-\alpha\le0,
 \qquad
 G''(\bar\psi)=b_\Ga\ge0.
\end{equation}
A stationary equilibrium of
\eqref{eq:CH-nonlinear-origin}--\eqref{eq:CH-nonlinear-dynamic-origin}
satisfies
\[
 \Delta\bar\mu=0,
 \qquad
 \bar\mu=-\Delta\bar\psi+F'(\bar\psi),
 \qquad
 \partial_\nu\bar\mu=0,
\]
together with
\[
 \partial_\nu\bar\psi-\Delta_\Ga\bar\psi_\Ga
 +G'(\bar\psi_\Ga)=0,
 \qquad
 \bar\psi_\Ga=\tr\bar\psi.
\]
For a constant $\bar\psi$, the bulk chemical potential is $F'(\bar\psi)$ and the surface
equilibrium condition reduces to $G'(\bar\psi)=0$. The curvatures in
\eqref{eq:CH-spinodal-curvatures} are then independent of $x$.

For comparison, linearization at a spatially nonconstant stationary
equilibrium would give
\[
 \mu_{\rm lin}=-\Delta u+F''(\bar\psi(x))u
\]
in the bulk and the coefficient $G''(\bar\psi_\Ga(x))$ in the surface equation.
Expanding $\Delta(F''(\bar\psi(x))u)$ gives variable lower-order terms of orders two,
one and zero. The fourth-order principal symbol is the same, but the flux and its
adjoint boundary conditions now have variable coefficients. We treat the
constant-coefficient family $(\alpha,b_\Ga)$.

The \emph{spinodal regime} means that the bulk free-energy density has
negative curvature at the equilibrium, $F''(\bar\psi)<0$. Small bulk
variations can then lower the local potential energy; diffusion need not
restore the constant state. For the classical double-well potential
$F(s)=\frac14(s^2-1)^2$, this condition is
$3\bar\psi^2-1<0$, or $|\bar\psi|<1/\sqrt3$, and corresponds to
$\alpha>0$ in \eqref{eq:CH-spinodal-curvatures}. The case $\alpha=0$ is
also retained in our coefficient family. Negative curvature alone does
not imply instability on a fixed bounded domain: the gradient and surface
energies must also be overcome, as quantified by
\cref{prop:CH-open-loop-instability}.
Linearizing \eqref{eq:CH-nonlinear-origin}--
\eqref{eq:CH-nonlinear-dynamic-origin} at $\bar\psi$ gives the chemical
potential
\[
 \mu_{\rm lin}=-\Delta u-\alpha u.
\]
Consequently, chemical no-flux is
$\partial_\nu(\Delta u+\alpha u)=0$.  We prescribe the total chemical-potential flux, including its
lower-order term, and add a second input to the surface relaxation
equation. We keep the convention
$g:=\partial_\nu(\Delta u+\alpha u)=-\partial_\nu\mu_{\rm lin}$ and
write $g=\chi_1v_1$. The controlled system is
\begin{subequations}\label{eq:CH-controlled-new}
\begin{align}
 \partial_tu+\Delta^2u+\alpha\Delta u&=0
 &&\text{in }(0,\infty)\times\Om,\label{eq:CH-bulk-new}\\
 \dnu(\Delta u+\alpha u)&=\chi_1v_1
 &&\text{on }(0,\infty)\times\Ga,\label{eq:CH-flux-new}\\
 \partial_tu_\Ga+\dnu u-\Dl u_\Ga+b_\Ga u_\Ga&=\chi_2v_2
 &&\text{on }(0,\infty)\times\Ga,\label{eq:CH-dynamic-new}\\
 \tr u&=u_\Ga &&\text{on }\Ga,\label{eq:CH-trace-new}\\
  u(0,\cdot)&=u_0 &&\text{in }\Om,\\
 u_\Ga(0,\cdot)&=u_{0,\Ga} &&\text{on }\Ga.
\end{align}
\end{subequations}
The localization functions satisfy
\begin{equation}\label{eq:CH-localization-new}
 \chi_1,\chi_2\in C_c^\infty(\Gc),
 \qquad
 \chi_1,\chi_2\ge0,
 \qquad
 \chi_s(x)\ge c_s>0
 \quad\text{for }x\in\Gz,
 \qquad s=1,2.
\end{equation}
Here $\Gz\Subset\Gc$ is a common nonempty relatively open patch.
We select design profiles in the natural input spaces and localize
them by these fixed cutoffs:
\begin{equation}\label{eq:CH-natural-control-spaces}
 U_{g,q}^{\rm ch}:=W_q^{1-1/q}(\Ga),
 \qquad
 U_{h,q}^{\rm ch}:=W_q^{3-1/q}(\Ga).
\end{equation}
The first space is the trace space for the third-order flux datum; the second
is the surface component of $\cX_q^{\rm ch}$. The physical profiles
are the products of the selected profiles with the cutoffs.

For $1<q<\infty$, set
\begin{equation}\label{eq:Xq-CH-new}
 \cX_q^{\rm ch}=L^q(\Om)\times W_q^{3-1/q}(\Ga)
\end{equation}
and define
\begin{equation}\label{eq:Aq-CH-new}
 \cA_q^{\rm ch}
 \binom{u}{u_\Ga}
 =
 \binom{\Delta^2u+\alpha\Delta u}
 {\dnu u-\Dl u_\Ga+b_\Ga u_\Ga}
\end{equation}
with domain
\begin{equation}\label{eq:DAq-CH-new}
 \begin{aligned}
 D(\cA_q^{\rm ch})=\bigl\{(u,u_\Ga)&\in W_q^4(\Om)
 \times W_q^{5-1/q}(\Ga):\\
 &\tr u=u_\Ga,
 \qquad
 \dnu(\Delta u+\alpha u)=0\text{ on }\Ga\bigr\}.
 \end{aligned}
\end{equation}
For $(u,u_\Ga)$ in this domain both $\dnu u$ and $\Dl u_\Ga$ belong to
$W_q^{3-1/q}(\Ga)$. Thus the surface component of \eqref{eq:Aq-CH-new} has the
regularity required in \eqref{eq:DAq-bulk-surface}.

We use the generator
\begin{equation}\label{eq:bbA-CH-new}
 \bbA_q^{\rm ch}:=-\cA_q^{\rm ch},
 \qquad D(\bbA_q^{\rm ch})=D(\cA_q^{\rm ch}).
\end{equation}
Thus the uncontrolled equation is $Y'=\bbA_q^{\rm ch}Y$.
We fix $\alpha\ge0$ and $b_\Ga\ge0$ throughout the section and suppress them
from the operator notation.  The member $\alpha=b_\Ga=0$ is the principal
realization in \cite[Example~3.3]{DenkPrussZacher2008}.  In the notation of
that paper,
\[
 2m=4,
 \quad m_0=1,
 \quad k_0=\delta=2,
 \quad m_1=0,
 \quad m_2=3.
\]
Thus $s_q=3-1/q$ and the domain surface exponent is $s_q+\delta=5-1/q$.
The three Newton-polygon trace indices are
\begin{equation}\label{eq:CH-kappa-indices}
 \kappa_0(q)=\frac34-\frac1{4q},
 \qquad
 \kappa_1(q)=1-\frac1{4q},
 \qquad
 \kappa_2(q)=\frac14-\frac1{4q}.
\end{equation}
Solving $\kappa_j(q)=1/q$ gives, respectively,
\begin{equation}\label{eq:CH-critical-q-values}
 q=\frac53,
 \qquad q=\frac54,
 \qquad q=5.
\end{equation}
These are the initial trace endpoints of the DPZ realization.

\begin{proposition}[Open-loop Cahn--Hilliard regularity in the range used for stabilization]\label{prop:CH-open-MR-new}
Throughout the stabilization part of this section we fix
\begin{equation}\label{eq:Q-CH-new}
 \mathcal Q_{\rm ch}^{\rm stab}=[2,5).
\end{equation}
For every $q\in\mathcal Q_{\rm ch}^{\rm stab}$, $-\cA_q^{\rm ch}$ generates an analytic semigroup with compact resolvent on $\cX_q^{\rm ch}$. For every $p\in(1,\infty)$, the operator has maximal $L^p$-regularity. For forcing in $L^p(0,T;\cX_q^{\rm ch})$ and initial data in $(\cX_q^{\rm ch},D(\cA_q^{\rm ch}))_{1-1/p,p}$, the solution satisfies
\begin{equation}\label{eq:CH-state-regularity-new}
 \begin{aligned}
 u&\in W^{1,p}(0,T;L^q(\Om))\cap L^p(0,T;W_q^4(\Om)),\\
 u_\Ga&\in W^{1,p}(0,T;W_q^{3-1/q}(\Ga))
 \cap L^p(0,T;W_q^{5-1/q}(\Ga)).
 \end{aligned}
\end{equation}
\end{proposition}

\begin{proof}
The principal differential and boundary operators are those of
\cite[Example~3.3]{DenkPrussZacher2008}.  The terms $\alpha\Delta u$,
$b_\Ga u_\Ga$, and $\alpha\partial_\nu u$ in the flux relation have orders
$2$, $0$, and $1$, strictly below the corresponding principal orders $4$,
$2$, and $3$.  Standard interpolation and trace estimates make them
relatively bounded with relative bound zero in the parameter-elliptic graph
norm.  More precisely, for every $\delta>0$,
\begin{align*}
 &\|\alpha\Delta u\|_{L^q(\Om)}
 +\|b_\Ga u_\Ga\|_{W_q^{3-1/q}(\Ga)}
 +\|\alpha\dnu u\|_{W_q^{1-1/q}(\Ga)}\\
 &\qquad\le
 \delta\bigl(\|u\|_{W_q^4(\Om)}
 +\|u_\Ga\|_{W_q^{5-1/q}(\Ga)}\bigr)
 +C_\delta\bigl(\|u\|_{L^q(\Om)}
 +\|u_\Ga\|_{W_q^{3-1/q}(\Ga)}\bigr).
\end{align*}
The symbol conditions in
\cite[Theorem~2.2]{DenkPrussZacher2008} involve the principal
operators, which are unchanged. The coefficient conditions
(SD), (SB) and (SC) of that theorem are imposed on the full
operators and are satisfied here. In particular the lower-order flux term $\alpha\partial_\nu u$ is included in (SB) for the
flux boundary operator. We apply the theorem to this full
boundary-value problem, with domain \eqref{eq:DAq-CH-new}.

The explicit computation \eqref{eq:CH-kappa-indices}--
\eqref{eq:CH-critical-q-values} shows that none of the excluded trace
equalities occurs for $2\le q<5$.  Analytic generation and maximal
$L^q$-regularity therefore follow from the DPZ theorem and
\cref{thm:open-loop-realization}. Compactness follows from
\cref{prop:compact-realization}, and \cref{thm:mixed-exponents} gives every
temporal exponent $p\in(1,\infty)$. We use the stated range for
stabilization because
\[
 \kappa_2(q)<\frac1q
 \quad\Longleftrightarrow\quad q<5,
\]
which places the nonhomogeneous flux lifting below its time-zero compatibility
threshold in \cref{prop:CH-lifting-fractional-new}.
\end{proof}

\subsection{An instability criterion}

Negative bulk curvature competes with the gradient and surface energies.
The quotient below gives a threshold above which the bulk term produces
a positive generator eigenvalue. Set
\begin{equation}\label{eq:CH-energy-space}
 V:=\{z\in H^1(\Om):\tr z\in H^1(\Ga)\},
 \qquad
 V_0:=\left\{z\in V:\int_\Om z\,dx=0\right\},
\end{equation}
and define
\begin{equation}\label{eq:CH-alpha-critical}
 \alpha_c(\Om,b_\Ga)
 :=
 \inf_{0\ne z\in V_0}
 \frac{
  \|\nabla z\|_{L^2(\Om)}^2
  +\|\nabla_\Ga\tr z\|_{L^2(\Ga)}^2
  +b_\Ga\|\tr z\|_{L^2(\Ga)}^2
 }{\|z\|_{L^2(\Om)}^2}.
\end{equation}
The mean-zero Poincar\'e inequality shows that
$0<\alpha_c(\Om,b_\Ga)<\infty$.

\begin{proposition}[A positive open-loop eigenvalue in the spinodal regime]
\label{prop:CH-open-loop-instability}
If $\alpha>\alpha_c(\Om,b_\Ga)$, then for every
$q\in\mathcal Q_{\rm ch}^{\rm stab}$ the generator
$\bbA_q^{\rm ch}$ has a real eigenvalue $\sigma_\alpha>0$.  In particular,
the zero equilibrium of the uncontrolled linearized system is exponentially
unstable.
\end{proposition}

\begin{proof}
Work on $L^2_0(\Om):=\{z\in L^2(\Om):\int_\Om z\,dx=0\}$. On this space the Neumann
Laplacian has a unique mean-zero inverse $\mathcal N=(-\Delta_N)^{-1}$. On $V_0$ we use
the positive metric
\begin{equation}\label{eq:CH-Hminus-one-metric}
 \mathfrak m(z,v)
 :=(\mathcal Nz,v)_{\Om}+(\tr z,\tr v)_{\Ga}
\end{equation}
and the symmetric energy Hessian
\begin{equation}\label{eq:CH-spinodal-form}
 \begin{aligned}
 \mathfrak a_{\alpha,b_\Ga}(z,v)
 :={}&(\nabla z,\nabla v)_{\Om}-\alpha(z,v)_{\Om}\\
 &+(\nabla_\Ga\tr z,\nabla_\Ga\tr v)_{\Ga}
 +b_\Ga(\tr z,\tr v)_{\Ga}.
 \end{aligned}
\end{equation}
The embedding of $V_0$ into the Hilbert space obtained by
completing it in the metric \eqref{eq:CH-Hminus-one-metric} is
compact. Indeed, the $L^2$ bulk and surface embeddings are compact
and the metric norm is bounded by the product $L^2$ norm. Since
$z$ has zero bulk mean and $-\Delta\mathcal Nz=z$ with homogeneous Neumann
condition,
\begin{equation}\label{eq:CH-Hminus-one-interpolation}
 \|z\|_{L^2(\Om)}^2
 = (\nabla\mathcal Nz,\nabla z)_{\Om}
 \le \varepsilon\|\nabla z\|_{L^2(\Om)}^2
   +\frac{1}{4\varepsilon}(\mathcal Nz,z)_{\Om},
 \qquad \varepsilon>0.
\end{equation}
Thus the negative term $-\alpha\|z\|_{L^2(\Om)}^2$ is infinitesimally
form bounded with respect to the positive gradient form, with remainder
controlled by the metric \eqref{eq:CH-Hminus-one-metric}.  Consequently
\eqref{eq:CH-spinodal-form} is closed and bounded below there, so the
associated generalized self-adjoint eigenproblem has compact resolvent.  By
\eqref{eq:CH-alpha-critical}, if $\alpha>\alpha_c(\Om,b_\Ga)$ there is
$z\in V_0$ with
$\mathfrak a_{\alpha,b_\Ga}(z,z)<0$.  The min--max principle therefore gives
a negative generalized eigenvalue $-\sigma_\alpha<0$ and a nonzero
$z\in V_0$ such that
\begin{equation}\label{eq:CH-generalized-unstable-eigenproblem}
 \mathfrak a_{\alpha,b_\Ga}(z,v)
 =-\sigma_\alpha\mathfrak m(z,v),
 \qquad v\in V_0.
\end{equation}

The weak identity with interior zero-mean tests determines
$-\Delta z-\alpha z$ up to an additive constant:
\[
 -\Delta z-\alpha z=-\sigma_\alpha\mathcal Nz+c.
\]
Take $\mu$ to be the right-hand side. The constant is needed to
identify the chemical potential, but disappears after applying
$\Delta$ or taking the normal derivative. Using the Neumann
equations for $\mathcal Nz$ and integrating the form by parts gives
\begin{align*}
 \sigma_\alpha z&=\Delta\mu,
 &\mu&=-\Delta z-\alpha z &&\text{in }\Om,\\
 \partial_\nu\mu&=0,
 &\sigma_\alpha\tr z+\partial_\nu z-\Delta_\Ga\tr z
  +b_\Ga\tr z&=0 &&\text{on }\Ga.
\end{align*}
For the surface equation the zero-mean constraint does not
restrict the boundary tests: one can subtract an interior
test function to correct the mean without changing the trace.

These second-order bulk and surface equations first give
$z\in H^2(\Om)$ and $\tr z\in H^2(\Ga)$ by Wentzell regularity
\cite[Theorem~3.2]{GalGoldsteinRomanelliWarma2013}, with
$-\alpha z$ moved to the right-hand side. To iterate, if both
components have order $H^m$, then $\mathcal Nz\in H^{m+2}(\Om)$.
The Dirichlet-to-Neumann estimate used in
\cref{prop:scalar-transpose-new} gives $\partial_\nu z\in
H^{m-1}(\Ga)$. The surface equation now gives $\tr z\in
H^{m+1}(\Ga)$, and the bulk equation gives $z\in H^{m+1}(\Om)$.
Thus the variational eigenfunction is smooth and satisfies the
strong domain conditions. It follows that
\[
 \bbA_q^{\rm ch}(z,\tr z)=\sigma_\alpha(z,\tr z)
 \qquad (2\le q<5).
\]
\end{proof}

\subsection{The stationary flux lifting}

The datum in \eqref{eq:CH-flux-new} is a third-order boundary trace. We estimate its stationary lifting in the initial trace space of the homogeneous realization.

Fix $\kappa>0$ sufficiently large. For $g\in W_q^{1-1/q}(\Ga)$, let
\[
 \cD_{\kappa,q}^{g}g
 =\binom{z}{z_\Ga}
\]
be the unique solution of
\begin{subequations}\label{eq:CH-lifting-new}
\begin{align}
 \kappa z+\Delta^2z+\alpha\Delta z&=0
 &&\text{in }\Om,\label{eq:CH-lift-bulk-new}\\
 \dnu(\Delta z+\alpha z)&=g
 &&\text{on }\Ga,\label{eq:CH-lift-flux-new}\\
 \kappa z_\Ga+\dnu z-\Dl z_\Ga+b_\Ga z_\Ga&=0
 &&\text{on }\Ga,\label{eq:CH-lift-dyn-new}\\
 \tr z&=z_\Ga.\label{eq:CH-lift-trace-new}
\end{align}
\end{subequations}
To construct this solution, choose $z_0\in W_q^4(\Om)$
with its first three normal jets (orders zero through two)
equal to zero and its third normal derivative equal to $g$.
The fourth-order trace right inverse gives
$\|z_0\|_{W_q^4}\le C\|g\|_{W_q^{1-1/q}(\Ga)}$.
The lower jets vanish, so
$\partial_\nu(\Delta z_0+\alpha z_0)=g$. The pair $(z_0,0)$
satisfies the trace link and has zero dynamic boundary expression.
Subtract the homogeneous-domain resolvent correction:
\[
 (z,z_\Ga)=(z_0,0)
 -(\kappa+\cA_q^{\rm ch})^{-1}
       (\kappa z_0+\Delta^2 z_0+\alpha\Delta z_0,\,0).
\]
The correction has zero flux and cancels the bulk and surface
right-hand sides of the stationary equations. Uniqueness follows
from injectivity of $\kappa+\cA_q^{\rm ch}$ on its domain.
On this domain the graph norm and the ambient Sobolev norm are
equivalent: the homogeneous trace conditions are closed in the
ambient space, and the differential realization is closed on
$\cX_q^{\rm ch}$. The bounded inverse theorem gives the norm
equivalence. The resolvent and the trace extension therefore give
the continuous map
\begin{equation}\label{eq:CH-D-map-new}
 \cD_{\kappa,q}^{g}:
 W_q^{1-1/q}(\Ga)
 \longrightarrow
 W_q^4(\Om)\times W_q^{5-1/q}(\Ga)
\end{equation}
whose values satisfy \eqref{eq:CH-lifting-new}, with the
prescribed flux $g$.

Define
\begin{equation}\label{eq:CH-Bg-new}
 B_{g,q}
 =(\kappa-\bbA_{q,-1}^{\rm ch})\cD_{\kappa,q}^{g}.
\end{equation}
Let $M_{\chi_s}$ denote multiplication by $\chi_s$. The localized flux
channel in \eqref{eq:CH-flux-new} is
\begin{equation}\label{eq:CH-localized-Bg-new}
 \mathbb B_{g,q}:=B_{g,q}M_{\chi_1}.
\end{equation}
The dynamic boundary channel is
\begin{equation}\label{eq:CH-Bh-new}
 B_{h,q}h=\binom{0}{h}.
\end{equation}
Hence the localized dynamic channel is
\begin{equation}\label{eq:CH-localized-Bh-new}
 \mathbb B_{h,q}:=B_{h,q}M_{\chi_2}
 \in\cL(U_{h,q}^{\rm ch},\cX_q^{\rm ch}).
\end{equation}

\begin{proposition}[Fractional estimate for the chemical-potential flux lifting]\label{prop:CH-lifting-fractional-new}
Let $q\in\mathcal Q_{\rm ch}^{\rm stab}$ and choose
\begin{equation}\label{eq:CH-epsilon-range}
 0<\varepsilon<1-\frac1q,
\end{equation}
and set
\begin{equation}\label{eq:CH-theta-gamma}
 \theta_{q,\varepsilon}
 :=1-\frac1q-\varepsilon,
 \qquad
 \gamma_{q,\varepsilon}
 :=1-\theta_{q,\varepsilon}
 =\frac1q+\varepsilon.
\end{equation}
Then $0<\theta_{q,\varepsilon}<1$, $0<\gamma_{q,\varepsilon}<1$, and
\begin{equation}\label{eq:CH-fractional-lifting-map}
 (\kappa+\cA_q^{\rm ch})^{\theta_{q,\varepsilon}}
 \cD_{\kappa,q}^{g}
 \in\cL(U_{g,q}^{\rm ch},\cX_q^{\rm ch}).
\end{equation}
Consequently,
\begin{equation}\label{eq:CH-Bg-extrapolation}
 B_{g,q}\in
 \cL\bigl(U_{g,q}^{\rm ch},
 (\cX_q^{\rm ch})_{-\gamma_{q,\varepsilon}}\bigr),
 \qquad \gamma_{q,\varepsilon}<1.
\end{equation}
\end{proposition}

\begin{proof}
A lift of a nonzero flux datum lies outside the homogeneous
operator domain. We use an initial trace space in which
that datum is allowed. Put
\[
 X_0=\cX_q^{\rm ch},\qquad X_1=D(\cA_q^{\rm ch})
\]
with the graph norm.  The diagonal maximal-regularity initial space is
\begin{equation}\label{eq:CH-MR-trace-space}
 (X_0,X_1)_{1-1/q,q}.
\end{equation}
For $2\le q<5$ this space consists of the pairs satisfying
\begin{equation}\label{eq:CH-MR-initial-regularity}
 u_0\in B_{q,q}^{4-4/q}(\Om),
 \qquad
 (u_0)_\Ga\in B_{q,q}^{5-3/q}(\Ga),
 \qquad
 \tr u_0=(u_0)_\Ga.
\end{equation}
The interpolation norm is equivalent to the sum of the two
Besov norms. These are the initial trace orders in
\cite[Theorem~2.1 and Remark~2.2]{PrussRackeZheng2006} with
$p=q$, $r=3-1/q$ and $s=0$. In that result the surface diffusion
and normal coupling coefficients are positive, the boundary
has class $C^{r+2}$, and $p=5$ is excluded. We use a smooth boundary,
unit coefficients for those terms, and $q<5$. We write the
time trace spaces in their real-interpolation Besov notation,
including at integer orders.

Here is a direct verification for the full flux
$\partial_\nu(\Delta u+\alpha u)$. Taking initial traces in the
bulk and surface maximal-regularity spaces gives the two Besov
orders in \eqref{eq:CH-MR-initial-regularity}. Since
$\kappa_1(q)>1/q$, the static trace relation passes to $t=0$.
Conversely, extend a pair satisfying
\eqref{eq:CH-MR-initial-regularity} to the two uncoupled
maximal-regularity spaces by the time trace theorem. The
extensions can be chosen with norm bounded by the sum of
the initial Besov norms. Their static boundary defects
$\tr u-u_\Ga$ and $\partial_\nu(\Delta u+\alpha u)$ belong to
the DPZ data spaces
\[
 W_q^{\kappa_j(q)}(0,T;L^q(\Ga))
 \cap L^q(0,T;W_q^{4\kappa_j(q)}(\Ga)),\qquad j=1,2.
\]
For the first defect this follows from the bulk Dirichlet trace
estimate and the surface regularity. For the second it follows
from the third-order bulk trace estimate; the normal derivative
of order one has higher trace regularity in both time and space.
The first defect has zero initial trace. The second lies below
the initial compatibility threshold, since
\[
 \kappa_2(q)<\frac1q
 \quad\Longleftrightarrow\quad q<5.
\]
Use \cite[Corollary~2.3]{DenkPrussZacher2008} for the full
operators of \cref{prop:CH-open-MR-new}, with these defects as
static data and with zero initial, bulk, and dynamic-boundary
data. The trace defect has zero initial value. The flux defect has no initial value to prescribe. The condition of DPZ Corollary~2.3 on the initial dynamic boundary expression is automatic for the correcting solution, whose initial pair is zero. Subtracting
this solution from the extensions gives an extension into
$W^{1,q}(0,T;X_0)\cap L^q(0,T;X_1)$ of the original initial
pair. The trace and solution estimates give the asserted norm
equivalence. This argument includes both lower-order terms
$\alpha$ and $b_\Ga$.

Let $e\in U_{g,q}^{\rm ch}$ and
$Z=\cD_{\kappa,q}^{g}e=(z,z_\Ga)$.  The parameter-elliptic estimate
\eqref{eq:CH-D-map-new} gives
\[
 z\in W_q^4(\Om),\qquad
 z_\Ga\in W_q^{5-1/q}(\Ga),\qquad
 \tr z=z_\Ga.
\]
For every $2\le q<5$, the continuous embeddings
\[
 W_q^4(\Om)\hookrightarrow B_{q,q}^{4-4/q}(\Om),
 \qquad
 W_q^{5-1/q}(\Ga)\hookrightarrow B_{q,q}^{5-3/q}(\Ga)
\]
hold. Thus the lifting belongs to the trace spaces in
\eqref{eq:CH-MR-initial-regularity}, satisfies the trace link, and its
nonhomogeneous total-flux value is allowed below the compatibility threshold.
Therefore the parameter-elliptic trace estimate is
\begin{equation}\label{eq:CH-lift-in-MR-trace}
 \|\cD_{\kappa,q}^{g}e\|_{(X_0,X_1)_{1-1/q,q}}
 \le C_{\kappa,q}\|e\|_{W_q^{1-1/q}(\Ga)}.
\end{equation}
Applying
\cref{lem:trace-space-fractional-lifting} to
\eqref{eq:CH-lift-in-MR-trace} with
\[
 \sigma=1-\frac1q,
 \qquad
 \theta=1-\frac1q-\varepsilon
\]
proves \eqref{eq:CH-fractional-lifting-map}.  Finally, put
\[
 C_{\kappa,q}
 :=(\kappa+\cA_q^{\rm ch})^{\theta_{q,\varepsilon}}
 \cD_{\kappa,q}^{g}
 \in\cL(U_{g,q}^{\rm ch},\cX_q^{\rm ch}).
\]
On the extrapolation scale associated with $\kappa+\cA_q^{\rm ch}$,
\[
 \cD_{\kappa,q}^{g}
 =(\kappa+\cA_q^{\rm ch})^{-\theta_{q,\varepsilon}}C_{\kappa,q},
\]
and hence
\[
 B_{g,q}
 =(\kappa+(\cA_q^{\rm ch})_{-1})^{1-\theta_{q,\varepsilon}}C_{\kappa,q}.
\]
The last operator maps $\cX_q^{\rm ch}$ continuously into $(\cX_q^{\rm ch})_{-(1-\theta_{q,\varepsilon})}$. This proves \eqref{eq:CH-Bg-extrapolation} with $\gamma_{q,\varepsilon}=1-\theta_{q,\varepsilon}=1/q+\varepsilon<1$.
\end{proof}

Since multiplication by $\chi_1$ is bounded on
$U_{g,q}^{\rm ch}$, the same extrapolation estimate holds for the localized
operator:
\begin{equation}\label{eq:CH-localized-Bg-extrapolation}
 \mathbb B_{g,q}
 \in\cL\bigl(U_{g,q}^{\rm ch},
 (\cX_q^{\rm ch})_{-\gamma_{q,\varepsilon}}\bigr).
\end{equation}

\begin{remark}[Use of the fractional estimate]\label{rem:CH-safe-exponent}
The same exponent $\theta=1-1/q-\varepsilon>0$ serves two
purposes. It makes the stable-part convolution kernel
$t^{-(1-\theta)}$ integrable at zero, and it bounds the
transpose perturbation by a fractional power of order
$1-\theta<1$. The proof uses the diagonal initial trace
space to obtain this exponent.
\end{remark}

\begin{corollary}[The CH flux operator is shift independent]\label{cor:CH-shift-independent}
Fix $\varepsilon>0$ as in \cref{prop:CH-lifting-fractional-new}. On
$U_{g,q}^{\rm ch}$, the operator
\[
 B_{g,q}^{(\kappa)}=(\kappa-\bbA_{q,-1}^{\rm ch})\cD_{\kappa,q}^{g}
\]
is independent of $\kappa$. Moreover,
\begin{equation}\label{eq:CH-lifting-smallness}
 \|\cD_{\kappa,q}^{g}\|_{\cL(U_{g,q}^{\rm ch},\cX_q^{\rm ch})}
 \le C\kappa^{-\theta_{q,\varepsilon}}
 \|B_{g,q}\|_{\cL(U_{g,q}^{\rm ch},
 (\cX_q^{\rm ch})_{-\gamma_{q,\varepsilon}})}
 \longrightarrow0.
\end{equation}
\end{corollary}

\begin{proof}
For $e\in U_{g,q}^{\rm ch}$, the two lifts at $\kappa_1,\kappa_2$ have the same flux. Their difference belongs to $D(\bbA_q^{\rm ch})$, so \eqref{eq:lifting-two-shift-identity} gives $B_{g,q}^{(\kappa_1)}e=B_{g,q}^{(\kappa_2)}e$. Proposition~\ref{prop:CH-lifting-fractional-new} at one fixed shift bounds this common operator on the whole flux space. Applying the resolvent estimate in the proof of \cref{cor:shift-independence-smallness} to $\cD_{\kappa,q}^{g}=(\kappa-\bbA_{q,-1}^{\rm ch})^{-1}B_{g,q}$ gives \eqref{eq:CH-lifting-smallness} in operator norm. The critical input matrices are consequently independent of $\kappa$.
\end{proof}

\subsection{Transpose eigenvectors and the two observations}

The Hautus test on $\cX_q^{\rm ch}$ involves every transpose eigenfunctional on this
space. Green's formula gives the differential equations for a smooth pair. We must
also show that such pairs exhaust the transpose eigenspace at each eigenvalue.
We do this by comparing geometric multiplicities with the Hilbert realization.
Pairing the resulting eigenfunctions with the flux and surface inputs then gives
the two traces used in \cref{lem:CH-UCP-new}.

Write
\[
 q_\alpha(u):=\Delta u+\alpha u,
 \qquad
 L_\alpha u:=\Delta q_\alpha(u)
 =\Delta^2u+\alpha\Delta u.
\]
For smooth $u$ and $\varphi$, apply Green's second identity to $q_\alpha(u)$ and
$\varphi$ to obtain
\[
 (L_\alpha u,\varphi)_\Om-(q_\alpha(u),\Delta\varphi)_\Om
 =\dualp{\dnu q_\alpha(u)}{\tr\varphi}_\Ga
  -\dualp{\tr q_\alpha(u)}{\dnu\varphi}_\Ga.
\]
A second application, now to $u$ and $\Delta\varphi$, gives
\[
 (\Delta u,\Delta\varphi)_\Om-(u,\Delta^2\varphi)_\Om
 =\dualp{\dnu u}{\tr\Delta\varphi}_\Ga
  -\dualp{\tr u}{\dnu\Delta\varphi}_\Ga.
\]
The two bulk terms containing $\alpha$ cancel:
\[
 (q_\alpha(u),\Delta\varphi)_\Om-(u,L_\alpha\varphi)_\Om
 = (\Delta u,\Delta\varphi)_\Om-(u,\Delta^2\varphi)_\Om.
\]
Adding the preceding identities proves the full fourth-order formula
\begin{align}
 (L_\alpha u,\varphi)_\Om
 -(u,L_\alpha\varphi)_\Om
 ={}&\dualp{\dnu q_\alpha(u)}{\tr\varphi}_\Ga
 -\dualp{\tr q_\alpha(u)}{\dnu\varphi}_\Ga\nonumber\\
 &+\dualp{\dnu u}{\tr\Delta\varphi}_\Ga
 -\dualp{\tr u}{\dnu\Delta\varphi}_\Ga.
 \label{eq:CH-Green-new}
\end{align}
The boundary pairings are integrals for smooth pairs and extend
by the Sobolev trace estimates. For the spectral test we only
need the formula when the second argument is an adjoint
eigenfunction.

\begin{proposition}[Adjoint eigenproblem and the two observations]\label{prop:CH-transpose-new}
Let $q\in[2,5)$, $\lambda\in\C$, and let
\[
 \Phi^*=\binom{\varphi}{\eta}
 \in\Ker(\lambda-(\cA_q^{\rm ch})')
\]
be a transpose eigenfunction. It has smooth bulk and surface representatives and satisfies
the strong eigenproblem
\begin{subequations}\label{eq:CH-adjoint-new}
\begin{align}
 \Delta^2\varphi+\alpha\Delta\varphi&=\lambda\varphi
 &&\text{in }\Om,\label{eq:CH-adj-bulk-new}\\
 \dnu\varphi&=0 &&\text{on }\Ga,\label{eq:CH-adj-neumann-new}\\
 \eta&=-\tr(\Delta\varphi) &&\text{on }\Ga,\label{eq:CH-adj-link-new}\\
 -\dnu\Delta\varphi-\Dl\eta+b_\Ga\eta&=\lambda\eta
 &&\text{on }\Ga.\label{eq:CH-adj-surface-new}
\end{align}
\end{subequations}
Conversely, every smooth pair satisfying \eqref{eq:CH-adjoint-new} belongs to
$\Ker(\lambda-(\cA_q^{\rm ch})')$.
Here $\lambda$ is the eigenvalue for the transpose of the
parabolic operator. If $\mu$ is the associated generator
eigenvalue in the Hautus test, then $\lambda=-\overline\mu$.
The two boundary observations are
\begin{equation}\label{eq:CH-observations-new}
 B_{g,q}'\Phi^*=-\tr\varphi,
 \qquad
 B_{h,q}'\Phi^*=\eta,
\end{equation}
whereas the localized operators in
\eqref{eq:CH-localized-Bg-new}--\eqref{eq:CH-localized-Bh-new} satisfy
\begin{equation}\label{eq:CH-localized-observations-new}
 \mathbb B_{g,q}'\Phi^*=-\chi_1\tr\varphi,
 \qquad
 \mathbb B_{h,q}'\Phi^*=\chi_2\eta.
\end{equation}
\end{proposition}

\begin{proof}
\emph{Boundary equations for a regular pair.}
Take smooth $Y=(u,u_\Ga)\in D(\cA_q^{\rm ch})$ and $\Phi=(\varphi,\eta)$. Pairing the two components of
\eqref{eq:Aq-CH-new} with $(\varphi,\eta)$ gives
\[
 \dualp{\cA_q^{\rm ch}Y}{\Phi}
 =(L_\alpha u,\varphi)_\Om
  +\dualp{\dnu u-\Dl u_\Ga+b_\Ga u_\Ga}{\eta}_\Ga.
\]
Use \eqref{eq:CH-Green-new}, integrate the surface Laplacian by parts on the
closed manifold $\Ga$, and impose the domain relations
$\tr u=u_\Ga$ and $\dnu q_\alpha(u)=0$. This yields
\begin{align*}
 \dualp{\cA_q^{\rm ch}Y}{\Phi}
 ={}&(u,L_\alpha\varphi)_\Om
 -\dualp{\tr q_\alpha(u)}{\dnu\varphi}_\Ga\\
 &+\dualp{\dnu u}{\tr\Delta\varphi+\eta}_\Ga
 +\dualp{u_\Ga}{-\dnu\Delta\varphi-\Dl\eta+b_\Ga\eta}_\Ga.
\end{align*}
Since $\tr q_\alpha(u)=\tr\Delta u+\alpha u_\Ga$, the boundary part can
equivalently be written as
\begin{align*}
 &-\dualp{\tr\Delta u}{\dnu\varphi}_\Ga
 +\dualp{\dnu u}{\tr\Delta\varphi+\eta}_\Ga\\
 &\qquad
 +\dualp{u_\Ga}{
 -\alpha\dnu\varphi-\dnu\Delta\varphi
 -\Dl\eta+b_\Ga\eta}_\Ga.
\end{align*}

Let
$\Phi^*=(\varphi,\eta)\in
\Ker(\lambda-(\cA_q^{\rm ch})')$
have smooth representatives. Compactly supported choices of $u$ give
\[
 L_\alpha\varphi=\lambda\varphi
 \quad\text{in }\Om.
\]
The remaining boundary terms contain $u_\Ga$, $\partial_\nu u$
and $\tr\Delta u$. These can be varied independently while
preserving the homogeneous flux condition. The fourth-order
trace theorem says that the jet
map
\[
 \mathcal J_3:W_q^4(\Om)\longrightarrow
 \prod_{j=0}^3W_q^{4-j-1/q}(\Ga),
 \qquad
 u\longmapsto
 \bigl(\tr u,\dnu u,\tr\partial_\nu^2u,
       \tr\partial_\nu^3u\bigr)
\]
is surjective and has a continuous right inverse. In boundary-normal coordinates,
$\tr\Delta u$ equals $\tr\partial_\nu^2u$ plus terms involving only the
first two displayed traces, while $\dnu\Delta u$ equals
$\tr\partial_\nu^3u$ plus lower-jet terms. Hence one may prescribe smooth
values of $u_\Ga=\tr u$, $\dnu u$, and $\tr\Delta u$ independently and then select
the third normal jet so that the single domain constraint
$\dnu q_\alpha(u)=0$, equivalently
$\dnu\Delta u=-\alpha\dnu u$, holds. Comparing the coefficients of these
three independent traces in the
eigenvalue identity
\[
 \dualp{\cA_q^{\rm ch}Y}{\Phi^*}
 =\dualp{Y}{\lambda\Phi^*}
\]
gives successively
\[
 \dnu\varphi=0,
 \qquad
 \eta=-\tr\Delta\varphi,
\]
and
\[
 -\alpha\dnu\varphi-\dnu\Delta\varphi
 -\Dl\eta+b_\Ga\eta=\lambda\eta.
\]
The first of these relations removes the term containing $\alpha$ from the
last one. This gives \eqref{eq:CH-adjoint-new}.

Conversely, if a smooth pair satisfies \eqref{eq:CH-adjoint-new}, insertion
into the expanded bulk--surface identity above cancels the coefficient of
$\tr\Delta u$ and that of $\dnu u$, while the coefficient of $u_\Ga$ becomes
$\lambda\eta$. Hence
\[
 \dualp{\cA_q^{\rm ch}Y}{\Phi^*}
 =\dualp{Y}{\lambda\Phi^*},
 \qquad Y\in D(\cA_q^{\rm ch}).
\]
Since a smooth pair defines an element of $(\cX_q^{\rm ch})'$, this identity
places $\Phi^*$ in $D((\cA_q^{\rm ch})')$ and proves the converse assertion.

\smallskip
\noindent\emph{Construction in the Hilbert realization.}
We use the Hilbert state and its anti-dual
\[
 \cX_2^{\rm ch}=L^2(\Om)\times H^{5/2}(\Ga),
 \qquad
 (\cX_2^{\rm ch})'=L^2(\Om)\times H^{-5/2}(\Ga).
\]
In Green's formula a smooth pair acts by $Y\mapsto(u,\varphi)_\Om+(u_\Ga,\eta)_\Ga$.
Thus $\eta$ is the density of the surface functional in the integral pairing. Its Riesz
vector for the $H^{5/2}$ inner product is obtained by the Sobolev Riesz map.

We first compare the primal eigenspaces for different $q$. If $\cA_q^{\rm
ch}(u,u_\Ga)=\lambda(u,u_\Ga)$, then
\[
 \Delta q_\alpha(u)=\lambda u,\quad \partial_\nu q_\alpha(u)=0,
 \qquad
 \Delta u=q_\alpha(u)-\alpha u,\quad \tr u=u_\Ga,
 \qquad
 -\Delta_\Ga u_\Ga=\lambda u_\Ga-\partial_\nu u-b_\Ga u_\Ga.
\]
Start with $u\in W_q^4$ and $u_\Ga\in W_q^{5-1/q}$.
The first equation gives $q_\alpha(u)\in W_q^6$ by Neumann
regularity, retaining its additive constant. The Dirichlet
equation for $u$, with the given boundary value, then gives
$u\in W_q^5$. This improves the normal derivative in the
surface equation, which gives $u_\Ga\in W_q^{6-1/q}$.
The improved boundary value permits the next Dirichlet step,
now giving $u\in W_q^6$. Iterating gives smoothness up to
the boundary. All these pairs satisfy the same eigenvalue
equations and boundary conditions, so the primal eigenspaces
are independent of $q$ in the stated range.

For $\lambda\ne0$, take a primal Hilbert eigenvector at $\lambda$ and set
\[
 \varphi=-\frac{\Delta u+\alpha u}{\lambda},
 \qquad \eta=u_\Ga.
\]
Then $\Delta\varphi=-u$, $\partial_\nu\varphi=0$,
$L_\alpha\varphi=\lambda\varphi$, and
$\eta=-\tr\Delta\varphi$. The primal surface equation gives the last
equation in \eqref{eq:CH-adjoint-new}. The converse Green identity already
proved therefore makes this a Hilbert transpose eigenvector. The map is
injective, since $u=-\Delta\varphi$ and $u_\Ga=\eta$ recover the primal pair.

\smallskip
\noindent\emph{The adjoint equation at zero.}
Let $(\varphi,\eta)$ be a smooth solution of \eqref{eq:CH-adjoint-new} with
$\lambda=0$, and put $z=-\Delta\varphi$. The trace relation gives $\eta=\tr z$.
Since $\dnu\varphi=0$,
\[
 \int_\Om z\,dx=-\int_\Ga\dnu\varphi\,dS=0.
\]
Substitution in the bulk and surface equations gives
\[
 -\Delta z-\alpha z=0\quad\text{in }\Om,\qquad
 \dnu z-\Dl(\tr z)+b_\Ga\tr z=0\quad\text{on }\Ga.
\]
The two left-hand sides are the components of $W(z,\tr z)$, where $W$ is the
self-adjoint Wentzell operator in $L^2(\Om)\times L^2(\Ga)$ associated with the form
$\mathfrak a_{\alpha,b_\Ga}$ of \eqref{eq:CH-spinodal-form} on the full space
$V$ of \eqref{eq:CH-energy-space}, identifying $z$ with $(z,\tr z)$.
The form is closed and bounded below, and its domain embeds compactly in the product
space. Thus $W$ has compact resolvent. Its kernel consists of the pairs $(z,\tr z)$ with
\[
 z\in Z_0:=\{v\in V:\mathfrak a_{\alpha,b_\Ga}(v,h)=0\text{ for every }h\in V\}.
\]
By \cite[Theorem~3.2]{GalGoldsteinRomanelliWarma2013}, elements of the Wentzell
domain have both bulk component and trace of class $H^2$. The bounded bulk potential
$-\alpha$ preserves this domain. The elliptic bootstrap used in
\cref{prop:CH-open-loop-instability} gives smoothness for the homogeneous problem
and for constant bulk forcing.

We have shown that $z\in Z_0\cap V_0$. Conversely, for each such $z$ the Neumann
problem $-\Delta\varphi=z$, $\dnu\varphi=0$ has the solutions
$\varphi=\mathcal Nz+C$, where $\mathcal N$ is the mean-zero Neumann inverse
used in \eqref{eq:CH-Hminus-one-metric}. The smooth solutions of
\eqref{eq:CH-adjoint-new} at zero are therefore precisely the pairs
\[
 (\varphi,\eta)=(\mathcal Nz+C,\tr z),\qquad z\in Z_0\cap V_0,\quad C\in\C.
\]
The choice $z=0$, $C=1$ gives the bulk mass functional $(1,0)$. For example,
when $\alpha=b_\Ga=0$ the gradient terms in \eqref{eq:CH-spinodal-form} give
$Z_0=\operatorname{span}\{1\}$, so all smooth adjoint zero modes are multiples of $(1,0)$.
In general the pair determines $z=-\Delta\varphi$ and $C$, the bulk mean of
$\varphi$. Hence the smooth adjoint solution space has dimension $1+\dim(Z_0\cap V_0)$.

\smallskip
\noindent\emph{Dimension of the primal kernel.}
To justify the count in the full dual space we need the primal geometric
multiplicity at zero. For a primal zero mode, $q_\alpha(u)$ is harmonic with
homogeneous Neumann condition. Connectedness gives $q_\alpha(u)=c$ for a constant
$c$. Together with the stationary surface equation this says
\[
 W(u,\tr u)=(-c\,\mathbf{1}_\Om,0),\qquad
 \mathfrak a_{\alpha,b_\Ga}(u,v)=-c(1,v)_\Om\quad(v\in V).
\]
Conversely, any solution of this Wentzell problem is smooth and satisfies the
strong Cahn--Hilliard equations at zero. Testing the forcing against
$(z,\tr z)\in\Ker W$ gives the necessary condition
\[
 c\int_\Om\overline z\,dx=0\qquad\text{for every }z\in Z_0.
\]
Only the bulk integral occurs because the surface component of the forcing is zero.
The condition is also sufficient, since self-adjointness and compact resolvent give
$\Ran W=(\Ker W)^\perp$.
If $Z_0\subset V_0$, every $c$ is admissible. Take one solution $u_1$ for $c=1$.
All solutions have the form $u=c u_1+z$, $z\in Z_0$, giving dimension
$1+\dim Z_0$. If some $z\in Z_0$ has nonzero bulk mean, then $c=0$. The primal
kernel has dimension $\dim Z_0$ in this case, and the bulk-mean functional has a
kernel of codimension one in $Z_0$. In either case,
\[
 \dim\Ker\cA_2^{\rm ch}=1+\dim(Z_0\cap V_0).
\]
This agrees with the adjoint count also when $Z_0\cap V_0$ is nontrivial.

\smallskip
\noindent\emph{Comparison with the fixed-$q$ transpose.}
It remains to rule out further eigenfunctionals in $(\cX_q^{\rm ch})'$.
Here we use the Fredholm index of the Cahn--Hilliard realization itself.
Compact resolvent gives index zero for $\overline\lambda-\cA_q^{\rm ch}$,
so the dimension of its kernel equals the codimension of its range.
The annihilator of that range is $\Ker(\lambda-(\cA_q^{\rm ch})')$ in our
anti-dual convention. Consequently,
\[
 \dim\Ker(\lambda-(\cA_q^{\rm ch})')
 =\dim\Ker(\overline\lambda-\cA_q^{\rm ch})
 =\dim\Ker(\lambda-\cA_2^{\rm ch}).
\]
The second equality uses the common primal eigenspaces and the
real coefficients, which identify the dimensions at $\lambda$
and $\overline\lambda$. The Green identity puts the smooth
Hilbert pairs in the $q$ transpose eigenspace, and the integral
pairing is injective on these pairs. At nonzero eigenvalues the
construction is injective from the corresponding primal space;
at zero we have counted the independent pairs separately.
In both cases the displayed dimension is attained. Thus every
$q$ transpose eigenvector has one of these representatives.
This comparison uses geometric multiplicities, so no
semisimplicity is needed.

\smallskip
\noindent\emph{The control observations.}
Take $Z=\cD_{\kappa,q}^{g}e=(z,z_\Ga)$. Its stationary equations give
$L_\alpha z=-\kappa z$ and
$\partial_\nu z-\Delta_\Ga z_\Ga+b_\Ga z_\Ga=-\kappa z_\Ga$,
while $\partial_\nu q_\alpha(z)=e$. The full Green identity therefore gives
\[
 -\kappa\dualp{Z}{\Phi^*}
 =\dualp{Z}{(\cA_q^{\rm ch})'\Phi^*}
   +\dualp{e}{\tr\varphi}_\Ga.
\]
Using $\bbA_q^{\rm ch}=-\cA_q^{\rm ch}$ in the extrapolation duality,
\[
 \dualp{B_{g,q}e}{\Phi^*}
 =\dualp{Z}{(\kappa-(\bbA_q^{\rm ch})')\Phi^*}
 =-\dualp{e}{\tr\varphi}_\Ga.
\]
Thus the observation is $-\tr\varphi$ for the fixed physical datum
$e=\partial_\nu(\Delta u+\alpha u)$. Its sign also follows by testing
the constant adjoint mode: the bulk equation gives
$\frac{d}{dt}\int_\Om u=-\int_\Ga e$.
A direct input pairs as $\dualp{h}{\eta}_\Ga$, so its observation is $\eta$ with a plus
sign. Multiplication by the self-adjoint cutoffs
proves \eqref{eq:CH-localized-observations-new}. In particular,
\[
 (\cD_{\kappa,q}^{g})'(\kappa-(\bbA_q^{\rm ch})')\Phi^*
 =-\tr\varphi.
\]
This is the PDE-specific instance of
\eqref{eq:application-observation-identification};
\cref{cor:CH-shift-independent} makes it independent of the auxiliary shift.
\end{proof}

\begin{remark}\label{rem:CH-surface-dual-variable-new}
The primal state has surface component $u_\Ga=\tr u$.
For the adjoint pair, the coefficient of $\partial_\nu u$
in Green's formula gives $\eta=-\tr\Delta\varphi$.
Thus the dynamic input observes the boundary value of
$-\Delta\varphi$, and the flux input observes $-\tr\varphi$.
\end{remark}

\subsection{The Cahn--Hilliard unique continuation property}

By \cref{prop:CH-transpose-new}, every transpose eigenspace
in the range $2\le q<5$ is represented by the same smooth
pairs as in the Hilbert setting. We can therefore prove the
UCP for these pairs once, using $H^2$ continuation.
The two observations give the values of $\varphi$ and
$\Delta\varphi$ on the patch. The adjoint boundary equations
supply both normal derivatives.

\begin{lemma}[UCP for the two-channel Cahn--Hilliard eigenproblem]\label{lem:CH-UCP-new}
Let $\lambda\in\C$ and let $(\varphi,\eta)$ be a smooth adjoint eigenfunction satisfying \eqref{eq:CH-adjoint-new}. Assume the overdetermination
\begin{equation}\label{eq:CH-overdetermination-new}
 \tr\varphi=0,
 \qquad
 \eta=0
 \qquad\text{on }\Gz.
\end{equation}
Then
\begin{equation}\label{eq:CH-UCP-conclusion-new}
 \varphi\equiv0\quad\text{in }\Om,
 \qquad
 \eta\equiv0\quad\text{on }\Ga.
\end{equation}
\end{lemma}

\begin{proof}
The adjoint domain gives $\dnu\varphi=0$ on all of $\Ga$. From $\eta=-\tr\Delta\varphi$ and \eqref{eq:CH-overdetermination-new},
\[
 \tr\Delta\varphi=0
 \qquad\text{on }\Gz.
\]
Since $\eta$ vanishes on the open surface patch, $\Dl\eta=0$ there. The surface eigenvalue equation gives
\[
 \dnu\Delta\varphi=0
 \qquad\text{on }\Gz.
\]
Thus the complete fourth-order Cauchy data vanish:
\begin{equation}\label{eq:CH-complete-Cauchy-new}
 \varphi=\dnu\varphi=\Delta\varphi=\dnu\Delta\varphi=0
 \qquad\text{on }\Gz.
\end{equation}

Set $w=\Delta\varphi$. Then
\begin{equation}\label{eq:CH-second-order-system-new}
 \begin{cases}
 -\Delta\varphi+w=0,\\
 -\Delta w-\alpha w+\lambda\varphi=0
 \end{cases}
 \qquad\text{in }\Om,
\end{equation}
and
\[
 \varphi=\dnu\varphi=w=\dnu w=0
 \qquad\text{on }\Gz.
\]
Extend both functions by zero across the patch. The zero extensions are locally $H^2$ and satisfy
\begin{equation}\label{eq:CH-extended-system-new}
 -\Delta
 \binom{\widetilde\varphi}{\widetilde w}
 +
 \begin{pmatrix}0&1\\ \lambda&-\alpha\end{pmatrix}
 \binom{\widetilde\varphi}{\widetilde w}=0
\end{equation}
in distributions by \cref{lem:H2-zero-extension-new}. The extended pair vanishes
on the exterior part of the chart. Thus $(\varphi,w)$ satisfies the hypotheses
of the boundary continuation result, \cref{cor:boundary-system-UCP-new}, with the
constant coupling matrix in \eqref{eq:CH-extended-system-new}. It follows that
$\varphi=w=0$ throughout $\Om$, and hence $\eta=-\tr w=0$.
\end{proof}

For the $q$-realization, the cutoffs are positive on the
common patch $\Gz$, so zero observations give the hypotheses
of the lemma. The Hilbert-to-$q$ comparison then gives the
Hautus property
\begin{equation}\label{eq:CH-Hautus-new}
 \Phi^*\in\Ker(\overline\mu-(\bbA_q^{\rm ch})'),
 \quad
 \chi_1\tr\varphi=0,
 \quad
 \chi_2\eta=0
 \quad\Longrightarrow\quad
 \Phi^*=0.
\end{equation}
Only the spatial exponent enters this comparison; the temporal
exponent $p$ is chosen in the maximal-regularity theorem.

\subsection{The finite-dimensional matrices}

Form the control matrices from the two smooth observations. By Lemma~\ref{lem:observation-selection}, one choice of profiles gives full row rank at every critical eigenvalue.

Let $\mu_i$ be a distinct critical eigenvalue of $\bbA_q^{\rm ch}=-\cA_q^{\rm ch}$ with geometric multiplicity $\ell_i$, and let
\[
 \Phi^*_{ij}=(\varphi^*_{ij},\eta^*_{ij}),
 \qquad j=1,\ldots,\ell_i,
\]
be a basis of $\Ker(\overline\mu_i-(\bbA_q^{\rm ch})')$. Define
\begin{align}
\mathcal V_g^{\rm ch}
 &:=\operatorname{span}
 \left\{
  \tr\varphi^*_{ij}:
  1\le i\le M,\ 1\le j\le\ell_i
 \right\}
 \subset U_{g,q}^{\rm ch},
 \label{eq:CH-observation-generated-g}\\
\mathcal V_h^{\rm ch}
 &:=\operatorname{span}
 \left\{
  \eta^*_{ij}:
  1\le i\le M,\ 1\le j\le\ell_i
 \right\}
 \subset U_{h,q}^{\rm ch}.
 \label{eq:CH-observation-generated-h}
\end{align}
The inclusions follow directly from elliptic regularity. In particular, the
spatial regularity required by both control channels is inherited from the
adjoint eigenfunctions, before the fixed smooth multipliers are applied.

Put $K=\max_i\ell_i$ and choose
\[
 g_1,\ldots,g_K\in\mathcal V_g^{\rm ch},
 \qquad
 h_1,\ldots,h_K\in\mathcal V_h^{\rm ch}.
\]
Define
\begin{equation}\label{eq:CH-W-matrix-new}
 W_i=
 \left[
 -\int_{\Ga} \chi_1g_k\,\overline{\tr\varphi^*_{ij}}\,dS
 \right]_{\substack{1\le j\le\ell_i\\1\le k\le K}}
\end{equation}
and
\begin{equation}\label{eq:CH-H-matrix-new}
 H_i=
 \left[
 \int_{\Ga} \chi_2h_k\,\overline{\eta^*_{ij}}\,dS
 \right]_{\substack{1\le j\le\ell_i\\1\le k\le K}}.
\end{equation}
These entries pair the design profiles with the localized
observations in
\eqref{eq:CH-localized-observations-new}. The UCP
\cref{lem:CH-UCP-new} and
\cref{lem:observation-selection} yield a simultaneous choice for which
\begin{equation}\label{eq:CH-rank-new}
 \rank[W_i\mid H_i]=\ell_i,
 \qquad i=1,\ldots,M.
\end{equation}
The sign in $W_i$ is the generator-side flux sign derived in
\cref{prop:CH-transpose-new}. Multiplying that entire input block by $-1$
preserves rank and leaves the observation-generated span unchanged.
Pole assignment uses the actual signed block $[W_i\mid H_i]$; if gains
were instead computed with the opposite block sign, their flux rows must
also be reversed. The physical datum in \eqref{eq:CH-flux-new} is unchanged.
Thus at most $K$ profiles in each family suffice for the critical subsystem.
The feedbacks have the form
\begin{subequations}\label{eq:CH-feedbacks-new}
\begin{align}
 v_1(t,x)&=\sum_{k=1}^K
 \dualp{P_\omega Y(t)}{p_k}g_k(x),\label{eq:CH-feedback-g-new}\\
 v_2(t,x)&=\sum_{k=1}^K
 \dualp{P_\omega Y(t)}{q_k}h_k(x),\label{eq:CH-feedback-h-new}
\end{align}
\end{subequations}
for suitable dual critical vectors $p_k,q_k$.

\subsection{Necessity of the two boundary channels}

The rank condition \eqref{eq:CH-rank-new} uses both input matrices. Can one of
them be omitted? With surface control alone, \cref{prop:CH-one-channel-new}
exhibits an unobserved zero mode on every domain. For flux control alone,
\cref{thm:CH-flux-only-obstruction} constructs a different unobserved mode on a
particular disk. Its eigenvalue gives an upper bound on the attainable decay rate
there. Together these statements give \cref{cor:CH-two-channel-sharpness}.

\begin{proposition}[Failure of the one-channel Hautus condition]\label{prop:CH-one-channel-new}
Set $v_1\equiv0$ and retain only the dynamic boundary control in \eqref{eq:CH-dynamic-new}. Then
\begin{equation}\label{eq:CH-one-channel-failure-new}
 \Ker((\bbA_q^{\rm ch})')\cap\Ker\mathbb B_{h,q}'\ne\{0\}.
\end{equation}
Hence the full state space cannot be exponentially stabilized to zero by the dynamic boundary channel alone.
\end{proposition}

\begin{proof}
When $v_1=0$, the flux $\partial_\nu(\Delta u+\alpha u)$
vanishes. Integrating the bulk equation gives
\[
 \frac{d}{dt}\int_\Om u(t,x)\,dx
 =-\int_\Ga\partial_\nu(\Delta u+\alpha u)\,dS=0.
\]
This holds for any input in the surface equation. A state with
nonzero bulk mass cannot converge to zero.

The adjoint pair $(\varphi,\eta)=(1,0)$ satisfies
\eqref{eq:CH-adjoint-new} at $\lambda=0$ and has zero dynamic
observation. It represents the conserved mass functional.
This proves the claimed failure of the Hautus condition.
\end{proof}

The argument concerns the full state space. It does not decide
whether dynamic boundary feedback suffices on the invariant
subspace of zero bulk mass. With the flux input present the
mass derivative is $-\int_\Ga\chi_1v_1\,dS$, so the controller
can change the mass.

For flux-only control, choose a clamped biharmonic mode on a disk.
Its trace is zero, so the flux input cannot detect it. The remaining
condition is the adjoint surface equation; we choose the disk radius
so that the mode satisfies it as well.

\begin{theorem}[Flux-only obstruction on a smooth disk]
\label{thm:CH-flux-only-obstruction}
Let $2\le q<5$ and specialize to the principal member
$\alpha=b_\Ga=0$. There exist a radius $R_*>0$, a number $\lambda_*>0$, and
a nonzero smooth transpose eigenvector
\[
 \Phi_*=(\varphi_*,\eta_*)
\]
for the Cahn--Hilliard realization on
$\Omega_*=B_{R_*}(0)\subset\R^2$ such that
\begin{equation}\label{eq:CH-disk-eigen-observations}
 (\bbA_q^{\rm ch})'\Phi_*=-\lambda_*\Phi_*,
 \qquad
 \mathbb B_{g,q}'\Phi_*=0,
 \qquad
 \mathbb B_{h,q}'\Phi_*\ne0.
\end{equation}
Consequently, every well-defined finite-rank flux-only feedback realization
of the class considered in this paper leaves $-\lambda_*$ as an eigenvalue of
the transpose closed-loop generator, and hence as a spectral value of the
closed-loop generator. In particular, no such flux-only closed-loop semigroup can satisfy
\begin{equation}\label{eq:CH-flux-only-impossible-decay}
 \|e^{t\bbA_{F_g,q}^{\rm ch}}\|_{\cL(\cX_q^{\rm ch})}
 \le M_\beta e^{-\beta t},
 \qquad t\ge0,
\end{equation}
for any $\beta>\lambda_*$. The construction below gives the following
rounded numerical values (the existence proof does not depend on them):
\begin{equation}\label{eq:CH-disk-numerics}
 R_*\approx3.4099480810,
 \qquad
 \lambda_*\approx0.7718909119.
\end{equation}
\end{theorem}

\begin{proof}

Let $J_\nu$ and $I_\nu$ be the Bessel and modified Bessel functions of the first kind.
We use the derivative identities in \cite[Chapter~10]{NISTDLMF}. Denote the first
positive zeros of $J_0$ and $J_1$ by $j_{0,1}$ and $j_{1,1}$, respectively. By
interlacing, $j_{0,1}<j_{1,1}<j_{0,2}$. The signs near zero thus give $J_1(j_{0,1})>0$
and $J_0(j_{1,1})<0$ \cite[Section~10.21(i)]{NISTDLMF}. Define
\begin{equation}\label{eq:CH-Bessel-F}
 \mathfrak f(z):=J_0(z)I_1(z)+J_1(z)I_0(z).
\end{equation}
Since $J_1(j_{0,1})>0$, $J_0(j_{1,1})<0$, and $I_0,I_1>0$ on
$(0,\infty)$,
\[
 \mathfrak f(j_{0,1})>0,
 \qquad
 \mathfrak f(j_{1,1})<0.
\]
Hence there is a number
\begin{equation}\label{eq:CH-Bessel-root}
 z_*\in(j_{0,1},j_{1,1})
 \quad\text{such that}\quad
 J_0(z_*)I_1(z_*)+J_1(z_*)I_0(z_*)=0.
\end{equation}
The root in this interval is unique: the derivative identities give
$(z\mathfrak f(z))'=2zJ_0(z)I_0(z)<0$ there, since $J_0<0$ and
$I_0>0$. Thus the numerical computation below selects the same root as
the analytic construction.

For the numerical values we evaluate the Bessel series with
rational bounds. For $\nu=0,1$, the terms of $I_\nu(z)$ are
$(z/2)^{2m+\nu}/(m!(m+\nu)!)$, and those of $J_\nu(z)$ have the
additional factor $(-1)^m$. With 40 terms retained and $0<z<4$,
the absolute tail is bounded by the first omitted absolute term
divided by $1-4/41^2$. The resulting endpoint evaluations are
\begin{equation}\label{eq:CH-Bessel-root-bracket}
 \mathfrak f(3.19622061)\approx 2.41\times10^{-8}>0,
 \qquad
 \mathfrak f(3.19622062)\approx-1.25\times10^{-8}<0.
\end{equation}
At each midpoint the rational bounds decide the sign of
$\mathfrak f$. Replacing the endpoint of the same sign for
100 steps gives a bracket of width $10^{-8}2^{-100}<8\times10^{-39}$
and $z_*\approx3.1962206166$. The analytic argument above
establishes existence and uniqueness independently of these
numerical values.
Put
\begin{equation}\label{eq:CH-disk-scaling}
 \rho_*:=\frac{I_1(z_*)}{I_0(z_*)},
 \qquad
 k_*:=\rho_*^{1/3},
 \qquad
 R_*:=\frac{z_*}{k_*},
 \qquad
 \lambda_*:=k_*^4.
\end{equation}
All four quantities are positive. The radius places the clamped boundary at the Bessel root.
The choice of $k_*$ is determined by the surface eigenvalue
equation, as \eqref{eq:CH-disk-ratio} will show. On $B_{R_*}(0)$ define the radial function
\begin{equation}\label{eq:CH-disk-mode}
 \varphi_*(r)
 :=I_0(z_*)J_0(k_*r)-J_0(z_*)I_0(k_*r),
 \qquad 0\le r\le R_*.
\end{equation}
For radial functions in two dimensions,
\[
 \Delta J_0(k_*r)=-k_*^2J_0(k_*r),
 \qquad
 \Delta I_0(k_*r)=k_*^2I_0(k_*r).
\]
It follows that
\begin{equation}\label{eq:CH-disk-bulk-equation}
 \Delta^2\varphi_*=k_*^4\varphi_*=\lambda_*\varphi_*.
\end{equation}
Since $k_*R_*=z_*$, the definition of $\varphi_*$ gives
\[
 \varphi_*(R_*)=0.
\]
Using $J_0'=-J_1$, $I_0'=I_1$, and
\eqref{eq:CH-Bessel-root}, we also obtain
\begin{equation}\label{eq:CH-disk-clamped-data}
 \varphi_*'(R_*)
 =-k_*\bigl[I_0(z_*)J_1(z_*)+J_0(z_*)I_1(z_*)\bigr]
 =0.
\end{equation}
Thus $\varphi_*$ has the clamped boundary data
$\tr\varphi_*=\dnu\varphi_*=0$.

Set $w_*:=\Delta\varphi_*$. Directly from
\eqref{eq:CH-disk-mode},
\begin{align}
 w_*(R_*)&=-2k_*^2I_0(z_*)J_0(z_*),
 \label{eq:CH-disk-w-boundary}\\
 w_*'(R_*)&=-2k_*^3J_0(z_*)I_1(z_*).
 \label{eq:CH-disk-w-normal}
\end{align}
Here $J_0(z_*)\ne0$ because
$z_*\in(j_{0,1},j_{1,1})$, so $w_*(R_*)\ne0$. Moreover,
\begin{equation}\label{eq:CH-disk-ratio}
 \frac{w_*'(R_*)}{w_*(R_*)}
 =k_*\frac{I_1(z_*)}{I_0(z_*)}
 =k_*\rho_*=k_*^4=\lambda_*.
\end{equation}
Define the constant boundary component
\begin{equation}\label{eq:CH-disk-eta}
 \eta_*:=-w_*(R_*).
\end{equation}
Because $\varphi_*$ is radial, this boundary component is constant along
the circle $\Gamma_*=\partial B_{R_*}(0)$. In the angular coordinate
$\vartheta$, the surface Laplacian is
$\Delta_{\Gamma_*}=R_*^{-2}\partial_\vartheta^2$, so
$\Dl\eta_*=0$. Also $\eta_*\ne0$, and
\[
 \eta_*=-\tr\Delta\varphi_*.
\]
Since $\Dl\eta_*=0$ and $b_\Ga=0$, the identity \eqref{eq:CH-disk-ratio} gives
\[
 -\dnu\Delta\varphi_* -\Dl\eta_*
 =-w_*'(R_*)
 =-\lambda_*w_*(R_*)
 =\lambda_*\eta_*.
\]
Together with \eqref{eq:CH-disk-bulk-equation} and
\eqref{eq:CH-disk-clamped-data}, this verifies the adjoint
eigenproblem \eqref{eq:CH-adjoint-new}. The converse part of
\cref{prop:CH-transpose-new} therefore gives
\[
 \Phi_*\in\Ker(\lambda_*-(\cA_q^{\rm ch})'),
 \qquad
 (\bbA_q^{\rm ch})'\Phi_*=-\lambda_*\Phi_*.
\]

The flux observation vanishes on the whole boundary:
\[
 \mathbb B_{g,q}'\Phi_*
 =-\chi_1\tr\varphi_*=0.
\]
In contrast, \eqref{eq:CH-localization-new} and $\eta_*\ne0$ give
\[
 \mathbb B_{h,q}'\Phi_*=\chi_2\eta_*\ne0.
\]
Let $\bbA_{F_g,q}^{\rm ch}$ be any well-defined flux-only feedback
realization in the present class. For $Y\in D(\bbA_{F_g,q}^{\rm ch})$, the
extrapolation duality and the vanishing flux observation give
\[
 \dualp{\bbA_{F_g,q}^{\rm ch}Y}{\Phi_*}
 =\dualp{Y}{(\bbA_q^{\rm ch})'\Phi_*}
 =-\lambda_*\dualp{Y}{\Phi_*}.
\]
Hence $\Phi_*\in D((\bbA_{F_g,q}^{\rm ch})')$ and
\begin{equation}\label{eq:CH-disk-fixed-eigenvalue}
 (\bbA_{F_g,q}^{\rm ch})'\Phi_*=-\lambda_*\Phi_*.
\end{equation}
Thus $-\lambda_*$ remains in the closed-loop spectrum. If
\eqref{eq:CH-flux-only-impossible-decay} held with $\beta>\lambda_*$, then
since $\cX_q^{\rm ch}$ is reflexive, the strongly continuous transpose
semigroup, acting on $\Phi_*$, would give
\[
 e^{-\lambda_*t}\|\Phi_*\|
 \le M_\beta e^{-\beta t}\|\Phi_*\|,
 \qquad t\ge0,
\]
which is impossible as $t\to\infty$.

To obtain $R_*$ and $\lambda_*$ from the bracket for $z_*$,
bound $I_0(z_*)$ and $I_1(z_*)$ using their positive series
and monotonicity on the positive axis. Divide these bounds to
enclose $\rho_*$ and bisect for the positive cube root in
\eqref{eq:CH-disk-scaling}. Substitution gives
$R_*=3.409948081002\ldots$ and
$\lambda_*=0.771890911948\ldots$, which round to
\eqref{eq:CH-disk-numerics}.
\end{proof}

\begin{corollary}[Necessity for a general arbitrary-rate theorem]
\label{cor:CH-two-channel-sharpness}
Neither channel can be discarded from a Cahn--Hilliard stabilization theorem
that is required to hold on every smooth bounded domain with an arbitrary
prescribed exponential decay rate.
\end{corollary}

\begin{proof}
The dynamic-only obstruction on every domain is
\cref{prop:CH-one-channel-new}. The flux-only obstruction on the explicit
smooth disk, for every target rate $\beta>\lambda_*$, is
\cref{thm:CH-flux-only-obstruction}.
\end{proof}

\begin{remark}[Scope of the sharpness result]
\label{rem:CH-sharpness-scope}
For $\alpha=b_\Ga=0$ on $B_{R_*}(0)$, the fixed spectral value $-\lambda_*$ excludes
rates $\beta>\lambda_*$. A flux-only result on a different domain or for different
coefficients requires the corresponding one-channel test.
\end{remark}

From this point onward we again fix arbitrary $\alpha\ge0$ and
$b_\Ga\ge0$.

\subsection{The strong closed-loop generator and boundary-lifting factorization}

The coordinate feedbacks in \eqref{eq:CH-feedbacks-new} give physical boundary data after synthesis and multiplication by the cutoffs.

Let
\[
 G_1a=\sum_{k=1}^Ka_kg_k,
 \qquad
 G_2a=\sum_{k=1}^Ka_kh_k,
 \qquad a\in\C^K,
\]
and put
\begin{equation}\label{eq:CH-effective-synthesis-maps}
 \widehat G_1:=M_{\chi_1}G_1,
 \qquad
 \widehat G_2:=M_{\chi_2}G_2.
\end{equation}
The maps $F_1,F_2$ in \eqref{eq:CH-feedbacks-new} return the $K$ scalar coefficients.
Composing with $\widehat G_1,\widehat G_2$ gives the two physical feedbacks of
Proposition~\ref{prop:strong-domain-general}. In \eqref{eq:CH-controlled-new} the
boundary data are therefore
\[
 \chi_1v_1=\widehat G_1F_1Y,
 \qquad
 \chi_2v_2=\widehat G_2F_2Y.
\]
Write
\[
 D_q^g(\kappa):=\cD_{\kappa,q}^{g}\widehat G_1.
\]
The closed-loop generator is
\begin{equation}\label{eq:CH-bbAF-extrap-new}
 \bbA_{F,q}^{\rm ch}
 =\left(\bbA_{q,-1}^{\rm ch}
 +B_{g,q}\widehat G_1F_1
 +B_{h,q}\widehat G_2F_2\right)\big|_{\cX_q^{\rm ch}}.
\end{equation}
Since $B_{g,q}=(\kappa-\bbA_{q,-1}^{\rm ch})\cD_{\kappa,q}^{g}$, the boundary-lifting factorization is
\begin{equation}\label{eq:CH-boundary-factor-new}
\bbA_{F,q}^{\rm ch}
 =\bbA_{q,-1}^{\rm ch}(I-D_q^g(\kappa)F_1)
 +G_q^{\rm ch},
\end{equation}
where
\begin{equation}\label{eq:CH-G-bounded-new}
 G_q^{\rm ch}
 =\kappa D_q^g(\kappa)F_1+B_{h,q}\widehat G_2F_2
\end{equation}
is bounded and finite rank. By \cref{cor:CH-shift-independent}, $\kappa$ can be enlarged without changing the control operator or the rank matrices, and may be chosen so that $I-D_q^g(\kappa)F_1$ is invertible.

\begin{proposition}[Concrete CH feedback domain and cancellation]\label{prop:CH-strong-domain-explicit}
The domain of \eqref{eq:CH-bbAF-extrap-new} is
\begin{equation}\label{eq:CH-bbAF-domain-new}
 \begin{aligned}
 D(\bbA_{F,q}^{\rm ch})=\bigl\{(u,u_\Ga)&\in W_q^4(\Om)
 \times W_q^{5-1/q}(\Ga):\\
 &\tr u=u_\Ga,
 \qquad
 \dnu(\Delta u+\alpha u)
 =\widehat G_1F_1(u,u_\Ga)\bigr\}.
 \end{aligned}
\end{equation}
On this domain,
\begin{equation}\label{eq:CH-bbAF-action-new}
 \bbA_{F,q}^{\rm ch}\binom{u}{u_\Ga}
 =\binom{-\Delta^2u-\alpha\Delta u}
 {-\dnu u+\Dl u_\Ga-b_\Ga u_\Ga
   +\widehat G_2F_2(u,u_\Ga)}.
\end{equation}
Hence $Y'=\bbA_{F,q}^{\rm ch}Y$ is exactly \eqref{eq:CH-controlled-new} with the feedbacks \eqref{eq:CH-feedbacks-new}.
\end{proposition}

\begin{proof}

Let $Y=(u,u_\Ga)$ have the Sobolev regularity in \eqref{eq:CH-bbAF-domain-new}, put $e=\widehat G_1F_1Y$, and set
\[
 Z=\cD_{\kappa,q}^{g}e=(z,z_\Ga).
\]
The pair $Z$ satisfies $\tr z=z_\Ga$ and
$\dnu(\Delta z+\alpha z)=e$. Therefore
\[
 Y-Z\in D(\bbA_q^{\rm ch})
 \quad\Longleftrightarrow\quad
 \tr u=u_\Ga\ \text{ and }\ \dnu(\Delta u+\alpha u)=e.
\]
The trace link is included because
$\tr(u-z)-(u_\Ga-z_\Ga)=\tr u-u_\Ga$; the lift removes the flux
datum but cannot remove a trace mismatch. Conversely, if the corrected
pair lies in the homogeneous domain, adding the stationary lift gives
the stated ambient Sobolev regularity as well as these two relations.
This proves both inclusions in \eqref{eq:CH-bbAF-domain-new} and, equivalently,
\[
 D(\bbA_{F,q}^{\rm ch})
 =\{Y:(I-D_q^g(\kappa)F_1)Y\in D(\bbA_q^{\rm ch})\}.
\]

The stationary lifting equations imply, at the level of differential expressions,
\[
 \binom{-\Delta^2z-\alpha\Delta z}
 {-\dnu z+\Dl z_\Ga-b_\Ga z_\Ga}
 =\kappa\binom{z}{z_\Ga}.
\]
Consequently the $\kappa$-dependent terms cancel:
\begin{align*}
 &\bbA_{q,-1}^{\rm ch}(Y-Z)+\kappa Z
 =\binom{-\Delta^2u-\alpha\Delta u}
 {-\dnu u+\Dl u_\Ga-b_\Ga u_\Ga}.
\end{align*}
Adding $B_{h,q}\widehat G_2F_2Y=(0,\widehat G_2F_2Y)$ gives \eqref{eq:CH-bbAF-action-new}. This also gives the continuous embedding of the feedback graph
domain into the ambient Sobolev product. In fact, $Y-Z$ is
controlled in the open-loop graph norm by the feedback graph
norm of $Y$, and the lifting estimate controls $Z$ in the
Sobolev norm by $\|Y\|_{\cX_q^{\rm ch}}$.
\end{proof}

\subsection{Stabilization and closed-loop maximal regularity}

Apply \cref{thm:abstract-closed-loop} with the flux lifting of \cref{prop:CH-lifting-fractional-new} and the two-channel UCP of \cref{lem:CH-UCP-new}.

\begin{theorem}[Cahn--Hilliard finite-dimensional boundary stabilization]\label{thm:CH-final-new}
Let $\alpha\ge0$, $b_\Ga\ge0$, $2\le q<5$, and $p\in(1,\infty)$.
Fix the cutoffs in \eqref{eq:CH-localization-new}. For every
prescribed decay rate $\beta>0$, there exist design profiles
\[
 g_k\in\mathcal V_g^{\rm ch}\subset W_q^{1-1/q}(\Ga),
 \qquad
 h_k\in\mathcal V_h^{\rm ch}\subset W_q^{3-1/q}(\Ga),
 \qquad k=1,\ldots,K,
\]
together with feedbacks of the form \eqref{eq:CH-feedbacks-new}. With the physical profiles $\chi_1g_k$ and $\chi_2h_k$, the following assertions hold.
\begin{enumerate}
 \item the closed-loop semigroup satisfies
 \begin{equation}\label{eq:CH-decay-final-new}
  \|e^{t\bbA_{F,q}^{\rm ch}}\|_{\cL(\cX_q^{\rm ch})}
  \le M_\beta e^{-\beta t},\qquad t\ge0;
 \end{equation}
 \item the strong closed-loop generator is given by \eqref{eq:CH-bbAF-domain-new}--\eqref{eq:CH-bbAF-action-new};
 \item $-\bbA_{F,q}^{\rm ch}$ has maximal $L^p$-regularity on finite intervals and on $(0,\infty)$;
 \item for initial data in
 $(\cX_q^{\rm ch},D(\bbA_{F,q}^{\rm ch}))_{1-1/p,p}$, the solution
 satisfies \eqref{eq:CH-state-regularity-new}, and the feedback signals
 have the required boundary-data regularity. If $p>4q/(q-1)$,
 the initial state satisfies
 \[
  \partial_\nu(\Delta u_0+\alpha u_0)=\widehat G_1F_1Y_0.
 \]
\end{enumerate}
If $\alpha>\alpha_c(\Om,b_\Ga)$, the uncontrolled generator has a positive
real eigenvalue by \cref{prop:CH-open-loop-instability}, whereas the feedback
still yields the arbitrarily prescribed decay estimate
\eqref{eq:CH-decay-final-new}.
\end{theorem}

\begin{proof}
Choose $\omega>\beta$. Lemma~\ref{lem:CH-UCP-new} gives joint injectivity on each critical
adjoint eigenspace. Lemma~\ref{lem:observation-selection} selects profiles satisfying
\eqref{eq:CH-rank-new}, and \cref{thm:critical-stabilization} assigns the poles.
The surface input is bounded by \eqref{eq:CH-localized-Bh-new}. For the flux,
\cref{prop:CH-lifting-fractional-new} gives \eqref{eq:abstract-D-fractional-full}
with $\theta=1-1/q-\varepsilon$. By \cref{cor:CH-shift-independent} we may now
choose the shift. On the domain of \cref{prop:CH-strong-domain-explicit},
\cref{thm:adjoint-MR-general} gives generation and finite-interval maximal regularity.
Theorem~\ref{thm:full-abstract-stabilization} yields \eqref{eq:CH-decay-final-new},
so \cref{thm:adjoint-MR-general} also applies on the half-line.

Finally, maximal regularity gives $Y\in W^{1,p}(0,T;\cX_q^{\rm ch})$. Therefore every coefficient
\[
 a_k(t)=\dualp{P_\omega Y(t)}{p_k},
 \qquad
 b_k(t)=\dualp{P_\omega Y(t)}{q_k}
\]
belongs to $W^{1,p}(0,T)$. The fixed spatial factors in the two boundary
data are $\chi_1g_k\in W_q^{1-1/q}(\Ga)$ and
$\chi_2h_k\in W_q^{3-1/q}(\Ga)$. Applying
\cref{lem:separated-signal} in these two spaces gives the required time and
space regularity. The regularity of the adjoint eigenfunctions ensures the stated
spatial memberships of the profiles.

To see the initial compatibility in (4), interpolate the graph
domain embedding of \cref{prop:CH-strong-domain-explicit} with
the base space. The bulk component of the initial state belongs
to $B_{q,p}^{4-4/p}(\Om)$. Its third-order flux trace is continuous
on that space when $4-4/p>3+1/q$, which is
$p>4q/(q-1)$. The domain is dense in the real interpolation
space for finite $p$. The flux relation on the domain thus
passes to the initial state, by continuity of the trace and
of the feedback (the equality may be tested in distributions
on $\Ga$). At the critical equality we retain
the interpolation-space formulation.

For $p=q<5$, the map $I-D_q^g(\kappa)F_1$ is an isomorphism
of the feedback domain onto the open-loop domain in their graph
norms, and is invertible on the base space. It and its inverse
preserve the set in \eqref{eq:CH-MR-initial-regularity}, since
the lift belongs to that set. Interpolating the domain
isomorphism therefore gives the same diagonal trace space as
in \cref{prop:CH-lifting-fractional-new}, with no initial flux
compatibility imposed.
\end{proof}

\begin{remark}[Other lower-order terms]\label{rem:CH-lower-order-new}
For the constant coefficients considered here, the total-flux
term is included both in the lifting and in the Green formula.
With different lower-order terms, these two calculations must be
made for the new boundary problem. In particular, the observation
identities must again give the Cauchy data for continuation.
Appendix~\ref{app:UCP} applies once the resulting interior system
has a common Laplacian principal part and bounded zeroth-order
coupling.
\end{remark}
\section{Further remarks and conclusion}\label{sec:conclusion}

\subsection{Dynamic boundary control versus classical boundary lifting}\label{subsec:comparison-final}

 For Dirichlet, Neumann or Robin feedback, the strong realization imposes the feedback value in the corresponding trace condition. A stationary lifting represents that value on the extrapolation scale of the homogeneous operator. It determines the extrapolation order, the adjoint observation, the strong feedback domain, and the maximal-regularity perturbation. This is the situation in the classical works \cite{Triggiani1980WellPosed,Triggiani1980Boundary,LasieckaTriggiani1983Dirichlet,LasieckaTriggiani1983Neumann} and in the Oseen boundary channel of \cite{LasieckaPriyasadTriggianiARMA2021}.

On the product space a surface input acts as $h\mapsto(0,h)$. The adjoint observation is the surface functional. For scalar diffusion its vanishing gives both bulk Cauchy traces, and bounded perturbation preserves maximal regularity.

For Cahn--Hilliard the surface input misses the mass eigenfunctional $(1,0)$.
Prescribing $\dnu(\Delta u+\alpha u)$ changes the bulk mass and supplies the observation
$-\tr\varphi$. This third-order flux enters a static boundary condition, which is why
its feedback requires the lifting above. On the disk of
\cref{thm:CH-flux-only-obstruction}, the clamped eigenfunction has zero flux observation
and a nonzero surface observation. 

\subsection{The role of the two functional settings}

The rank calculation takes place in $H_s$, usually $L^2(\Ga)$. For the adjoint
observation $o$ it uses positivity of $(o,M_so)_{H_s}$. To insert the resulting profiles
in the PDE we also need the Sobolev regularity of its boundary data. By elliptic
regularity, each observation span $\mathcal V_s$ in
\eqref{eq:observation-generated-spaces} lies in its boundary input space. The selected physical profiles span a subspace of $M_s\mathcal V_s$. The selection is carried out in these finite spans,
and bounded multiplication preserves their input regularity.

For the Cahn--Hilliard flux channel, the natural input space is
$W_q^{1-1/q}(\Ga)$. Proposition~\ref{prop:CH-lifting-fractional-new} proves
the continuous estimate
\[
 (\kappa+\cA_q^{\rm ch})^{1-1/q-\varepsilon}
 \cD_{\kappa,q}^{g}
 \in\cL\bigl(W_q^{1-1/q}(\Ga),\cX_q^{\rm ch}\bigr),
 \qquad 2\le q<5.
\]
For $0<\varepsilon<1-1/q$ the resulting extrapolation order $1/q+\varepsilon<1$
is used in the stable-part estimate and in the transpose
perturbation theorem.

\subsection{A nonlinear outlook}

For a semilinear second-order equation, subtract the linearization of the translated
nonlinearity at zero. The remainder vanishes there. A contraction argument on a small
ball in the exponentially weighted solution space would require the product of its
Lipschitz constant and the linear solution bound to be less than one. The direct
feedback would act in the surface equation as before.

For Cahn--Hilliard the initial trace space is
\[
 (\cX_q,D(\bbA_{F,q}^{\rm ch}))_{1-1/p,p},
\]
and the bulk and surface remainders require estimates in the corresponding forcing spaces. If the prescribed flux is $g=-\partial_\nu\mu$, define $R(u)=F'(\bar\psi+u)-F'(\bar\psi)+\alpha u$. Then $\partial_\nu(\Delta u+\alpha u)=g+\partial_\nu R(u)$. The trace $\partial_\nu R(u)$ also requires an estimate in the flux data space. The target equilibrium must satisfy the flux-controlled mass balance. These estimates depend on $p,q$ and on the two potentials.

\subsection{Conclusion}

For scalar diffusion all the feedback can be placed in the surface equation. For
Cahn--Hilliard the flux feedback prescribes a trace in the strong domain. The lifting
estimate gives maximal regularity on that domain even when the uncontrolled generator
has the positive eigenvalue of Proposition~\ref{prop:CH-open-loop-instability}.

With zero flux, bulk mass is conserved on every domain. For flux control alone the
remaining question depends on the geometry. On the disk of
Theorem~\ref{thm:CH-flux-only-obstruction}, the transpose generator has an eigenfunction
at $-\lambda_*$ with zero bulk trace on the entire boundary. On another domain one must
decide whether a nonzero critical adjoint eigenfunction can have zero bulk trace
wherever the flux cutoff is nonzero.

\appendix

\section{Zero extension and unique continuation for elliptic systems}\label{app:UCP}

In the Cahn--Hilliard proof, both $\varphi$ and $w=\Delta\varphi$ have zero Dirichlet
and normal traces on the observed patch. We extend the pair by zero and apply interior
unique continuation to the resulting system, whose principal operator is the Laplacian
in each component.

\begin{lemma}[Local $H^2$ zero extension]\label{lem:H2-zero-extension-new}
Let $\Om$ have $C^2$ boundary and let $\Gz\subset\Ga$ be relatively open. If $v\in H^2(\Om)$ and
\[
 \tr v=0,
 \qquad
 \dnu v=0
 \quad\text{on }\Gz,
\]
then, near each $x_0\in\Gz$, the extension of $v$ by zero across the boundary belongs to $H^2$ and satisfies
\begin{equation}\label{eq:zero-extension-laplacian-new}
 -\Delta\widetilde v=\widetilde{(-\Delta v)}
 \qquad\text{in }\mathcal D'.
\end{equation}
\end{lemma}

\begin{proof}
Flatten the boundary. The zero extension of an $H^1$ function is $H^1$ when its Dirichlet trace vanishes. Apply this to $v$ and its first derivatives. Tangential derivative traces vanish because $\tr v=0$, while the normal derivative trace vanishes by assumption. Hence all first derivatives have $H^1$ zero extensions. Formula \eqref{eq:zero-extension-laplacian-new} also follows directly from Green's identity; the two possible boundary distributions are proportional to $\tr v$ and $\dnu v$.
\end{proof}

\begin{lemma}[Weak UCP for a finite Laplace system]\label{lem:system-UCP-new}
Let $V\subset\R^d$ be open and connected, $N\in\N$, and $M\in L^\infty(V;\C^{N\times N})$. If
\[
 Z\in H^2_{\rm loc}(V;\C^N),
 \qquad
 -\Delta Z+M(x)Z=0\quad\text{in }V,
\]
and $Z$ vanishes on a nonempty open subset, then $Z\equiv0$ in $V$.
\end{lemma}

\begin{proof}
The equation gives, almost everywhere,
\[
 \left(\sum_{j=1}^N|\Delta z_j|^2\right)^{1/2}
 =|M(x)Z(x)|\le\|M\|_{L^\infty(V)}|Z(x)|.
\]
Apply Aronszajn's common-principal-operator extension \cite[Remark~3,
p.~248]{Aronszajn1957}. Use the same Carleman weight for each component and sum the
squared estimates. By the displayed inequality, the coupling is bounded by the weighted
norm of $Z$ times a constant depending on $\|M\|_{L^\infty}$. A sufficiently large
Carleman parameter absorbs this term. Density gives the localized estimate for $H^2$
functions. For complex $Z$ apply the real system estimate to its real and imaginary
parts. Since $Z$ vanishes on an open set, it vanishes there to infinite order.
Continuation on the connected set $V$ gives $Z=0$ throughout $V$.
\end{proof}

\begin{corollary}[Boundary UCP for the system]\label{cor:boundary-system-UCP-new}
Let $\Om$ be connected with $C^2$ boundary, and let
$Z=(z_1,\ldots,z_N)^\top$ satisfy the equation of
\cref{lem:system-UCP-new} in $\Om$. Assume in addition that $Z$ is locally
$H^2$ up to the observed boundary patch (that is,
$Z\in H^2(\Om\cap B;\C^N)$ in each sufficiently small ball there).
If
\[
 z_j=\dnu z_j=0
 \quad\text{on a common nonempty open boundary patch},
 \qquad j=1,\ldots,N,
\]
then $Z=0$ in $\Om$.
\end{corollary}

\begin{proof}
Choose a small ball meeting the interior and exterior at the observed
patch. Extend each component by zero using
\cref{lem:H2-zero-extension-new}, and extend $M$ boundedly there.
The extended equation is homogeneous in distributions: the zero
Dirichlet and normal traces remove both possible boundary source terms.
The vector is zero in the exterior part of the ball, a nonempty open
set. Lemma~\ref{lem:system-UCP-new} gives zero in the whole ball and
hence in an interior open set. Applying it inside the connected domain
$\Om$ then gives the assertion.
\end{proof}

\section{The unique-continuation problems behind the rank conditions}\label{app:UCP-problems}

As in \cite[Appendix~C]{LasieckaPriyasadTriggianiARMA2021}, each rank condition has an
equivalent formulation as an overdetermined adjoint eigenproblem. In Problems~\#1
and~\#2 the observations are injective on each adjoint eigenspace. Problems~\#3 and~\#4
exhibit the modes lost when one of the Cahn--Hilliard observations is omitted.

\subsection*{Problem \#1: scalar diffusion with one dynamic boundary control}

Let $\lambda\in\C$ and suppose the smooth pair $(\varphi,\eta)$ solves
\begin{subequations}\label{eq:UCP-problem1}
\begin{align}
 -\Delta\varphi-\operatorname{div}(b\varphi)+c\varphi
 &=-\overline\lambda\varphi &&\text{in }\Om,\\
 \eta&=\tr\varphi &&\text{on }\Ga,\\
 \dnu\varphi+(b\cdot\nu)\varphi-\Dl\eta+c_\Ga\eta
 &=-\overline\lambda\eta &&\text{on }\Ga,\\
 \eta&=0 &&\text{on }\Gz.
\end{align}
\end{subequations}
Then
\begin{equation}\label{eq:UCP-problem1-conclusion}
 \varphi\equiv0\quad\text{in }\Om,
 \qquad
 \eta\equiv0\quad\text{on }\Ga.
\end{equation}
This is \cref{lem:scalar-UCP-new}. By
\cref{lem:observation-selection}, it permits a choice of profiles
for which the scalar matrices \eqref{eq:scalar-rank-matrix-new}
have full row rank.

\subsection*{Problem \#2: Cahn--Hilliard with the flux and dynamic boundary controls}

Take the adjoint eigenproblem of the open-loop realization of
\eqref{eq:CH-controlled-new} and set both control observations
to zero on the common patch. The relation for the surface
component is $\eta=-\tr\Delta\varphi$. The flux input observes
$-\tr\varphi$, and the dynamic input observes $\eta$.
These are the two boundary values used to obtain the Cauchy data
in \eqref{eq:CH-complete-Cauchy-new}.

Fix $\alpha\ge0$ and $b_\Ga\ge0$. Let $\lambda\in\C$ and suppose the smooth
pair $(\varphi,\eta)$ solves
\begin{subequations}\label{eq:UCP-problem2}
\begin{align}
 \Delta^2\varphi+\alpha\Delta\varphi&=\lambda\varphi
 &&\text{in }\Om,\\
 \dnu\varphi&=0 &&\text{on }\Ga,\\
 \eta&=-\tr\Delta\varphi &&\text{on }\Ga,\\
 -\dnu\Delta\varphi-\Dl\eta+b_\Ga\eta&=\lambda\eta
 &&\text{on }\Ga,\\
 \tr\varphi=0,
 \qquad \eta&=0 &&\text{on }\Gz.
\end{align}
\end{subequations}
Then
\begin{equation}\label{eq:UCP-problem2-conclusion}
 \varphi\equiv0\quad\text{in }\Om,
 \qquad
 \eta\equiv0\quad\text{on }\Ga.
\end{equation}
This is \cref{lem:CH-UCP-new}. The implication gives a
choice of profiles with
\[
 \rank[W_i\mid H_i]=\ell_i
\]
at all the critical eigenvalues by \cref{lem:observation-selection}.

\subsection*{Problem \#3: Cahn--Hilliard with only the dynamic boundary control}

Remove the condition $\tr\varphi=0$ from \eqref{eq:UCP-problem2} and retain only
\[
 \eta=0\quad\text{on }\Gz.
\]
The implication \eqref{eq:UCP-problem2-conclusion} is false. The counterexample is
\[
 \lambda=0,
 \qquad
 \varphi\equiv1,
 \qquad
 \eta\equiv0.
\]
At zero the dynamic observation therefore annihilates the mass eigenfunctional, so $H_i$
fails the Hautus test there on the full space. The flux observation of this
eigenfunction is the nonzero constant $-1$ before localization.

\subsection*{Problem \#4: Cahn--Hilliard with only the flux control}

Remove the condition $\eta=0$ from \eqref{eq:UCP-problem2} and retain only
\[
 \tr\varphi=0\quad\text{on }\Gz.
\]
Take $\alpha=b_\Ga=0$ and the disk $B_{R_*}(0)$ of \cref{thm:CH-flux-only-obstruction}.
The smooth adjoint eigenfunction $(\varphi_*,\eta_*)$ constructed there satisfies
\[
 \tr\varphi_*=0\quad\text{on the entire boundary},
 \qquad
 \eta_*\ne0.
\]
The flux observation annihilates this mode, while the localized surface observation
detects it. Thus flux control alone cannot achieve a decay rate greater than $\lambda_*$
on this disk. In particular a flux-only arbitrary-rate result cannot hold on every
smooth domain.

\section*{Statements and Declarations}

\noindent\textbf{Conflict of interest.}
The author declares no conflict of interest.

\medskip
\noindent\textbf{Data availability.}
No datasets were generated or analyzed in this study.

\end{document}